\documentclass[11pt,reqno]{amsart}
\usepackage[T1]{fontenc}
\usepackage[letterpaper,margin=1.02in]{geometry}
\usepackage{amsmath,amssymb,amsthm,mathtools}
\usepackage{lmodern}
\usepackage[expansion=false]{microtype}
\usepackage{etoolbox}
\newcommand{\A}{\mathbb A}
\newcommand{\OO}{\mathbb O}
\usepackage{xcolor}
\usepackage[colorlinks=true,linkcolor=blue!40!black,citecolor=blue!55!black,urlcolor=blue!55!black,bookmarksnumbered=true]{hyperref}
\AtBeginEnvironment{thebibliography}{\raggedright}
\numberwithin{equation}{section}
\hypersetup{pdftitle={Whittaker coefficients of cuspidal representations of G2},pdfauthor={Yuxuan Ge}}
\newtheorem{theorem}{Theorem}[section]
\newtheorem{lemma}[theorem]{Lemma}
\newtheorem{proposition}[theorem]{Proposition}
\newtheorem{corollary}[theorem]{Corollary}
\theoremstyle{remark}
\newtheorem{remark}[theorem]{Remark}
\newtheorem*{unnumberedremark}{Remark}
\theoremstyle{definition}
\newtheorem{definition}[theorem]{Definition}
\allowdisplaybreaks[2]
\hypersetup{bookmarksdepth=2,bookmarksopen=true,bookmarksopenlevel=0}
\makeatletter
\def\l@part{\@tocline{-1}{5pt plus1pt}{0pt}{}{\bfseries}}
\def\part{\@startsection{part}{0}\z@{1.2\linespacing}{.45\linespacing}
  {\normalfont\Large\bfseries\raggedright}}
\def\paragraph{\@startsection{paragraph}{4}\z@{.45\linespacing}
  {-.5em}{\normalfont\itshape}}
\def\@settitle{\begin{center}\Large\bfseries\@title\par\end{center}}
\patchcmd{\@setauthors}{\MakeUppercase{\authors}}{\authors}{}{}
\patchcmd{\@setauthors}{\footnotesize}{\normalsize}{}{}
\def\@secnumfont{\bfseries}
\def\section{\@startsection{section}{1}\z@
  {-1.05\linespacing\@plus-.3\linespacing}{.52\linespacing}
  {\normalfont\large\bfseries\raggedright}}
\def\subsection{\@startsection{subsection}{2}\z@
  {-.85\linespacing\@plus-.25\linespacing}{.32\linespacing}
  {\normalfont\bfseries\raggedright}}
\def\subsubsection{\@startsection{subsubsection}{3}\z@
  {-.7\linespacing\@plus-.2\linespacing}{.25\linespacing}
  {\normalfont\itshape\raggedright}}
\makeatother
\title[Whittaker coefficients on $G_2$]{Whittaker coefficients of cuspidal representations of $G_2$}
\author{Yuxuan Ge}
\address{School of Mathematics, University of Minnesota, Minneapolis, MN 55455, USA}
\email{ge005678@umn.edu}
\date{}
\newcommand{\GL}{\mathrm{GL}}
\newcommand{\SL}{\mathrm{SL}}
\newcommand{\Sp}{\mathrm{Sp}}
\newcommand{\PGSp}{\mathrm{PGSp}}
\newcommand{\PGL}{\mathrm{PGL}}
\DeclareMathOperator{\Hom}{Hom}
\DeclareMathOperator{\Ad}{Ad}
\DeclareMathOperator{\tr}{tr}
\DeclareMathOperator{\diag}{diag}
\DeclareMathOperator{\supp}{supp}
\begin{document}

\begin{abstract}
We establish a Whittaker period formula for strongly generic cuspidal
automorphic realizations on $G_2$ over a number field, assuming
temperedness at the archimedean places. The formula is of the form
conjectured by Lapid and Mao, with the global constant expressed in
terms of the weak standard transfer. The proof uses the exceptional theta
correspondence for $G_2\times\PGSp_6$. When the theta lift to $\PGSp_6$ is cuspidal,
we apply the Whittaker formula of Lapid, Mao and Morimoto for $\Sp_6$.
Otherwise, we use the Siegel constant term and the Whittaker formula
of Lapid and Mao for $\PGL_3$. The local identity required in both cases
is proved by explicit calculations in the minimal representation of $E_7$.
\end{abstract}
\maketitle
{\hypersetup{linkcolor=black}\tableofcontents}
\clearpage
\section{Introduction}\label{main}
Let $F$ be a number field with adeles $\mathbb A$, and write
$[K]=K(F)\backslash K(\mathbb A)$ for an algebraic group $K$ over $F$.
Let $J$ be a quasi-split connected reductive group over $F$. Fix a
maximal unipotent subgroup $N$ of $J$ and a nondegenerate character
$\psi_N$ of $N(\mathbb A)$ trivial on $N(F)$. For a cusp form $f$ on
$[J]$, its Whittaker function is
\[
 W_f(g)=\int_{[N]}f(ng)\overline{\psi_N(n)}\,dn,
 \qquad g\in J(\mathbb A).
\]
We call $W_f(1)$ the Whittaker period of $f$. By local uniqueness of
Whittaker models, on a fixed globally generic cuspidal realization the
period factors into local Whittaker functionals up to a scalar.
To determine this scalar, Lapid and Mao \cite[(3.3) and Conjecture~3.3]{LM}
formulated a conjectural Whittaker period formula.

More precisely, let $\phi$ be an elliptic Arthur parameter of
Ramanujan type (trivial on the Arthur $\SL_2(\mathbb C)$), and let
$\pi=\pi^{\psi_N}(\phi)$ be the cuspidal representation realized on the
$\psi_N$-generic part of its conjectural Arthur summand, assumed nonzero
and irreducible in \cite[Section~3.2]{LM}.
For a sufficiently large finite set $\mathcal B$ of places, assume that
$L^{\mathcal B}(s,\pi,\Ad)$ has a pole of order $\ell$ at $s=1$
(regular and nonzero if $\ell=0$), where $\ell$ is the $F$-split rank
of the center of $J$; see \cite[(3.2)]{LM}. For a nonzero pure tensor
$f=\otimes_v f_v\in\pi$ with $f_v$ spherical for $v\notin\mathcal B$, their formula reads
\[
 \frac{|W_f(1)|^2}{\|f\|_{\rm Pet}^2}
 =
 \frac{1}{|\mathcal S_\phi|\operatorname{vol}(J(F)\backslash J(\mathbb A)^1)}
 \lim_{s\to1}\frac{\Delta_J^{\mathcal B}(s)}{L^{\mathcal B}(s,\pi,\Ad)}
 \prod_{v\in\mathcal B}\frac{I_v(f_v,\overline{f_v})}{\|f_v\|_v^2}.
\]
Here $J(\mathbb A)^1=\bigcap_{\chi}\ker|\chi|_{\mathbb A}$, where $\chi$
runs over the $F$-rational characters of $J$, and $\|f\|_{\rm Pet}$ is the
Petersson norm on $J(F)\backslash J(\mathbb A)^1$.
The function $\Delta_J^{\mathcal B}(s)$ is the partial $L$-function of the dual
of Gross's motive of $J$ \cite{Gross97} (see also \cite[Section~2.4]{LM}),
$\mathcal S_\phi$ is the group attached to $\phi$ in \cite[Section~3.2]{LM},
and $I_v$ is the local Whittaker pairing of
\cite[Proposition~2.3 and Section~2.5]{LM}, defined using the invariant
pairing underlying $\|\cdot\|_v$. All measures are
normalized as in \cite[Section~3.1]{LM}.

Lapid and Mao proved the formula for $\GL_n$ and $\PGL_n$ and the
corresponding formula for generic constituents of restrictions from
$\GL_n$ to $\SL_n$ \cite[Theorem~4.1 and Corollaries~4.2--4.3]{LM}.
They also established several low-rank cases for classical groups
\cite[Section~6]{LM}. For the metaplectic group, Lapid and Mao
\cite{LMmeta,LMmetaProof} reduced the conjecture to a local identity
and proved it over $p$-adic fields.
Morimoto \cite{Morimoto} proved the conjecture for globally generic
cuspidal representations of quasi-split unitary groups.
Furusawa and Morimoto \cite{FM} established a
Whittaker formula for tempered globally generic cuspidal representations
of $\mathrm{GSp}_4$. For symplectic and even special orthogonal groups,
Jo \cite{Jo} obtained a conditional reduction to a local identity using
automorphic descent. More recently, Lapid, Mao and Morimoto \cite{LMM}
established the conjectural formulas for strongly generic cuspidal
representations of symplectic and quasi-split even orthogonal groups,
assuming temperedness at the archimedean places.

Let $G$ be the split group of type $G_2$. In this paper we establish
a Whittaker formula for strongly generic cuspidal realizations of
$G(\mathbb A)$ tempered at the archimedean places (Theorem~\ref{both}).
The main tool in our proof is the exceptional tower of theta correspondences
for $G_2$ established by Ginzburg, Rallis and Soudry \cite{GRS}.
The Whittaker formulas for $\Sp_6$ \cite[Theorem~4.1]{LMM} and
$\PGL_3$ \cite[Corollary~4.2]{LM} serve as global inputs.
Both comparisons rely on the local identity for the minimal representation
of $E_7$ proved in Theorem~\ref{fulljoin}.

Since the dual group $\widehat G=G_2(\mathbb C)$ has trivial center, the
component group in the conjecture is
$\mathcal S_\phi=C_{G_2(\mathbb C)}(\operatorname{im}\phi)$.
In Arthur's classification \cite{Arthur}, global component groups are
defined in terms of cuspidal automorphic data on general linear groups.
Following the construction of the local correspondence for $G_2$ by
Gan and Savin \cite{GSLLC}, Gan, Shin and Takanashi
\cite[Corollary~3.10]{GST26} obtain the weak transfer of the discrete
spectrum of $G_2$ to $\GL_8$ as a step towards endoscopic classification.
For the endoscopic packets arising from $\PGL_3$, Takanashi
\cite[Section~0.2]{Tak26} defines the global $S$-group directly from
the cuspidal representation of $\PGL_3$. Similarly, we define
$\mathcal S_\pi$ from the cuspidal data of the weak
standard transfer of $\pi$ to $\GL_7$ in Section~\ref{sec:components}.
Corollary~\ref{cor:global-parameter} expresses the constant in
Theorem~\ref{both} in terms of the order of this group.

\subsection{The main formula}
We fix a nontrivial additive character $\psi$ of $F\backslash\mathbb A$ and a
maximal unipotent $F$-subgroup $V$ of $G$. The nondegenerate character $\psi_G$
of $V(\mathbb A)$, trivial on $V(F)$, is defined by $\psi$ and the fixed
$F$-rational simple-root coordinates of Section~\ref{sec:fwdnew}.
We use the Whittaker function defined above with
$J=G$, $N=V$ and $\psi_N=\psi_G$. We use rational invariant differentials
and self-dual additive
measures, and Tamagawa measure for the Petersson pairing.
With the self-dual measures on the root subgroups of $V$, we have
$\operatorname{vol}([V])=1$. Since $G$ is semisimple,
$G(\mathbb A)^1=G(\mathbb A)$. Moreover, $G$ is simply connected,
so $\operatorname{vol}([G])=1$ for the Tamagawa measure \cite{Kot88}.
For a representation $\rho$, write $\rho^\vee$ for its smooth contragredient.
As in \cite[Section~3.1]{LM}, we realize the contragredient
of a cuspidal automorphic realization $\pi$ as
$\pi^\vee=\{\overline f:f\in\pi\}$. For $f\in\pi$ and $f^\vee\in\pi^\vee$,
the bilinear Petersson pairing is
\[
 (f,f^\vee)_{[G]}=\int_{[G]}f(g)f^\vee(g)\,dg.
\]
We write $W_{f^\vee}^\vee$ for the Whittaker function of $f^\vee$
with respect to the inverse character $\overline{\psi_G}$.
Unless otherwise specified, pairings with the contragredient are bilinear.

\begin{definition}\label{def:strong}
Let $\pi$ be a generic cuspidal automorphic representation of $J(\mathbb A)$
and let $\mathcal H_\pi$ be its isotypic subspace in the cuspidal
spectrum. Write $\mathcal H_\pi^\infty$ for its smooth vectors.
The \emph{strongly generic Hilbert realization} is
\[
 \mathcal H_\pi^{\rm gen}=
 \{f\in\mathcal H_\pi^\infty: W_f\equiv0\}^{\perp},
\]
where the orthogonal complement is taken with respect to the
Petersson inner product on $\mathcal H_\pi$
(Section~\ref{whittakermetrics}). The strongly generic smooth
realization is $(\mathcal H_\pi^{\rm gen})^\infty$. When $\pi$
is taken in its strongly generic realization, automorphic vectors
$f\in\pi$ below belong to this smooth subspace.
\end{definition}

For a place $v$ of $F$, write $F_v$ for the completion and
$\psi_v$, $\psi_{G,v}$ for the local components of $\psi$ and $\psi_G$.
For each finite place $v$, let $\mathcal O_v$ be the ring of integers of
$F_v$, $\varpi_v$ a uniformizer, and $q_v=|\mathcal O_v/\varpi_v\mathcal O_v|$.
We use the normalized absolute value on $F_v$, so that
$|z|_{\mathbb C}=z\bar z$ at complex places.

Let $\mathcal B$ be a sufficiently large finite set of places of $F$
containing all archimedean places. For $v\notin\mathcal B$, all
representations under consideration are unramified, $\psi_v$ has
conductor $\mathcal O_v$, the chosen rational coordinates are integral,
and the hypotheses and measure normalizations of the unramified
calculations are satisfied. We call the places outside
$\mathcal B$ good places. In Euler products the superscript $\mathcal B$ indicates
omission of the factors at $v\in\mathcal B$.

Write $\pi=\otimes'_v\pi_v$ and $\pi^\vee=\otimes'_v\pi_v^\vee$.
For each $v$, we fix a nonzero $G(F_v)$-invariant bilinear pairing
$\mathfrak p_v:\pi_v\times\pi_v^\vee\longrightarrow\mathbb C$.
For $v\notin\mathcal B$, we normalize it by
$\mathfrak p_v(f_v^\circ,f_v^{\vee\circ})=1$, where
$f_v^\circ$ and $f_v^{\vee\circ}$ are the chosen spherical vectors.
The remaining local pairings are normalized so that
\[
 (f,f^\vee)_{[G]}=\prod_v\mathfrak p_v(f_v,f_v^\vee)
\]
for pure tensors $f=\otimes_v f_v\in\pi$ and
$f^\vee=\otimes_v f_v^\vee\in\pi^\vee$, with $\pi$ taken in its
strongly generic realization.
\begin{definition}[Local Whittaker pairing]\label{def:stable}
For $v$ finite and $x\in\pi_v$, $y\in\pi_v^\vee$, the local Whittaker
pairing of \cite[Proposition~2.3]{LM} is
\[
 I_v(x,y)=\int_{V(F_v)}^{\mathrm{st}}
       \mathfrak p_v(\pi_v(u)x,y)\overline{\psi_{G,v}(u)}\,du
\]
where $\int^{\rm st}$ denotes the common value over all compact open
subgroups containing a sufficiently large one. For $v\mid\infty$, $I_v$ is the pairing for tempered representations
defined by the two Jacquet maps on the unitary induction in
\cite[Section~2.5]{LM}, using the pairing on the discrete inducing data
and the open-cell quotient measure. Proposition~\ref{prop:reg} identifies the regularized integral
with $I_v$ in the above normalization.
\end{definition}

Write $\zeta_v(s)=(1-q_v^{-s})^{-1}$ and $\zeta_F^{\mathcal B}$
for the incomplete Dedekind zeta function. The local factor at a finite
place is $\Delta_{G,v}=\zeta_v(2)\zeta_v(6)$, and its partial Euler product is
\[
 \Delta_G^{\mathcal B}=\Delta_G^{\mathcal B}(1)
 =\zeta_F^{\mathcal B}(2)\zeta_F^{\mathcal B}(6).
\]
For $v\notin\mathcal B$, let $t_{\pi_v}$ denote the Satake parameter of $\pi_v$.
For $r=\mathrm{Std}_7,\Ad_{14}$, the standard and adjoint
representations of $\widehat G$, we define
\[
 L^{\mathcal B}(s,\pi,r)=
 \prod_{v\notin\mathcal B}\det(1-q_v^{-s}r(t_{\pi_v}))^{-1}.
\]

\begin{definition}\label{def:family}
Let $\pi$ be a cuspidal automorphic representation of $G(\mathbb A)$
and let $\Pi_\pi$ be an isobaric automorphic representation of
$\GL_7(\mathbb A)$ of the form
\[
 \Pi_\pi=\boxplus_{i=1}^k\eta_i|\det|^{s_i},
\]
where $\eta_i$ is a unitary cuspidal automorphic representation of
$\GL_{n_i}(\mathbb A)$, $s_i\in\mathbb R$ and $\sum_{i=1}^k n_i=7$.
We call $\Pi_\pi$ a \emph{weak standard transfer} of $\pi$ if
\[
 \mathrm{Std}_7(t_{\pi_v})\sim
 \bigoplus_{i=1}^k q_v^{-s_i}t_{\eta_{i,v}}\quad\text{for almost all }v ,
\]
where $t_{\eta_{i,v}}$ is the Satake parameter of $\eta_{i,v}$ and
$\sim$ denotes conjugacy in $\GL_7(\mathbb C)$.
\end{definition}

Fix a strongly generic cuspidal realization $\pi$. For $f$ in this
realization and a vector $\Phi$ in the automorphic minimal representation
of $E_7$, write $T_\Phi f$ for the theta lift to $H=\PGSp_6$ and
$C_{\Phi,f}$ for its normalized constant term along the Siegel parabolic
(Section~\ref{r3tower}). First occurrence is the first level in the split
exceptional tower at which the lift of the realization is nonzero.
By Proposition~\ref{tower-boundary}, the first occurrence and the
cuspidality of the lift to $H$ are determined by the vanishing of the
Siegel constant term, as summarized below.
\begin{center}
\small
\begin{tabular}{llll}
\hline
Branch & First occurrence & Siegel constant term & $H$-lift \\
\hline
Upper & $\PGSp_6\subset E_7$ & $C_{\Phi,f}=0$ for all $\Phi,f$ & Cuspidal \\
Lower & $\PGL_3\subset E_6$ & $C_{\Phi,f}\ne0$ for some $\Phi,f$ & Noncuspidal \\
\hline
\end{tabular}
\end{center}
In the upper branch, let $\Sigma$ be a generic cuspidal representation
of $H(\mathbb A)$ occurring in the cuspidal projection of the lift.
In the lower branch, let $\tau$ be a cuspidal representation of
$\PGL_3(\mathbb A)$ occurring in the normalized Siegel constant term
on the connected Levi quotient.

\begin{theorem}[Whittaker period formula]\label{both}
Let $\pi$ be a strongly generic cuspidal realization of $G(\mathbb A)$, tempered at every infinite place, and let $f=\otimes_v f_v\in\pi$ and $f^\vee=\otimes_v f_v^\vee\in\pi^\vee$ be pure tensors of local smooth vectors, with the prescribed spherical components outside $\mathcal B$. The function $L^{\mathcal B}(s,\pi,\Ad_{14})$ is regular and nonzero at $s=1$.
With the local pairings of Definition~\ref{def:stable}, there is a scalar
$a_G(\pi)$, specified below, such that
\[
 W_f(1)W_{f^\vee}^{\vee}(1)=
 a_G(\pi)\frac{\Delta_G^{\mathcal B}}
 {L^{\mathcal B}(1,\pi,\Ad_{14})}
 \prod_{v\in\mathcal B}I_v(f_v,f_v^\vee).
\]
More precisely:
\begin{enumerate}
\item In the upper branch, the weak standard transfer of $\pi$ is
\[
 \Pi_\pi=\boxplus_{i=1}^k\Pi_i,
\]
where the $\Pi_i$ are pairwise inequivalent self-dual orthogonal cuspidal
automorphic representations of $\GL_{n_i}(\mathbb A)$ with
$\sum_{i=1}^k n_i=7$.
Their central characters $\omega_{\Pi_i}$ satisfy
$\prod_{i=1}^k\omega_{\Pi_i}=1$.
Let $D_\pi$ be the group generated by these central characters.
The function $L^{\mathcal B}(s,\pi,\mathrm{Std}_7)$ is regular and nonzero at $s=1$, and
\[
                    a_G(\pi)=2^{1-k}|D_\pi|.
\]
\item In the lower branch, the weak standard transfer of $\pi$ is
\[
 \Pi_\pi=\mathbf 1\boxplus\tau\boxplus\tau^\vee,
\]
where $\mathbf 1$ denotes the trivial representation of $\GL_1(\mathbb A)$
and $\tau$ is a cuspidal automorphic representation of
$\PGL_3(\mathbb A)$, viewed as a representation of $\GL_3(\mathbb A)$
and unique up to duality. The function
$L^{\mathcal B}(s,\pi,\mathrm{Std}_7)$ has a simple pole at $s=1$.
With $e_\tau=1+\mathbf 1_{\tau\simeq\tau^\vee}$, where
$\mathbf 1_{\tau\simeq\tau^\vee}$ is the indicator of self-duality,
the coefficient is
\[
                    a_G(\pi)=\frac1{3e_\tau}.
\]
\end{enumerate}
\end{theorem}

\begin{corollary}\label{cor:global-parameter}
Let $\pi$ satisfy the hypotheses of Theorem~\ref{both}, and let
$\mathcal S_\pi$ be the finite group defined in Section~\ref{sec:components}
from its weak standard transfer. Then
\[
 a_G(\pi)=|\mathcal S_\pi|^{-1}.
\]
\end{corollary}
\begin{proof}
The assertion follows from Theorem~\ref{both} and the orders of the two groups computed
in Section~\ref{sec:components}.
\end{proof}

\subsection{Sketch of the proof}
For a generic cuspidal realization $\rho$ of $J(\mathbb A)$,
with $J=G,H,\PGL_3$, let $c_\rho^{\mathcal B}$ be
the scalar relating the Petersson pairing to the product of the
normalized local pairings on Whittaker models in \eqref{pairing-P}.
By \eqref{pairing-P1}, the formula of Theorem~\ref{both} is equivalent to
\[
 c_\pi^{\mathcal B}=
 \frac{L^{\mathcal B}(1,\pi,\Ad_{14})}{a_G(\pi)\Delta_G^{\mathcal B}}.
\]
We compare this scalar with $c_\Sigma^{\mathcal B}$ or
$c_\tau^{\mathcal B}$, according to the first occurrence.
The corresponding partial zeta factors for $H$ and $\PGL_3$ are
$\Delta_H^{\mathcal B}=\zeta_F^{\mathcal B}(4)\Delta_G^{\mathcal B}$
and $\Delta_3^{\mathcal B}=\zeta_F^{\mathcal B}(2)\zeta_F^{\mathcal B}(3)$,
respectively.

\paragraph{The local comparison.}
Theorem~\ref{fulljoin} relates the pairing of a local theta lift
with a dual Whittaker vector on $H(F_v)$ to the pairing on $G(F_v)$
with a vector defined by integration over the Shalika quotient.
The scalar in this adjunction is determined by computing the same
Fourier coefficient of the minimal representation of $E_7$ in the
Albert and half-spin models (Proposition~\ref{common}); the product
of the local scalars is one.

\paragraph{The cuspidal lift.}
The bilinear transpose $U_\Phi$ of $T_\Phi$ is defined by
integrating the same theta kernel against $h^\vee\in\Sigma^\vee$
over $[H]$. We use the Whittaker functions of the two lifts to evaluate
both sides of
\[
 (T_\Phi f,h^\vee)_{[H]}=(f,U_\Phi h^\vee)_{[G]}.
\]
Unfolding the Whittaker function of $U_\Phi h^\vee$ leads to the Shalika
period of $h^\vee$. Write $\mathrm{Spin}_8$ for the eight-dimensional
spin representation of $\mathrm{Spin}_7(\mathbb C)$. Using
$\mathrm{Spin}_8|_{G_2}=\mathbf 1\oplus\mathrm{Std}_7$,
Theorem~\ref{thm:globalbg} evaluates this period by taking the
residue of the spin zeta integral. Comparing the two Petersson
pairings by local adjunction, we obtain
\[
 \frac{c_\pi^{\mathcal B}}{c_\Sigma^{\mathcal B}}
 =\frac{\Delta_H^{\mathcal B}}
 {2\Delta_G^{\mathcal B}L^{\mathcal B}(1,\pi,\mathrm{Std}_7)}.
\]
For the adjoint representation $\Ad_{21}$ of
$\widehat H=\mathrm{Spin}_7(\mathbb C)$,
$\Ad_{21}|_{\widehat G}=\Ad_{14}\oplus\mathrm{Std}_7$.
Thus the preceding identity is equivalent to $a_G=2a_\Sigma$, where
$a_\Sigma$ is the Whittaker period formula constant on $H$. Theorem~\ref{upper} then follows
from the formula of \cite[Theorem~4.1]{LMM} for $\Sp_6$ and the
comparison of probability and Tamagawa measures.

\paragraph{The Siegel boundary.}
Let $T=T_\Phi f$ in the lower branch, and let $C_\tau$ denote the
projection of its normalized Siegel constant term onto $\tau$.
Write $E(0,C_\tau)$ for the associated Eisenstein series at zero.
Using Delorme's regularized pairing \cite{Delorme}, the functional
equation and the standard transfer criterion of
\cite[Theorem~7.2]{CKPSS}, we obtain the identity of Whittaker functions
(Theorem~\ref{thm:eisen})
\[
 W_H(T)=e_\tau^{-1}W_H(E(0,C_\tau)),
\]
where $W_H(T)$ denotes the Whittaker function of $T$ with respect to
$\psi_H$ defined in Section~\ref{sec:fwdnew}.
In the reverse direction, integrating the normalized Albert constant
term of the theta kernel against cusp forms on $\PGL_3(\mathbb A)$
yields cusp forms on $G(\mathbb A)$ (Theorem~\ref{thm:lowerct}).
By \eqref{eisen-whit-local}, the Whittaker coefficient of the Eisenstein
series for a decomposable section factors into local integrals with
denominator $P_\tau^{\mathcal B}=L^{\mathcal B}(1,\tau)L^{\mathcal B}(1,\tau^\vee)$.
Evaluating the pairing of $C_\tau$ with a dual test section via
its Whittaker function and via the transpose, we obtain by local adjunction
\[
 \frac{c_\pi^{\mathcal B}}{c_\tau^{\mathcal B}}
 =e_\tau P_\tau^{\mathcal B}\frac{\Delta_3^{\mathcal B}}{\Delta_G^{\mathcal B}}.
\]
By the restriction $\Ad_{14}|_{\SL_3}=\Ad_8\oplus\mathbf3\oplus\mathbf3^\vee$,
the incomplete adjoint $L$-value of $\pi$ is that of $\tau$
times $P_\tau^{\mathcal B}$. Substituting the formula of
\cite[Corollary~4.2]{LM} for $\PGL_3$, with Tamagawa volume three
\cite[(5.1.1)]{Kottwitz}, completes the proof (Theorem~\ref{lower}).

\subsection{Organization of the paper}
In Part I, we establish the preliminaries for the global comparison.
Section~\ref{whittakermetrics} introduces the normalized local Whittaker
pairings and describes the first occurrence and weak standard transfers
in the exceptional theta tower. In Section~\ref{bridge}, we formulate
the local adjunction theorem on which both global arguments rely.

Part II is devoted to the proof of Theorem~\ref{both}.
We first treat the upper branch by evaluating the Shalika period in
Section~\ref{sec:globalbg} and applying the Whittaker period formula for
$\Sp_6$ in Section~\ref{upperassembly}. The lower branch is treated in
Sections~\ref{sec:lower} and~\ref{sec:lowernorm} using the Siegel constant
term of the theta lift. In Section~\ref{sec:components}, we relate our
global constant to the conjectural component group.

In Part III, we prove the local adjunction theorem.
Sections~\ref{periods} and~\ref{ex:global} compare the Albert and half-spin
evaluations of the minimal representation. The local invariant pairings
are computed in Sections~\ref{sec:forward-pairing} and~\ref{sec:co} and
used to prove adjunction in Section~\ref{sec:adjproof}. Finally,
Section~\ref{exponents} verifies the hypotheses on the local theta lifts
needed in the global argument.

Appendix~\ref{sec:pin} contains the necessary root-coordinate calculations,
while Appendix~\ref{sec:bound} establishes the analytic estimates and
regularization results used throughout the paper.

\part{Preliminaries and local results}
\section{Whittaker pairings and the exceptional tower}\label{whittakermetrics}

\subsection{Canonical pairings and global scalars}

Write $L_3=\PGL_3$. At a finite place $v$, the local zeta factors for
$H$ and $L_3$ are $\Delta_{H,v}=\zeta_v(4)\Delta_{G,v}$ and
$\Delta_{3,v}=\zeta_v(2)\zeta_v(3)$, respectively.
We extend the notation of Section~1.1 to these groups, using the subscript
$3$ for $L_3$. The corresponding global factors without $\mathcal B$
are defined using the uncompleted Dedekind zeta function. Write $L_{J,\mathrm{ad}}$ for the
adjoint $L$-function of the representation on $J$.
Unless otherwise indicated, incomplete global $L$-functions are evaluated
at $s=1$ by meromorphic continuation.

By \cite[(5.1.1)]{Kottwitz}, the Tamagawa numbers of $H$ and $L_3$
are $2$ and $3$, respectively.

For each split group $J$ under consideration, write $K_\infty$ for
the product of its chosen maximal compact subgroups at the archimedean
places. Let $L^2_{\rm cusp}([J])$
denote the cuspidal spectrum, equipped with the Petersson inner
product, and let $\mathcal A_{\rm cusp}(J)$ be its space of smooth
vectors. The generic Hilbert subspace
\[
 L^2_{\rm cusp}([J])_\psi=
 \{f\in\mathcal A_{\rm cusp}(J):W_f\equiv0\}^{\perp}
\]
is multiplicity free by local Whittaker uniqueness
\cite[Section~3]{LM}, \cite[Definition~3.2 and (3.7)]{LMM}.
Its summand of type $\pi$ is the Hilbert realization
$\mathcal H_\pi^{\rm gen}$ of Definition~\ref{def:strong}, whose
smooth vectors form the corresponding smooth realization.

For $\eta\in C_c^\infty(J(\mathbb A))$, put
$R(\eta)f(x)=\int_{J(\mathbb A)}\eta(h)f(xh)\,dh$.
The functional $f\mapsto W_{R(\eta)f}(1)$ extends continuously to
$L^2_{\rm cusp}([J])$: unfolding over the compact unipotent
quotient expresses it as integration against a compactly supported
smooth function on $[J]$.
On smooth vectors the common kernel of these functionals is
$\ker(f\mapsto W_f)$, by approximation of the point evaluations
of $W_f$. Since the common kernel is invariant under right
translation, it is the closure of its smooth vectors.

Let $\rho$ be an irreducible generic unitary
representation of $J(F_v)$ for $J=G,H,L_3$ (tempered at infinity).
Write $\psi_J$ for the chosen nondegenerate character of the maximal
unipotent subgroup $N_J$ (so $N_G=V$). On its Whittaker models, let
\[
 B_\rho:\mathcal W(\rho,\psi_J)\times
       \mathcal W(\rho^\vee,\overline{\psi_J})\longrightarrow\mathbb C
\]
be the invariant bilinear pairing normalized by
\[
 I_{B_\rho}(W,W^\vee)=W(1)W^\vee(1).
\]
Here $I_B$ is the Whittaker pairing of Definition~\ref{def:stable}
with $\mathfrak p_v$ replaced by $B$ and the unipotent group and
character of $J$. Since $\rho$ is unitary, its contragredient Whittaker model
$\mathcal W(\rho^\vee,\overline{\psi_J})$ consists of the functions
$\overline W$ for $W\in\mathcal W(\rho,\psi_J)$. We use $B_\rho$
also on $\rho\times\rho^\vee$ via these realizations. The associated
Hermitian pairing $\langle x,y\rangle=B_\rho(x,\overline y)$ for
$x,y\in\rho$ is linear in the first variable.
At finite places the compact character integrals on diagonal
coefficients are subgroup volumes times squared projection norms.
By stabilization, \cite[Proposition~2.10]{LM} and uniqueness,
this normalization is positive. At infinity we use the Jacquet pullback
of the positive inducing pairing as in \cite[Section~2.5]{LM};
for $J=G,H$ see also Proposition~\ref{prop:reg}.

Now let $\rho$ be a cuspidal realization of $J(\mathbb A)$
with nonzero Whittaker map.
For pure tensors $f\in\rho$, $f^\vee\in\rho^\vee$ with Whittaker functions
$W_f=\otimes_v W_v$, $W_{f^\vee}^\vee=\otimes_v W_v^\vee$ and
$W_v(1)=W_v^\vee(1)=1$ on the spherical components outside $\mathcal B$,
invariant duality gives
\begin{equation}\label{pairing-P}
 (f,f^\vee)_{[J]}=c_\rho^{\mathcal B}
      \prod_{v\in\mathcal B}B_{\rho_v}(W_v,W_v^\vee).
\end{equation}
Taking $f^\vee=\overline f$ and $W_v^\vee=\overline{W_v}$
shows that the scalar is positive. By
\cite[Proposition 2.14]{LM}, at a good place where the unipotent integral
lattice has volume one,
$B_{\rho_v}(W^\circ,W^{\vee\circ})=L_{J,v}(1,\Ad{})/\Delta_{J,v}$.

Let $a_\rho$ denote the global coefficient in the Tamagawa Whittaker
period formula for $\rho$, in the form of Theorem~\ref{both} with $J$
in place of $G$. That formula is equivalent to
\begin{equation}\label{pairing-P1}
 c_\rho^{\mathcal B}=
 \frac{L_{J,\mathrm{ad}}^{\mathcal B}}{a_\rho\Delta_J^{\mathcal B}}.
\end{equation}
Indeed, we factor the Petersson pairing into local pairings $\mathfrak p_v$ for which the chosen spherical vectors have norm one at good places. For $v\in\mathcal B$ we write
$I_{\mathfrak p_v}=\lambda_v\otimes\lambda_v^\vee$ and use Whittaker
functionals of value one on the chosen spherical vectors elsewhere.
The product of the two global Whittaker factorization scalars is
$1/c_\rho^{\mathcal B}$. The same argument proves independence of the factorization
and compatibility with enlarging $\mathcal B$.

\subsection{First occurrence in the exceptional tower}\label{r3tower}

For $H=\PGSp_6$ we use the symplectic space $W=F^3\oplus(F^3)^*$ with
paired basis $(\mathbf e_1,\mathbf e_2,\mathbf e_3,\mathbf f_1,\mathbf f_2,\mathbf f_3)$,
where the $\mathbf f_i$ are dual to the $\mathbf e_i$ and the form has matrix
$J_W=\left(\begin{smallmatrix}0&I_3\\-I_3&0\end{smallmatrix}\right)$.
We choose this basis compatibly with the embedding in $E_7$ below.
For $i=1,2,3$, let $P_i=M_iN_i$ stabilize
$\operatorname{span}_F(\mathbf e_1,\ldots,\mathbf e_i)$, with $M_i$
the standard Levi subgroup and $N_i$ the unipotent radical.
Let $D$ be the abelian unipotent radical of the
maximal parabolic of the split adjoint group $E_7$ obtained by deleting
node 7 in the numbering of \cite[Section~1.3]{GRS}. We identify $D$
with the additive group of the split Albert algebra of Hermitian
$3\times3$ octonionic matrices (Section~\ref{sec:albertR3}); then
$D\cap H=N_3$. At a place $v$, let $\Pi$ denote the minimal
representation of $E_7(F_v)$, suppressing the subscript $v$.

For a vector $\Phi$ in the global minimal representation $\Pi$, let $K_\Phi$
be the corresponding automorphic function in the fixed realization.
We use right translation, so $K_{\Pi(g)\Phi}(h)=K_\Phi(hg)$ on pure tensors.
For a cusp form $f$ on $[G]$, define
\[
 T_\Phi f(h)=\int_{[G]}K_\Phi(g,h)f(g)\,dg.
\]
In the split tower \cite[(0.1), (2.2)]{GRS}, we fix a globally generic
irreducible cuspidal realization of $G(\mathbb A)$. A lift occurs if it is
nonzero for some kernel vector and some cuspidal vector in the fixed realization.

For a root $\gamma=\sum_{i=1}^7 n_i\alpha_i$ in the numbering of
\cite[Section~1.3]{GRS}, we write $x_{n_1\cdots n_7}(r)$ for the
Chevalley root element $x_\gamma(r)$. Up to signs in the root
parameters, the three simple positive root subgroups of $H$ in $E_7$
are parametrized by
\[
 x_{1011100}(r)x_{1111000}(r),\qquad
 x_{0011110}(r)x_{0101110}(r),\qquad x_{0000001}(r).
\]
The first two act by elementary congruence transformations over $F$ and
the third by diagonal translation. Thus $N_3$ is the additive subgroup
of symmetric $3\times3$ matrices over $F$ in $D$.

The stabilizer of the diagonal Albert idempotents in the determinant
group is of type $D_4$; its triality-fixed subgroup $G_2$ acts by entrywise
octonion automorphisms.
This identifies the pair with the one in
\cite[pp.~547--549]{GRS}; see also \cite[Section~13.4]{GSHowe}.
On adjoint $E_7$ the second member is $\PGSp_6$;
the commuting $A_2$ is $\SL_3$ on simply connected $E_6$
and $\PGL_3$ on its adjoint form.

The central maps identify the unipotent subgroups, though they need
not identify the adelic quotients. By uniqueness of the automorphic
embedding of the global minimal representation \cite{HKT} (see also \cite[Theorem~1.1]{KS15}), our kernel agrees with the split tower kernel up
to a common scalar, fixed throughout.

In the Siegel Levi, write $[g,\nu]=\diag(g,\nu\,{}^tg^{-1})$
modulo scalars, $m(g)=[g,1]$, $d(y)=[yI,y]$, and
$j(g,\nu)=(\det g/\nu)\,{}^tg^{-1}$ for the Levi coordinate.
With $\delta_{P_3}$ the modulus character of $P_3$, the normalized
Siegel constant term is
\[
 C_{\Phi,f}(h)(g)=\delta_{P_3}(m(g))^{-1/2}
       \int_{[N_3]}T_\Phi f(nm(g)h)\,dn.
\]

\begin{proposition}[First occurrence and cuspidality]\label{directex}
\label{tower-boundary}
The Siegel constant term determines first occurrence for the fixed realization:
\begin{enumerate}
\item If $C_{\Phi,f}\equiv0$ for all $\Phi,f$, the first occurrence is
on $\PGSp_6$ in $E_7$. The lift is cuspidal and has a nonzero projection
to a generic cuspidal representation $\Sigma$ of $H(\mathbb A)$.
\item If $C_{\Phi,f}\not\equiv0$ for some $\Phi,f$, the first occurrence
is on $\PGL_3$ in $E_6$. The normalized constant term has a nonzero
projection to a cuspidal representation $\tau$ of $\PGL_3(\mathbb A)$,
and the $E_7$ lift is noncuspidal.
\end{enumerate}
For every $\Phi,f$ and $h$, the unnormalized constant term at $h$ is
\[
 \int_{[N_3]}T_\Phi f(nh)\,dn
 =\int_{[G]} f(g)\int_{[D]}K_\Phi(dgh)\,dd\,dg.
\]
As a function of $g$, $C_{\Phi,f}(h)$ is cuspidal on $[\PGL_3]$.
The other two maximal-parabolic constant terms vanish:
$(T_\Phi f)_{P_1}=(T_\Phi f)_{P_2}=0$.
\end{proposition}
\begin{proof}
The periods over the stabilizers of nonisotropic vectors in the
seven-dimensional representation of $G_2$ in \cite[pp.~552, 609]{GRS}
vanish by fixing the other places and applying
\cite[Proposition~3.2]{SW} to the type $A_2$ stabilizer at a finite place.
Write $\Theta_L$ for the space of global theta lifts of the fixed
realization at $L$. By the tower property
\cite[Theorems~A, B and 4.1(3), Corollary~4.2]{GRS},
\[
 \Theta_{D_6}=0,\qquad \Theta_{E_7}\ne0,
\]
and all lifts before $D_6$ vanish. Since $E_6$ shares the level of $D_6$,
first occurrence is at $E_6$ or $E_7$, with cuspidal lift there.

In \cite[proof of Theorem~3.1, (3.2)--(3.3), case (4)]{GRS},
$V_1,V_2,V_3$ are our $N_3,N_2,N_1$. Even when $\Theta_{E_6}\ne0$,
the nonzero-orbit calculation applies: the contributions from the
three cells vanish by additive orthogonality, cuspidality, the period
vanishing above and \cite[Lemma~2.1]{GRS}. Only the contribution of
the zero orbit remains. Using the absolute bound of
\cite[Lemma~3.2]{GRS} and right translation of the same kernel, we obtain
\begin{equation}\label{tower-ct}
 \begin{aligned}
 \int_{[N_i]} T_\Phi f(nh)\,dn
 &=\int_{[G]} f(g)\int_{[N_i]}
       \mathcal C_\Phi(gn h)\,dn\,dg,\\
 \mathcal C_\Phi(l)&=\int_{[D]}K_\Phi(dl)\,dd .
 \end{aligned}
\end{equation}
For $i=3$, $N_3\subset D$ and $\operatorname{vol}([N_3])=1$.
The modulus of the action on symmetric matrices is
$\delta_{P_3}=|\det j|^2$. Since $j(d(y))=yI$, we have
$\delta_{P_3}^{1/2}(d(y))=|y|^3$.
At finite places, let $\Pi_D$ be the unnormalized Jacquet module
of $\Pi$ with respect to $D(F_v)$. By \cite[Proposition 13.5(1)]{GSHowe},
\[
 \delta_{P_3}^{-1/2}\Pi_D
 =\Pi_{E_6}\oplus\Pi_{\varnothing}|\det j|.
\]
Here $\Pi_{E_6}$ is minimal and $\Pi_{\varnothing}$ one-dimensional.
For $j=yI$, each of the $27$ radical coordinates scales by $y$,
so the determinant is $y^{27}=(\det j)^9$. Dividing the twists
$|\det j|,|\det j|^2$ of \cite[Theorems 1.1, 5.3(3)]{MS97}
by $\delta_{P_3}^{1/2}=|\det j|$ gives $1,|\det j|$ in every residue characteristic.
The center of $M_3$ acts trivially on the first summand;
cuspidal pairing annihilates the $G$-trivial summand.
Rational invariance, weak approximation and continuity extend central
invariance to infinity. Thus $C_{\Phi,f}(h)$ descends to
$[M_3/Z_{M_3}]=[\PGL_3]$ with the measures of Section~\ref{sec:lowerct}.

On the derived Levi, the image of the $D$-constant-term map is the
direct sum of the trivial and minimal $E_6$ representations
\cite[Theorem~1, (0.3)]{GRS}. Only the minimal term survives cuspidal
pairing. We allow all Levi translates of the kernel before restriction.
Consequently,
\[
 \Theta_{E_6}\ne0
 \quad\Longleftrightarrow\quad
 C_{\Phi,f}\not\equiv0\text{ for some }\Phi,f.
\]
This lift is cuspidal by \cite[Theorems~A and 3.1]{GRS}; the central map
identifies the unipotent radicals of the two maximal standard $A_2$
parabolics on every translate, proving cuspidality on $[\PGL_3]$.

For $i=1,2$, $N_i=(N_i\cap D)(N_i\cap M_3)$ \cite[p.~577]{GRS},
so \eqref{tower-ct} vanishes by cuspidality on $\PGL_3$.
Thus the Siegel constant term detects noncuspidality of the $E_7$ lift.
If it vanishes for all data, \cite{HKT} supplies a nonzero upper
Whittaker coefficient.

For $K_\infty$-finite data, differentiation under the integral and the
infinitesimal-character relations of Section~\ref{inf:char} show that
only finitely many infinitesimal characters occur in the lift and its
normalized Siegel constant term. At fixed level and compact types, the
cuspidal forms under consideration therefore lie in finite sums of
irreducible cuspidal representations. In the upper branch, some
constituent $\Sigma$ has a nonzero Whittaker coefficient. In the lower
branch, the projection onto some cuspidal representation $\tau$ is
nonzero; the latter is generic by the Whittaker expansion on $\PGL_3$.
\end{proof}

\subsection{Weak standard transfers}\label{center-matching}

We determine the weak standard transfer of $\pi$ in each of the two
cases of Proposition~\ref{tower-boundary} using the local theta
correspondence. In the upper branch, let $(J,\rho,\mathcal M_v)$
denote $(H,\Sigma,\Pi_v)$, where $\Pi_v$ is the local minimal
representation of $E_7$. In the lower branch, at good places we use
$(J,\rho,\mathcal M_v)=(L_3,\tau,\Pi_{E_6,v})$, where $\Pi_{E_6,v}$
is the minimal representation of $E_6$ in the normalized $D$-Jacquet
module of Section~\ref{r3tower} (\cite[Proposition 13.5(1)]{GSHowe}).
At such a finite place $v$, pure tensor data away from $v$ can be chosen
so that the absolutely convergent cuspidal pairing defines a
nonzero invariant trilinear form on
$\mathcal M_v\otimes\pi_v\otimes\rho_v^\vee$. For a fixed kernel
vector the functional on the last two factors is invariant under a
product of compact open subgroups, hence belongs to
$\pi_v^\vee\boxtimes\rho_v$. We obtain
\[
 \Hom_{G(F_v)\times J(F_v)}
 (\mathcal M_v,\pi_v^\vee\boxtimes\rho_v)\ne0.
\]
The contragredient on the $G$-factor is due to the bilinear convention
for the lift integral. At good places
$t_{\pi_v^\vee}\sim t_{\pi_v}^{-1}\sim t_{\pi_v}$ in $\widehat G$,
since the longest Weyl element of $G_2$ acts by $-1$.

\emph{Upper branch.}
By \cite{HKT} (see also \cite[Theorem~3.5]{GinzburgJiang01} and
\cite[Theorem~1.1]{SWood15}), the Satake parameter of $\Sigma$
at a good place is the image of $t_{\pi_v}$ under
\[
 \iota:G_2(\mathbb C)\hookrightarrow\mathrm{Spin}_7(\mathbb C),
\]
without a central twist. The matching is in $\mathrm{Spin}_7(\mathbb C)$
itself, not just in $\mathrm{SO}_7(\mathbb C)$.
For the spin $L$-function comparison in Theorem~\ref{thm:globalbg},
we need the restriction of the eight-dimensional spin representation
$\mathrm{Spin}_8$ under $\iota$. Choose the vector weights
$\varepsilon_1,\varepsilon_2,\varepsilon_3$ of $\mathrm{Spin}_7$
so that they restrict to the three positive short roots $a,b,a+b$
of $\widehat G$. The spin weights
$\tfrac12(\pm\varepsilon_1\pm\varepsilon_2\pm\varepsilon_3)$
then restrict, with multiplicities, to
\[
 0,0,\pm a,\pm b,\pm(a+b).
\]
Comparing with the weights of $\mathrm{Std}_7$ gives
$\mathrm{Spin}_8|_{\widehat G}\simeq\mathbf 1\oplus\mathrm{Std}_7$.

To obtain the standard transfer to $\GL_7$, we restrict $\Sigma$ along
the isogeny $\Sp_6\to H$, which identifies the maximal unipotent
subgroups and the Whittaker data (Section~\ref{restriction}). By
\cite[Theorems 1.1 and 7.2]{CKPSS}, the globally generic cuspidal constituent
of $\Sigma|_{\Sp_6(\mathbb A)}$ has standard transfer
\[
 \Pi_\pi=\boxplus_{i=1}^k\Pi_i,
\]
where the $\Pi_i$ are distinct unitary self-dual orthogonal cuspidal
representations, of total degree $\sum_i\deg\Pi_i=7$ and with
$\prod_i\omega_{\Pi_i}=1$. The composite of $\iota$ with the vector
representation of $\mathrm{Spin}_7(\mathbb C)$ is $\mathrm{Std}_7$;
the Satake matching therefore identifies $\Pi_\pi$ with the weak
standard transfer of $\pi$. The standard transfers also match at the
archimedean places; Section~\ref{inf:char} compares infinitesimal characters.

\emph{Lower branch.}
By \cite[Corollary 12]{GS04}, the Satake parameters match under
$\SL_3(\mathbb C)\hookrightarrow G_2(\mathbb C)$. Under this embedding,
the standard representation restricts as
\[
 \mathrm{Std}_7|_{\SL_3(\mathbb C)}
 \simeq\mathbf 1\oplus\mathrm{Std}_3\oplus\mathrm{Std}_3^\vee,
\]
where $\mathrm{Std}_3$ is the defining representation of $\SL_3(\mathbb C)$.
Thus the weak standard transfer is
\[
 \Pi_\pi=\mathbf 1\boxplus\tau\boxplus\tau^\vee
\]
(cf. \cite[(0.2)]{GRS}). Isobaric uniqueness \cite[Theorem (4.4)]{JS}
determines $\{\tau,\tau^\vee\}$. If $\tau\simeq\tau^\vee$ there
is a repeated constituent; otherwise there are non-self-dual
constituents. By isobaric uniqueness neither can occur in the upper transfer.

\emph{Uniqueness.}
For two transfers in Definition~\ref{def:family}, let $t$ be the
least real twist in either list of isobaric constituents. For each
unitary cuspidal $\eta$ at this twist, one has
\[
 -\operatorname{ord}_{s=1-t}
 \prod_i L^{\mathcal B}(s+s_i,\eta_i\times\eta^\vee)
 =\#\{i:s_i=t,\ \eta_i\simeq\eta\}.
\]
This follows from the pole criterion, nonvanishing on $\Re s=1$
\cite[Propositions~(3.3), (3.6) and Theorem~(3.7)]{JS},
and absolute convergence to the right. Comparing the pole orders,
cancelling the common constituents and iterating proves equality of
the two lists up to permutation.

\subsection{Archimedean infinitesimal characters and temperedness}\label{inf:char}

\begin{proposition}[Temperedness at infinity]\label{prop:arch-tempered}
Suppose that $\pi_v$ is tempered for every $v\mid\infty$. Then for
each such $v$, both $\Sigma_v$ and $\Pi_{\pi,v}$ are tempered in
the upper branch, and $\tau_v$ is tempered in the lower branch.
\end{proposition}

\begin{proof}
\emph{Infinitesimal characters.}
Independently of temperedness, Li's correspondence for the dual pair
of types $G_2$ and $C_3$ in $E_7$
\cite[Lemma 2.1, Table 1, p.~375, Theorem 8.1]{Li}, based on \cite{HPS},
is
\[
 r_\infty:(x,y)\longmapsto (x+2y,x+y,y).
\]
Here $(x,y)$ are coordinates in the short and long fundamental
weights, and the target coordinates are the diagonal torus
characters of $\Sp_6$ on $\mathbf e_1,\mathbf e_2,\mathbf e_3$.
For every $W(C_3)$-invariant polynomial $p$, the central elements
under the Harish-Chandra isomorphisms satisfy
\[
 z_p^H-z_{p\circ r_\infty}^G\in J_0,
\]
where $J_0\subset U(\mathfrak e_7)$ is the Joseph ideal.
Our module has this annihilator: its restriction to the simply connected
image is spherical minimal (Lemma~\ref{lem:joint} and its proof),
with the infinitesimal character of
\cite[Definition 4.6, Theorem 12.3]{GSMinimal}.

At a complex place the identity holds on both Lie algebra factors
\cite[Section~12.1]{GSMinimal}. For $U=U(\mathfrak e_7)$, the
Harish-Chandra bimodule $U/J_0$ has annihilator
$J_0\otimes U+U\otimes J_0$ and infinitesimal characters
$(\rho_E-\omega_4,\rho_E-\omega_4)$, where $\rho_E$ is the half-sum of
positive $E_7$ roots and $\omega_4$ the fundamental weight at the trivalent
node. Its diagonal compact type is spherical; spherical uniqueness and
Lemma~\ref{lem:joint} identify it with our minimal module.
The compatible split Chevalley involution (or transported pair)
on the second factor preserves $J_0$. Compact-type approximation
extends the identities to smooth vectors; Appendix~\ref{app:growth}
justifies differentiation under the cusp integral.

\emph{The Siegel constant term.}
In Harish-Chandra restriction to the normalized constant term $C$,
positive-radical factors on the left integrate to zero and the
half-modulus absorbs the $\rho$-shift. Thus the infinitesimal
character $\mu$ of a nonzero projected Levi constituent satisfies
\[
 \mu\in W(C_3)\cdot r_\infty(x,y),
 \qquad \mu_1+\mu_2+\mu_3=0,
\]
for example $\mu=(x+y,y,-x-2y)$.
The center $Z(\mathfrak m_3)$ is finite over the restricted $C_3$
center by finite Weyl group invariant theory, so $C$ is
$Z(\mathfrak m_3)$-finite before projection. The full $A_2$ center
is not used, since its cubic invariant changes sign under the outer
involution.

\emph{Temperedness.}
At an archimedean place, the bounded parameter of $\pi_v$ restricts
to $\mathbb C^\times$ in a compact torus up to conjugacy.
Its characters have the form
\[
 z\longmapsto (z/|z|)^m |z|_{\mathbb C}^{i\lambda},
 \qquad m\in\mathbb Z,\quad \lambda\in\mathbb R,
\]
where $|z|$ is the usual complex modulus. The preceding character
relations therefore give half-integral real parts of the
infinitesimal weights in both branches.

Isobaric summation corresponds to direct sum of Weil-group
parameters. For each unitary general-linear cusp factor the
normalized real twist satisfies $|t|<1/2$
\cite[Section~10, pp.~221--223]{CKPSS}. The real parts for one- and
two-dimensional constituents at a real place are $t$ and
$t\pm m/2$, respectively; at a complex place the latter occur
on the two Lie algebra factors. Hence
\[
 t\in\tfrac12\mathbb Z,\quad |t|<\tfrac12
 \quad\Longrightarrow\quad t=0.
\]
This proves temperedness of $\tau_v$ and the upper standard transfer.
In the upper branch faithfulness of the standard representation
of $\mathrm{SO}_7$ detects boundedness on $\Sp_6$, and the finite-index
matrix-coefficient criterion preserves temperedness across the
central isogeny.
\end{proof}

\section{Local theta lifting and adjunction}\label{bridge}
\subsection{Local models and measures}\label{sec:fwdnew}
Write $k=F_v$ and use $\psi$ also for the local component.
At finite places we abbreviate $\mathcal O_v,\varpi_v,q_v,\zeta_v$ by
$\mathcal O,\varpi,q,\zeta_k$. For a split group $J$ below, $K_J$ denotes
the chosen maximal compact subgroup (hyperspecial at good places).
All additive coordinates have self-dual measures.
The conditions on the additive character, coordinates and measures in
the unramified calculations are independent of the ramification of the
representations.
A period at a character integrates against its inverse.
For the local minimal representation $\Pi$ of split adjoint $E_7(k)$
we use the Albert model in Savin's appendix \cite{HKT} (see also \cite[Lemma~8.1 and Propositions~7.2, 8.3]{KS15}), with the embedding fixed
in Section~\ref{r3tower}. Globally we use pure tensors of local smooth
vectors; the local maps act on $\Pi^\infty$.

Let $G$ be split $G_2$ and $H=\mathrm{PGSp}_6$, with their embedding
from the Albert model. In the paired basis of Section~\ref{r3tower},
write $U_3$ for the upper unitriangular subgroup of $\GL_3$ in the Siegel Levi,
and $B_H$ for the Borel stabilizing the isotropic flag, with radical $N_H$.
For $C\in\operatorname{Sym}_3(k)$, put
$n(C)=\left(\begin{smallmatrix}I_3&C\\0&I_3\end{smallmatrix}\right)$ in the Siegel radical.
The local Albert model is
realized on the nonzero rank-one cone $\Omega$ in the split Albert
algebra over $k$. In the split octonion basis
$(e,f,S_1,S_2,S_3,T_1,T_2,T_3)$ of Section~\ref{sec:albertR3}, we write
\[
 A=\begin{pmatrix}a_1&x&\bar y\\\bar x&a_2&z\\y&\bar z&a_3\end{pmatrix}.
\]
The distinguished element $A_0$ has coordinates
$(a_3,a_2,a_1;x,y,z)=(1,0,0;S_1,T_2,T_3)$.
Let $V'\subset V$ be the stabilizer of $A_0$ in $V$.
The simple roots of $G$ are $\alpha$ (short) and $\beta$ (long),
with $\theta=3\alpha+2\beta$. The same notation is used for the
corresponding roots $\beta,\theta$ of $E_7$ specified in
Appendix~\ref{sec:pin}; $x_\gamma(t)\in X_\gamma$ denotes a pinned root
element. With the root conventions of Appendix~\ref{sec:pin} and
Section~\ref{ex:coordinates}, the characters on $V$, $U_3$ and $N_H$,
respectively, are
\[
 \psi_G(x_\alpha(t)x_\beta(u))=\psi(t+u),\qquad
 \psi_3(h)=\psi(h_{12}-h_{23}),\qquad
 \psi_H(hn(C))=\psi_3(h)\psi(C_{33})\quad(h\in U_3).
\]
We use the same notation $\psi_3$ for the adelic product.
For $\Phi\in\Pi^\infty$ and $g\in G(k)$ the forward evaluation is
\[
 R\Phi(g)=\int_{V'\backslash V}\Phi((vg)^{-1}A_0)\psi_G(v)\,dv .
\]

For the half-spin evaluation we pass from Albert to spinor coordinates,
changing signs simultaneously on the two pinned Whittaker data.
This rational change preserves all global measures.
Let $N_\beta$ be the Heisenberg radical for the $\beta^\vee$-grading
of $E_7$, with center $X_\beta$ (Section~\ref{ex:coordinates}).
The abelian subgroups $L_A,L_C$, each a product of root subgroups,
lift Lagrangians in
$N_\beta/X_\beta$; their coordinates and the signed rational Weyl
representative $w_A$ are fixed in Section~\ref{ex:coordinates}.
For this representative the sign is $a=-1$ (with the sign rule in
that section); $e_{33}$ denotes the third diagonal matrix unit.
We first set $\ell_A(\Phi)=(\Pi(w_A^{-1})\Phi)(a e_{33})$.
The evaluation in the other polarization is
\begin{equation}
 \ell_C(\Phi)=\int_{(L_A\cap L_C)\backslash L_C}
                       \ell_A(\Pi(c)\Phi)\,dc .                 \label{eq:rev-pol}
\end{equation}
The character on $X_\beta$ is $\bar\psi$. Over $k$ we write
$W=L\oplus L^*$, with $L=k^3$, for the symplectic space of
Section~\ref{r3tower}. The orthogonal space $k^2\otimes W$ of
Appendix~\ref{sec:pin} is identified with two copies of $W$, with
vectors denoted $(v,w')$. The graph chart is parametrized by
\[
 \mathcal J=\{X\in\operatorname{End}_k(W):X^tJ_W=J_WX\}.
\]
For the graph $\{(v,Xv)\}$ we use
$f_\Phi(X)=\ell_C(\Pi(l_X^{-1})\Phi)$, where
$l_X(v,w')=(v,Xv+w')$ is the graph translation in the orthogonal
space, with the unipotent lift specified in
Section~\ref{an:local}.
In the three-block basis
$(\mathbf e_1,\mathbf f_3\mid\mathbf e_2,\mathbf f_2\mid\mathbf e_3,\mathbf f_1)$,
the symplectic matrix has anti-diagonal blocks
$J_2=\left(\begin{smallmatrix}0&1\\-1&0\end{smallmatrix}\right)$, and
\[
 X_0=\begin{pmatrix}0&I_2&0\\0&0&I_2\\0&0&0\end{pmatrix}.
\]
The change of coordinates $w$ from the three-block basis to the
paired basis has columns $1,6,2,5,3,4$ of the identity. Thus the
paired basis is ordered $(1,3,5\mid6,4,2)$ in the old indices, and $wX_0w^{-1}=\operatorname{diag}(P_0,P_0^t)$ with
$P_0=E_{12}+E_{23}$.
For $\Phi\in\Pi^\infty$ and $h\in H(k)$ the reverse evaluations are
\begin{equation}
 Q\Phi(h)=\int_k f_\Phi(h^{-1}(X_0+rX_0^2)h)\psi(r)\,dr,
 \quad Q_{\rm p}\Phi(h)=Q\Phi(w^{-1}hw).\label{eq:rev-Q}
\end{equation}
Similarly, $\Pi_{\rm p}(h)=\Pi(w^{-1}hw)$. We use the same coordinates for the representation and its dual.

In the three-block basis, let $U$ be the unipotent radical of the
stabilizer of $\operatorname{span}_k(\mathbf e_1,\mathbf f_3)$. The Shalika subgroup is
$S=\Delta\PGL_2\ltimes U$, with $\Delta(g)$ the diagonal embedding in the three blocks.
Write $A(u)=u_{12}$ for the first off-diagonal block of $u\in U$.
The character is $\xi(u)=\psi(\tr{}u_{12})$,
trivial on the diagonal. We use the pinned differentials on $U$ and $\PGL_2$. The quotient $S^0\backslash S$, where
$S^0=\ker(\tr{}u_{12})$ in $S$, is parametrized by
$r=\tr{}u_{12}$ for $s=\Delta(g)u$, with differential $dr$.
The measure $d\mu_\Omega$ on the Albert cone has density
\[
 d\mu_\Omega=|a_3|^{-5}\,da_3\,dy\,dz
\]
in the chart of Section~\ref{sec:albertR3}. In the Albert model we realize the contragredient
$\Pi^\vee$ as $\{\overline\Phi:\Phi\in\Pi\}$. For $\Phi\in\Pi^\infty$
and $\Psi\in(\Pi^\vee)^\infty$, the invariant bilinear pairing is
\[
 B_\Pi(\Phi,\Psi)=\int_\Omega\Phi(A)\Psi(A)\,d\mu_\Omega(A).
\]
For $\Phi,\Phi'\in\Pi^\infty$, the corresponding Hermitian pairing
is $B_\Pi(\Phi,\overline{\Phi'})$.

\subsection{Comparison of the Albert and half-spin evaluations}\label{rev-model}
To compare the local evaluations underlying
\cite[Theorems~3.2 and 3.4]{GinzburgJiang01}, we compute a single
global Fourier coefficient in both polarizations.

To express the half-spin evaluation in terms of $Q_{\rm p}$, put
\[
 C(a,b,c)=\begin{pmatrix}0&0&0\\0&a&b\\0&b&c\end{pmatrix},\quad B(x,z)=C(0,z,x).
\]
\begin{equation}
 R_*\Phi(1)=\int_{k^3}Q_{\rm p}\Phi(n(C(a,b,c)))\bar\psi(c)\,da\,db\,dc .
 \label{eq:bridge-b1}
\end{equation}
We extend by $R_*\Phi(g)=R_*(\Pi(g)\Phi)(1)$. The transforms
$R^\vee,R_*^\vee,Q^\vee,Q_{\rm p}^\vee$ on the dual minimal
representation are defined by the corresponding integrals with every
additive character replaced by its inverse.

\begin{proposition}[Comparison of the two evaluations]\label{common}
For the completions $(F_v,\psi_v)$ of our global data, with the
Haar measures induced by the fixed $F$-rational differentials and
the signed Weyl representative $w_A$, Lagrangians $L_A,L_C$ and
orientation in \eqref{eq:rev-pol}, the integrals defining $R_v$ and
$R_{*,v}$ converge absolutely on smooth vectors. There are nonzero scalars $b_v$ such that
\[
 R_v=b_vR_{*,v}.
\]
The scalars satisfy $b_v=1$ at good places and $\prod_v b_v=1$.
On the dual minimal representation the corresponding identity is
$R_v^\vee=\overline b_v R_{*,v}^\vee$.
\end{proposition}

The scalars $b_v$ compare the specified linear maps. Changing between
compatible rational pinnings preserving the Haar measures can multiply
the evaluations by local scalars of absolute value one. The absolute
values of the $b_v$ are fixed by \eqref{eq:rev-RM} and their product by
the period comparison in Section~\ref{sec:end}, which proves
Proposition~\ref{common}.

The equivariance of $Q$ is expressed by
\[
 \begin{aligned}
 Q(\Pi(h_0)\Phi)(h)&=Q\Phi(hh_0),\\
 Q\Phi(sh)&=\xi(s)Q\Phi(h),\\
 Q(\Pi(v)\Phi)(h)&=\bar\psi_G(v)Q\Phi(h)
 \end{aligned}
 \qquad(h_0,h\in H,\ s\in S,\ v\in V).
\]
At finite places, the twisted coinvariant space $\Pi_{V,\bar\psi_G}$ is
the quotient by the span of
$\Pi(v)\Phi-\bar\psi_G(v)\Phi$; Section~\ref{sec:fil} identifies it with
$\mathrm{c\!-\!Ind}_S^H\xi$.
Proposition~\ref{an:reverse} computes the pairing at every place
using $dh/ds$ and $Q^\vee$ on the dual vector.

\subsection{Spin zeta integrals}\label{rev-zeta}
The generic spin integral is due to Bump--Ginzburg
\cite[Theorem~1 and Section~2]{BG92}; see Vo \cite[Sections~10--13]{Vo97}
for local analytic properties and Savin--Weissman \cite[Sections~5.2--5.3]{SW}
for the section convention.

In the paired basis of Section~\ref{sec:fwdnew}, the basis conversion $w$ differs from the signed Weyl representative of
\cite[p.~155]{BG92}. We write $\Delta_{\rm p}(g)=w\Delta(g)w^{-1}$.
In particular,
$\Delta_{\rm p}(\diag{}(y,1))=d(y)=\diag{}(yI_3,I_3)$.

We use the dual character $\bar\psi(n_{12}-n_{23}+C_{33})$ on
$N_H$, where $n_{12},n_{23}$ are the two simple-root coordinates in
$U_3$ and $C$ is the upper symmetric coordinate. Let $V^\vee$ be a
function in the Whittaker model of the contragredient of the
$H(k)$-representation under consideration.
If the first two simple-root coefficients of the forward character
are $(1,1)$, we replace $V^\vee(h)$ in paired coordinates by
$V^\vee(t_0h)$, where both diagonal blocks of $t_0$ are
$\diag{}(-1,-1,1)$. This left translation respects right
translations and the spherical value. Write $W'$ for the resulting
Whittaker function in paired coordinates.

Write $\bar n(B)$ for the lower symmetric unipotent and
$B=B(x,z)$ for the matrix with entries $B_{33}=x$, $B_{23}=B_{32}=z$
only. With $f_s$ in the unnormalized $\GL_2$ induction of
$\delta^s$ from the upper Borel $B_2$ of $\GL_2$ (where
$\delta=\delta_{B_2}$), put
\begin{equation}
 Z(s,W',f_s)=\int_{B_2\backslash\GL_2}\int_{k^\times}\int_{k^2}
 W'(d(y)\bar n(B)\Delta_{\rm p}(g))|y|^{s-3} f_s(g)
 \,dx\,dz\,d^\times y\,dg .
 \label{eq:spin-z}
\end{equation}
The superscript or subscript $\mathrm{coord}$ indicates the coordinate measures
$dy/|y|$ and $du$ before normalizing the units and the compact flag
variety to have mass one. For the unramified calculation we assume that
$\psi$ has conductor $\mathcal O$, take $\operatorname{vol}(\mathcal O^\times,d^\times y)=1$
and use Haar probability measure on the maximal compact subgroup of
$\GL_2(k)$ for $dg$ in the compact picture. With
$w_2=\left(\begin{smallmatrix}0&-1\\1&0\end{smallmatrix}\right)$
and $n(u)=\left(\begin{smallmatrix}1&u\\0&1\end{smallmatrix}\right)$
in $\GL_2(k)$, in the open coordinate $w_2 n(u)$
we divide the coordinate measure $du$ on densities of weight $\delta$ by $1+q^{-1}$
since the spherical density integrates
there to $\int\max(1,|u|)^{-2}\,du=1+q^{-1}$. Thus with the coordinate differentials $dy/|y|,du$,
$Z^{\rm coord}(s,W',f_s)=\Delta_2^{-1}Z(s,W',f_s)$, where
$\Delta_2=\zeta_k(2)$ and
\begin{equation}
 (1-q^{-1})(1+q^{-1})=\Delta_2^{-1}.
 \label{eq:spin-gauge}
\end{equation}
\begin{definition}\label{def:mass}
The intertwining operator $M(s)$ on the auxiliary sections is defined by
\[
 M(s)f_s(g)=\int_k f_s(w_2n(u)g)\,du.
\]
We put $m(f)=(M(1)f_1)(1)$. At finite places, with
$\zeta_k(z)=(1-q^{-z})^{-1}$, the normalized intertwining operator is
\[
 M^*(s)=\frac{\zeta_k(2-2s)}{\zeta_k(2s-1)}M(s).
\]
\end{definition}
As in \cite[Section~5.2]{SW}, $M$ uses $du$ without rescaling.
The spherical section $f_s^*$ of value $f_s^*(1)=\zeta_k(2s)$ incorporates the prefactor $\zeta_k(2s)$ in
\cite[p.~156]{BG92} and \cite[(10.1)]{Vo97}, with the same parameter $s$.

\subsubsection{Equivariance and the spherical normalization}
In the domain of absolute convergence the inner integral
$F_{W'}(g)$ in \eqref{eq:spin-z} transforms by $\delta^{1-s}$ on
$B_2$. For the diagonal the substitution is $(y,x,z)\longmapsto(ya,ax,az)$.
For the upper unipotent, with $C=t(E_{13}+E_{31}+E_{22})$, we have
\[
 M=(I_3+CB)^{-1}=
 \begin{pmatrix}
 1&-tz&t^2z^2-tx\\
 0&1&-tz\\
 0&0&1
 \end{pmatrix}.
\]
With $m_3(M)=\diag{}(M,M^{-t})$, the decomposition is
\[
 \bar n(B)n(C)=n(MC)m_3(M)\bar n(BM).
\]
The character coordinates satisfy $(MC)_{33}=M_{12}-M_{23}=0$,
and the lower block is $BM=B(x-tz^2,z)$.
Similarly $wUw^{-1}$ acts by $\bar\xi$. The translations of $B$
and the upper symmetric entries $11,12$ have trivial phase.
For upper unitriangular $M$, the action of $m_3(M)$ on the plane
of matrices $B$ and its character contribution are
\[
 B\longmapsto M^tBM,\qquad
 \bar\psi(M_{12}-M_{23})=\bar\psi(\tr u_{12}).
\]
The action preserves the measure on the plane. The diagonal $\PGL_2$
preserves this character and the pairing.

At finite places put $T=\max(1,|z|)$ and
$D_0=\max(1,|z|^2,|x|)$. The exterior norms of the wedges of the
first one, two and three rows of the lower three-row block of
$\bar n(B)$ are $1,T,D_0$. Thus the absolute values of the simple
roots on the Iwasawa torus component of $d(y)\bar n(B)$ are
$T$, $D_0/T^2$ and $|y|T^2/D_0^2$.
Left Whittaker equivariance and right invariance under a common
compact open subgroup bound all three uniformly for compact $g$,
hence bound $x,z,y$. For spherical data
and compact representatives the bounds are one. Thus $x,z\in\mathcal O$,
$|y|\le1$ and the remaining Whittaker values are at $d(y)$,
the spin cocharacter with $\delta_{B_H}^{1/2}(d(y))=|y|^3$.
The signed basis changes preserve the compact lattices and $t_0\in K_H$.
With $W'^\circ(1)=1$ and the probability measures above, the
Casselman--Shalika formula \cite{CS} gives the series below for
Satake parameter $t$.
The last equality follows from \cite[Theorem~1]{BG92} in the normalization
of \cite[Proposition~5.7]{SW}. Here $\operatorname{ch}_{j\omega_3}$
is the character of the irreducible $\mathrm{Spin}_7(\mathbb C)$ module
of highest weight $j\omega_3$, with $\omega_3$ the spin fundamental weight.
\begin{equation}
 Z(s,W'^\circ,f_s^*)=
 \zeta_k(2s)\sum_{j\ge0}q^{-js}\operatorname{ch}_{j\omega_3}(t)
 =L(s,t,\mathrm{Spin}_8).
 \label{eq:spin-sph}
\end{equation}

\subsection{Local transfer and adjunction}\label{join}\label{sec:archnew}

Let $\pi$ be an irreducible generic unitary representation of $G(k)$.
At a finite place we use the dominant real Langlands exponent $\nu$
relative to tempered inducing data and write
$u=\langle\nu,\beta^\vee\rangle$, $v=\langle\nu,\alpha^\vee\rangle$.
For the estimates below we set $d=2u+v$ and $e=3u+2v$; then $e\le 2d$.
At a finite place the big theta lift on $H(k)$ is
\[
 \Theta_7(\pi^\vee)=(\Pi\otimes\pi)_G,
\]
where the subscript denotes diagonal $G(k)$-coinvariants.
For $J=G,H$ write
\[
 \mathcal P_J(p)=\int_{N_J(k)}^{\mathrm{st}}
             p(n)\overline{\psi_J(n)}\,dn
\]
for the matrix coefficients and coefficient functions under consideration
at finite places
\cite[Propositions 2.10--2.12]{LM}. At infinity $\mathcal P_J$
denotes the regularized functional of Proposition~\ref{prop:reg}.
We use the pairings $B_\rho$ of Section~\ref{whittakermetrics}.
For functions used in convolution set
$a^\vee(g)=a(g^{-1})$ and $a^*=\bar a^\vee$.

For smooth vectors $\Phi\in\Pi^\infty$, $\Psi\in(\Pi^\vee)^\infty$,
$f\in\pi$ and $f^\vee\in\pi^\vee$, we use the coefficient
$F_{\Phi,\Psi}(g)=B_\Pi(\Pi(g)\Phi,\Psi)$ and the integrals
\[
 \begin{aligned}
 A(\Phi,f)(h)&=\int_{V\backslash G}
 R(\Pi(h)\Phi)(x)W_f(x)\,d\dot x,\\
 Z_h&=\int_G F_{\Pi(h)\Phi,\Psi}(g)
 B_\pi(\pi(g)f,f^\vee)\,dg.
 \end{aligned}
\]
The dual map $A^\vee$ is defined by the same integral with
$R^\vee$ and $W_{f^\vee}^\vee$. We also write
$Z(\Phi,f;\Psi,f^\vee)=Z_1$.

\begin{theorem}[The local theta lift and its invariant pairing]\label{thm:fwdnew}
Let $\pi$ be an irreducible generic unitary representation of $G(k)$.
At finite places assume $d<1$ and, if $\pi$ is not tempered, that
the irreducible generic quotient of $\Theta_7(\pi^\vee)$ is
unitarizable. At infinity assume $\pi$ tempered (so $d=e=0$).
\begin{enumerate}
\item The integrals defining $A$, $A^\vee$ and $Z_h$ are absolutely
convergent, and $A$ and $A^\vee$ are continuous. For the coefficient
function $h\mapsto Z_h$ one has
\[
 \mathcal P_H Z_{\cdot}=A(\Phi,f)(1)A^\vee(\Psi,f^\vee)(1).
\]
\item At a finite place $\Theta_7(\pi^\vee)$ has a unique irreducible
generic quotient $\sigma$ as a representation of $H(k)$, realized by $A$.
At infinity, suppose there is a nonzero continuous $G$-invariant,
$H$-equivariant map on the smooth factors $\Pi^\infty$ and $\pi$ into an irreducible
generic tempered representation $\sigma^\infty$ of $H(k)$.
Its composition with the Whittaker
realization of $\sigma$ is proportional to $A$.
\item For $\sigma$ as in (2) (assuming the existence of the map at
infinity), the normalized pairing $B_\sigma$ of
Section~\ref{whittakermetrics} satisfies
\[
 Z(\Phi,f;\Psi,f^\vee)
 =B_\sigma(A(\Phi,f),A^\vee(\Psi,f^\vee)).
\]
\end{enumerate}
\end{theorem}

For $\sigma$ as in Theorem~\ref{thm:fwdnew}(2) and
$V^\vee\in\mathcal W(\sigma^\vee,\bar\psi_H)$, let $W'$ denote its function
in the paired coordinates of Section~\ref{rev-zeta}. With the differentials
$dy/|y|,du$ and an auxiliary section $\eta_s$ with $m(\eta)\ne0$, put
\[
 J_{\rm coord}(V^\vee)=
 \frac{Z^{\rm coord}(1,W',\eta_1)}{m(\eta)} .
\]
For $\Phi\in\Pi^\infty$ the corresponding reverse integral is
\[
 \mathcal D(\Phi,J_{\rm coord}V^\vee)(g)
   =\int_{S\backslash H}Q(\Pi(g)\Phi)(h)
       J_{\rm coord}(\sigma^\vee(h)V^\vee)\,d\dot h
\]

\begin{theorem}[Local adjunction with the fixed measures]\label{fulljoin}
Under the hypotheses of Theorem~\ref{thm:fwdnew}, assume at infinity
the existence of the map in part (2) of that theorem.
For the above $\Phi,V^\vee$ and $f\in\pi$, one has
\begin{equation}
 B_\sigma(A(\Phi,f),V^\vee)
   =\bar b_v^{-1}\,B_\pi(f,\mathcal D(\Phi,J_{\rm coord}V^\vee)).
 \label{eq:adjunction-j}
\end{equation}
Here $\bar b_v$ is the scalar for the comparison on $\Pi^\vee$ in
Proposition~\ref{common}, with the same Haar measures.
The functional $J_{\rm coord}$ is independent of the choice of $\eta_s$
with $m(\eta)\ne0$, and the integral defining $\mathcal D$ converges
absolutely to a smooth dual Whittaker vector.

If the reverse pairing in other $F$-rational coordinates is $c_v$
times the right side of \eqref{eq:rev-RM}, the multiplier in
\eqref{eq:adjunction-j} is $c_v/\bar b_v$. This multiplier is one at
places with the prescribed unramified coordinate and measure
normalizations, even for ramified representations satisfying the
hypotheses. Its product is one for the fixed Haar measures.
\end{theorem}

\subsection{Local theta lifts and exponent bounds}\label{sec:actual}
The local maps in the upper and lower branches are constructed in
Section~\ref{upper:projections} and Lemma~\ref{pointD}, respectively.
Temperedness of the archimedean lifts follows from Section~\ref{inf:char};
at finite places we use the following bounds.
\begin{proposition}\label{actualfinite}
At a finite place $v$, in the upper branch $\sigma_v$ is obtained from
the cuspidal projection onto $\Sigma$, and $d\le12/25$.
In the lower branch $\sigma_v$ is the generic summand of the unitary
Siegel induction, and $d<1/2$ by the local $E_6$ correspondence with
$\tau_v$ on the connected Siegel Levi quotient $\PGL_3$.
\end{proposition}

The bounds follow from the local correspondences \cite{GSLLC}
and \cite[Theorem~10.1 and Corollary~10.1]{CKPSS}.
Section~\ref{exponents} identifies these local theta lifts
and expresses the bounds in terms of $d,e$.

\subsection{The unramified calculation}
For the spherical calculation of $Z_1$, write
$\Delta_{J,k}(1)=\Delta_{J,v}$ for $k=F_v$, also abbreviated
$\Delta_J(1)$.
At a good place let $\Phi^0$ be the spherical vector of $\Pi$ normalized
to have value one on primitive rank-one integral elements in the Albert
model, namely rank-one elements of the Albert lattice with diagonal
entries in $\mathcal O$ and off-diagonal entries in the octonion
lattice spanned over $\mathcal O$ by the basis in
Section~\ref{sec:fwdnew}, not divisible by $\varpi$ in that lattice \cite{HKT} (see also \cite[Theorem~6.1]{SWood07}). For this vector and a spherical source vector of
unit norm the value of $Z_1$ is
\begin{equation}\label{eq:spherical-Z0}
 Z^0=\frac{L_k(1,\pi,\mathrm{Std}_7)}
 {\Delta_{G,k}(1)\Delta_{H,k}(1)} .
\end{equation}
By \cite{HKT}, $R\Phi^0$ is supported on $VK_G$ and has value one at the identity.
With the self-dual unipotent and Chevalley group measures,
$\operatorname{vol}(V\cap K_G)=1$ and
$\operatorname{vol}(K_G)=\Delta_{G,k}(1)^{-1}$. Thus integration over $V\backslash VK_G$ in each of the two maps
$A$ and $A^\vee$ contributes the factor $\Delta_{G,k}(1)^{-1}$.
Applying \cite[Proposition 2.14]{LM}
to both groups, we obtain
\[
 Z^0\frac{\Delta_H(1)}{L_k(1,\sigma,\Ad{})}
  =\Delta_G(1)^{-2}\frac{\Delta_G(1)}{L_k(1,\pi,\Ad{})}.
\]
The source spherical vector has nonzero Whittaker value at the identity.
The above calculation of the integral defining $A$ on $VK_G$ and
Theorem~\ref{thm:fwdnew} give a nonzero spherical image. By the Satake matching of \cite{HKT} (see also \cite[Theorem~3.5]{GinzburgJiang01} and \cite[Theorem~1.1]{SWood15}) and the restriction
$\Ad_H|_{G_2}=\Ad_G\oplus\mathrm{Std}_7$, we have
\[
 L_k(1,\sigma,\Ad{})
 =L_k(1,\pi,\Ad{})L_k(1,\pi,\mathrm{Std}_7).
\]
Substitution proves \eqref{eq:spherical-Z0}, the value of the pairing
induced by the integral of Theorem~\ref{thm:fwdnew}.
\begin{corollary}[Normalization at good places]\label{rev-theorem}
The coefficient in \eqref{eq:adjunction-j} is one for the coordinate measures at a good place;
in the probability convention of \eqref{eq:spin-z} it is $\Delta_2^{-1}$. For the
spherical section $f_s^*$ and the spherical Whittaker function of value
one, with Satake parameter $t$ as in \eqref{eq:spin-sph}, the quotient
$Z^{\rm coord}(1,W'^\circ,f_1^*)/m(f^*)$ equals
\[
 \frac{L(1,t,\mathrm{Spin}_8)}{\zeta_k(1)\zeta_k(2)}
\]
whenever the spherical spin integral converges at one.
\end{corollary}
\begin{proof}
At a good place, $b_v=1$ by Proposition~\ref{common}.
The measure-change factor is \eqref{eq:spin-gauge}, and
$m(f^*)=\zeta_k(2)(1+q^{-1})=\zeta_k(1)$. The spherical value now follows from \eqref{eq:spin-sph}.
\end{proof}

\part{The global proof}
\section{The Shalika period and the spin zeta integral}\label{sec:globalbg}

For the global Shalika period we use the Haar measures induced by the
fixed $F$-rational invariant differential forms on $H$, $\PGL_2$ and $S$.
Let $Z_v^{\rm coord}$ denote \eqref{eq:spin-z} with
$dy/|y|$ and the density measure $du$ on the open flag chart, and
$m_v(f)=(M_v(1)f_1)(1)$.

\begin{theorem}[Shalika period with the fixed measures]\label{thm:globalbg}
Let $\Sigma$ be a globally generic cuspidal automorphic representation
of $H(\mathbb A)$, tempered at infinity. Assume that the real exponents
of the finite-place standard modules of the generic cuspidal constituent
of its restriction to $\Sp_6(\mathbb A)$ are bounded in absolute value by $12/25$.
Suppose
\[
 L^{\mathcal B}(s,\Sigma^\vee,\mathrm{Spin}_8)
 =\zeta_F^{\mathcal B}(s)L_7^{\mathcal B}(s)
\]
by meromorphic continuation from a right half-plane, where $L_7^{\mathcal B}$
is the standard $L$-function of the weak transfer to $\GL_7$ of this
constituent (in particular it is the product of standard $L$-functions
of unitary cuspidal representations). Then:
\begin{enumerate}
\item $L_7^{\mathcal B}$ is holomorphic and nonzero at $1$, and the Shalika period
\[
 \mathcal S^\vee(\varphi)=\int_{[\PGL_2]}\int_{[U]}
       \varphi(u\Delta(g))\psi(\tr{}A(u))\,du\,dg
\]
defines a nonzero functional on $\Sigma^\vee$.
\item For a pure tensor $\varphi\in\Sigma^\vee$, write its global
Whittaker function with respect to the left character $\bar\psi(n_{12}-n_{23}+C_{33})$
as $W'_\varphi=\bigotimes_v W'_v$, normalized at almost all places.
With the local factors in (3), one has
\begin{align}
 \mathcal S^\vee(\varphi)
 &=\frac{2L_7^{\mathcal B}(1)}{\zeta_F^{\mathcal B}(2)}
       \prod_{v\in\mathcal B} J_{{\rm coord},v}(W'_v).
 \label{gbg}
\end{align}
\item At every place $Z_v^{\rm coord}(s,W',f_s)$ is holomorphic at $s=1$.
For all smooth data, one has
\[
 Z_v^{\rm coord}(1,W',f_1)=m_v(f)J_{{\rm coord},v}(W').
\]
The functional $J_{{\rm coord},v}$ is continuous and transforms under
$S$ by $\bar\psi(\tr{}A)$. At a good place its value on the normalized
Whittaker vector is $L_{7,v}(1)/\zeta_v(2)$ when
$L_v(s,\Sigma^\vee,\mathrm{Spin}_8)=\zeta_v(s)L_{7,v}(s)$.
\end{enumerate}
\end{theorem}

By Proposition~\ref{actualfinite} and its proof in Section~\ref{exponents}, the bound holds for the upper cuspidal lift.

\begin{proof}
We use the generic spin integral of \cite[Theorem~1 and (2.3)]{BG92},
\cite[Section~5.3]{SW}. The relation between the spin pole and nonvanishing
of the Shalika period appears in \cite[Theorems~3.6 and 1.1]{GinzburgJiang01};
Vo \cite[Theorem~13.1]{Vo97} proves the simple-pole bound at $s=0,1$.

Let
$E(g,f_s)=\sum_{\gamma\in B_2(F)\backslash\PGL_2(F)}
 f_s(\gamma g)$ with sections transforming by $\delta_{B_2}^s$.
At good places we use $f_{v,s}^*=\zeta_v(2s)f_{v,s}^0$ and at the
remaining places we use holomorphic sections as specified below.
Denote by $\mathcal Z(s)$ the integral obtained by inserting $E(g,f_s)$ in the integral defining $\mathcal S^\vee$.

\paragraph{Cusp decay and the rank-one residue.}
To take the residue of $\mathcal Z(s)$, we first establish rapid cusp
decay uniformly in the inner unipotent variable.
In a Siegel set for $\PGL_2$ write
$g=n(b)\diag{}(y,1)k$ with $|y|_{\mathbb A}$ large.
The rational long-root vector $E_{16}$ in the original three-block
basis is fixed by $U$ and $\Delta(n(b))$ and scaled by $y$ under
the indicated diagonal. In a fixed rational weight basis, the product of
local norms satisfies
\[
 \prod_v\bigl\|\Ad{}((u_v\Delta(g_v))^{-1})E_{16}\bigr\|_v
 \ll |y|_{\mathbb A}^{-1}.
\]

Write
$\gamma u\Delta(g)=n_H a_H k_H$ in a Siegel set for $H$,
with $\gamma\in H(F)$. A lowest nonzero weight component of
$\Ad{}(\gamma)E_{16}$ is unchanged by $\Ad{}(n_H^{-1})$,
since the latter only raises weights. The product of its local norms is at least
one by the product formula for its nonzero rational coordinates. As $k_H$
ranges over a compact set, some weight $\mu$ therefore satisfies
$|\mu(a_H)|_{\mathbb A}\gg |y|_{\mathbb A}$, giving the required
power lower bound on the height.

Thus the usual cusp estimate on $H$ applies. Finite rational translates
of Siegel sets on the smaller group are absorbed by automorphy
and change of variables in $[U]$.

For the rank-one continuation and normalization we use
\cite[Section~2, (2.2)]{BG92}, \cite[Section~5.2]{SW}. With the additive measure $du$ the constant term is $f_s+M(s)f_s$. The resulting residue at
$s=1$ is constant in $g$. The needed polynomial growth on Siegel
sets can also be seen from Godement sections
\[
 f_s(g)=|\det g|^s\int_{\mathbb A^\times}\phi((0,t)g)|t|^{2s}\,d_*t,
\]
with the measure $dt/|t|$ at $\mathcal B$ and units-normalized
measure elsewhere. At $v\in\mathcal B$ any section value at $1$ is obtained
by an angular test and a radial bump on an annulus. Splitting the
idele-class integral at norm one and applying Poisson summation on
$F^2$ to the small-norm part leaves the zero frequencies
$|t|^{-2}|\det g|^{-1}\widehat\phi(0)-\phi(0)$; the two
nonzero-frequency sums have rapid norm decay and polynomial dependence
on the heights of $g,g^{-1}$ by Schwartz estimates. This justifies
taking residues in the cusp integral.
At good places $M_v(s)f_{v,s}^*(1)=\zeta_v(2s-1)$.
Consequently
\begin{equation}
 \operatorname*{Res}_{s=1}\mathcal Z(s)
  =\tfrac12\operatorname*{Res}_{s=1}\zeta_F^{\mathcal B}(s)
       \ \mathcal S^\vee(\varphi)\prod_{v\in\mathcal B}m_v(f_v).
 \label{eq:spin-residue}
\end{equation}
The argument $2s-1$ contributes the factor $1/2$ with the full quotient measure.

\paragraph{Two root exchanges.}\label{app:spin-unfold}
For $\Re s$ sufficiently large, cusp decay allows us to unfold the
$\mathrm{PGL}_2$ Eisenstein sum to its rational Borel. We retain compact
representatives for the final flag variable. Write $N_{B_2}$ for the
unipotent radical of the Borel of $\PGL_2$. We combine the inner rational unipotent integrations over $U\Delta(N_{B_2})$.

Write $X_{ij},Y_{ij}$ for the upper and lower symmetric elementary subgroups,
with off-diagonal entries repeated, and $E_{ij}$ for an upper Levi generator.
In the three-block basis of Section~\ref{sec:fwdnew} the Lie blocks are
$A,-\operatorname{adj} A$ in positions $12,23$ and trace-free $T$ in $13$.
The coordinates in the paired basis are as follows:
\[
\begin{array}{c|cccccccc}
 & A_{11}&A_{22}&A_{12}&A_{21}&T_{11}=-T_{22}&T_{12}&T_{21}&\Delta(N_{B_2})\\ \hline
 \text{paired}&E_{12}&-E_{23}&X_{12}&Y_{23}&E_{13}&X_{11}&Y_{33}&X_{13}+X_{22}
\end{array}
\]
The inserted character is $\chi=\psi(E_{12}-E_{23})$, using the coordinate
values. The product coordinates are triangular in the unipotent filtration.
The exponential correction to the old $T$-block depends only on $A$, so
there is no factor of two in the change of measures. All rational additive
quotients have volume one.

Write $C_{ij}$ for the symmetric elementary matrix of $X_{ij}$. Set $T'=U_3 n(\langle C_{11},C_{12},C_{13}+C_{22}\rangle)$,
where the angle brackets denote the linear span.
The two root exchanges use the following subgroups and commutators
in the indicated order:
\[
\begin{array}{c|ccc}
 D&Y&X&[X,Y]\\ \hline
 T'Y_{33}&Y_{23}&X_{22}&E_{23}\\
 T'X_{22}&Y_{33}&X_{23}&E_{23}
\end{array}
\]
Here $[X(C),Y(B)]=CB$ in the Levi, with actions
$LC+CL^t,-L^tB-BL$. The remaining brackets in the two rows are
\[
 \begin{aligned}
 [Y_{23},(X_{13}+X_{22},X_{12},E_{23})]
     &=(-E_{12}-E_{23},-E_{13},2Y_{33}),\\
 [X_{22},(Y_{33},E_{12})]&=(0,-X_{12}),\\
 [Y_{33},X_{13}]&=-E_{13},\\
 [(E_{12},E_{23},E_{13}),X_{23}]&=(X_{13},2X_{22},X_{12}).
 \end{aligned}
\]
In the second row $Y_{33}$ pairs only with $X_{13}$ among the
listed generators of $D$. These brackets lie in the kernel of $\chi$.
Hence the exchanged root subgroups normalize $D$ and preserve $\chi$,
and the higher commutators do not alter
$\chi([X(t),Y(z)])=\psi(-tz)$.

Write $P_D(h)=\int_{[D]}\varphi(dh)\chi(d)\,dd$. For rational $z_0$,
\[
 P_D(X(t)Y(z+z_0)h)=\psi(tz_0)P_D(X(t)Y(z)h).
\]
The sign results from the inverse character of $P_D$ and left invariance
under rational $Y(z_0)$. Fourier expansion in $t$ at zero followed by integration
in $z$ modulo $F$ yields exactly
\[
 \int_{[Y]}P_D(yh)\,dy=\int_{Y(\mathbb A)}\int_{[X]}P_D(xyh)\,dx\,dy .
\]
The compact quotient Fourier series is absolutely summable locally uniformly
by finite level and repeated archimedean differentiation. After both steps
the rational integral is missing only $X_{33}$ from $N_H$. Its zero Fourier
term integrates the entire Siegel radical trivially and vanishes by cuspidality.
We index the other terms by insertion of $\psi(\xi C_{33})$ with $\xi\in F^\times$.
Conjugating by $d(\xi)$ over $F$, we obtain
$W'_\varphi(d(\xi)h)$ with the inverse Whittaker character
$\bar\psi_H$.

\paragraph{Quotient measure and exponent.}
To compute the quotient measure we use the local open decomposition
$n(b)\diag{}(y,1)w_2n(u)$ in $\PGL_2$.
The invariant differential in these coordinates there has absolute value
\[
            |y|^{-1}\,db\,\frac{dy}{|y|}\,du .
\]
At $b=u=0,y=1$, the three translated coordinate vectors are the
two root vectors and the primitive diagonal generator, up to sign.
Left translation by the Borel and right translation by $n(u)$ then
identify the invariant differential with the displayed density. Equivalently one uses compact representatives
for the last flag with the measure on densities described above.

At a good place the $du$ integral on densities is $1+q^{-1}$ times compact
probability, whereas $dy/|y|$ is $\zeta_v(1)^{-1}$ times the
units-normalized measure. Since
$(1+q^{-1})\zeta_v(1)^{-1}=1-q^{-2}=\zeta_v(2)^{-1}$,
the torus and compact-picture restricted products retain the convergent
factor $\prod_{v\notin\mathcal B}\zeta_v(2)^{-1}$.
We use these compact representatives for the adelic flag integration.

We then unfold $\xi$ against $F^\times\backslash\A^\times$. Moving $d(\xi)$ past the two lower entries rescales by
$\xi^{-1}$ with adelic Jacobian one. Locally,
$\bar n(B)d(y)=d(y)\bar n(yB)$, and the two additive measures transform by
$d(yx)\,d(yz)=|y|^2\,dx\,dz$.
The total power of $|y|$ is obtained by multiplying the inverse
Jacobian, the Borel density relative to multiplicative measure and
the inducing section: $|y|^{-2}|y|^{-1}|y|^s=|y|^{s-3}$.
By flag equivariance (Section~\ref{rev-zeta}) and \eqref{eq:spin-sph},
\begin{equation}
 \mathcal Z(s)=
 \frac{L^{\mathcal B}(s,\Sigma^\vee,\mathrm{Spin}_8)}
      {\zeta_F^{\mathcal B}(2)}
      \prod_{v\in\mathcal B} Z_v^{\rm coord}(s,W'_v,f_{v,s}).
 \label{eq:spin-product}
\end{equation}

\paragraph{Absolute convergence.}
At finite places the bounds by exterior minors from Section~\ref{rev-zeta} restrict
$x,z$ to compact sets and bound $|y|$ above. For a fixed level
the tail is bounded, uniformly in a compact set of right translates
$h$, by
\[
 |W'_v(d(\varpi^j)h)|\ll (1+j)^a q^{-j(3-18/25)}
       \qquad(j\geq 0).
\]
To verify this bound on the generic constituent of the restriction to
$\Sp_6(F_v)$, we apply the geometric lemma
to the standard module along
$d(\varpi)^2=\diag(\varpi I_3,\varpi^{-1}I_3)$ in symplectic coordinates.
Positive Levi roots pull back to positive roots under a standard
double coset representative, so the ray lies in the closed contracting
Levi chamber. For the normalized Siegel Jacquet eigenvalue $\lambda$
of $d(\varpi)$, the tempered criterion and the three signed twists imply
\[
 |\lambda|^2\le1\cdot q^{3\cdot12/25}=q^{36/25}.
\]
Hence $|\lambda|\le q^{18/25}$.
The other constituents are conjugate by $d(a)$ preserving the radical,
modulus and ray.

For the ordinary Siegel Jacquet module, let
$P(X)=\sum_{i=0}^l p_i X^i$ be a monic annihilating polynomial
for $d(\varpi)$ there. Its roots acquire the factor $q^{-3}$.
For a fixed vector, the value of $P(\Sigma^\vee_v(d(\varpi)))$ is
a finite sum of radical differences. Contraction and Whittaker equivariance make these differences vanish after sufficiently many positive translates. Hence
\begin{equation}
 \sum_{i=0}^l p_i W'_v(d(\varpi^{j+i})h)=0\qquad(j\gg 0).
 \label{eq:spin-tail}
\end{equation}
The bound follows, with a polynomial loss for repeated roots. A compact
set of translates contains only finitely many vectors, so we can take
the same starting index for all of them. At good places
the absolute spherical sum is bounded on $\operatorname{Re}s=\sigma$
by
\[
 \zeta_v(2\sigma)
 \sum_{j\geq0}\dim(V_{j\omega_3}) q^{-j(\sigma-18/25)}
 \qquad(\sigma>1+18/25).
\]
This follows from the weight polytope in \eqref{eq:spin-sph}, with dimension
a fixed polynomial in $j$. The product converges.

At infinity the estimate holds for any tempered generic $H$-module. By the \hyperref[par:whitfam]{torus bound in
Section~\ref*{app:closed}}, the estimate consists of the Borel half modulus
times polynomial logarithmic growth, with arbitrary decay in growing
simple roots and a continuous seminorm. By the exterior minor calculation
of Section~\ref{rev-zeta}, with $T=\max(1,|z|)$ and
$D=\max(1,|z|^2,|x|)$, the root sizes up to bounded ratios are $T$,
$D/T^2$ and $r=|y|T^2/D^2$.
The half modulus is comparable to $|y|^3/(TD)$. Including the radial
weight $|y|^{\sigma-3}$, we obtain
\[
 \frac{|y|^\sigma}{TD}
   =\frac{(D^2/T^2)^\sigma}{TD}\,r^\sigma .
\]
Against multiplicative measure, the remaining factors have rapid decay
at infinity and at most polynomial growth in $D,|\log r|$.
The radial integral converges locally uniformly for $\sigma>0$.
Decay in $T$ and $D/T^2$ absorbs every power of $D$ and the
$dx\,dz$ volume.

These estimates also hold on fixing $z$ in a compact set, or
fixing both $x,z$ in a compact set, for the remaining variables.
They prove continuity and holomorphy near $1$ of each local
integral.

Cusp decay and absolute convergence of the rank-one Eisenstein
series justify initial unfolding in a right half-plane. We first
perform the exchanges at fixed outer arguments. Applying the same
torus unfolding to nonnegative terms, the bounds above show that the
final absolute sum is integrable. We can therefore interchange summation
and integration in that half-plane to obtain \eqref{eq:spin-product},
and then continue near one.

\paragraph{Nonvanishing.}
For nonvanishing we use the Fourier tests in \cite[Propositions~10.4 and 12.1]{Vo97}. Here
we use the coordinate differentials and the absolute bounds at $1$. Suppose that
at some $v\in\mathcal B$ the pairing $Z_v^{\rm coord}(1,W',f_1)$
vanishes identically. By continuity, testing sections on small flag charts
shows that the inner integral vanishes at the identity for every $W'$.
The fixed identification of the Whittaker functions in Section~\ref{rev-zeta} is included in $W'$.

The successive Fourier tests of Section~\ref{rev-zeta}
lead to the following vanishing conditions:
\[
 \begin{array}{c|c|l}
 \text{right translation}&\text{multiplier}&\text{vanishing after inversion}\\ \hline
 X_{13}(c)&\bar\psi(-cz)& z=0\\
 X_{23}(c)&\bar\psi(cx)& z=x=0\\
 X_{33}(c)&\bar\psi(cy)& W'(1)=0 .
 \end{array}
\]
In the first step the only relevant Levi entry is $12=-cz$, the
lower matrix is unchanged and the upper $33$ entry is zero.
Compact-uniform integrability permits both specializations.
For the last step we use additive Fourier uniqueness after extending the
integrable density by zero at $y=0$. This contradicts genericity.

We may now choose nonzero tests of the local pairings at every $v\in\mathcal B$.
Every standard factor of the transfer is nonzero at $1$ by the
nonvanishing theorem recalled in \cite[Section~3.4]{LMM} on the line $\operatorname{Re}s=1$; the only
possible polar factors are those of trivial degree-one constituents.
Their omitted unramified factors are regular and nonzero there,
as follows from the strict real-exponent bound, and the assertion
also follows directly for the incomplete standard $L$-functions.

For the chosen data the local product is holomorphic and nonzero at
one. Thus \eqref{eq:spin-residue} and \eqref{eq:spin-product} bound
the pole order of the incomplete spin function by one. It follows
that $L_7^{\mathcal B}$ is regular and nonzero there.

Comparing \eqref{eq:spin-residue} with the residue of \eqref{eq:spin-product},
we cancel the nonzero residue of the partial zeta function. Global genericity
and local uniqueness realize each pure product
of the local Whittaker vectors (up to a scalar). For the chosen tests the period is nonzero and $m_v(f_v)\ne0$ at every
$v\in\mathcal B$. Holding all other
data fixed and varying one section and one vector proves
$Z_v^{\rm coord}(1,W',f_1)=m_v(f)J_{{\rm coord},v}(W')$ with a
continuous, nonzero $J_{{\rm coord},v}$. Equation \eqref{gbg} follows by substitution, and the stated local $S$-character follows by right translation in the global period.

At a good place the convergence proved above allows us to apply
Corollary~\ref{rev-theorem}. By the local spin factorization,
$J_{{\rm coord},v}(W'^\circ)=L_{7,v}(1)/\zeta_v(2)$, as required for
enlarging $\mathcal B$.
\end{proof}

\section{The cuspidal lift and the Whittaker formula}\label{upperassembly}
\subsection{Restriction to the symplectic group}\label{restriction}

Let $p:J=\Sp_6\longrightarrow H=\PGSp_6$ be the central isogeny,
and let $\Sigma$ be a generic cuspidal constituent from
Proposition~\ref{tower-boundary}. The standard transfer of the globally generic
cuspidal constituent of the restriction of $\Sigma$ to $J(\mathbb A)$
is $\Pi_\pi=\boxplus_{i=1}^k\Pi_i$. We use $D_\pi$
from Theorem~\ref{both}. In this subsection
we use probability measures until converting back to Tamagawa measures.
The superscript $\mathrm{prob}$ denotes the resulting Petersson pairing
or the coefficient in the corresponding Whittaker formula.

Write $J_v=J(F_v)$, $H_v=H(F_v)$ and $N_J=p^{-1}(N_H)^\circ$.
Inflating $\Sigma_v$ to $\mathrm{GSp}_6(F_v)$, the restriction
$p^*\Sigma_v$ is a finite multiplicity-free sum by
\cite{AP} (see \cite[Lemma~2.14 and Theorem~2.15]{Xu}).
Since $p:N_J\simeq N_H$, Whittaker uniqueness singles out a unique
$(N_J,\psi_{H,v}\circ p)$-generic constituent $\mathcal U_v$.
At good places $H_v=B_H(F_v)pJ_v$; restricting the spherical principal
series identifies the hyperspecial line and projects the Satake parameter
to $\mathrm{SO}_7$. By \cite[Proposition~2.14]{LM} this line is
generic, hence belongs to $\mathcal U_v$.

Put $\mathcal U=\otimes'_v \mathcal U_v\subset p^*\Sigma$ and write
$rh(j)=h(pj)$ for restriction.
\begin{lemma}[Cuspidal restriction]\label{res:cusp}
Restriction on $\mathcal U$ realizes a strongly generic cuspidal
representation $\sigma_J$ of multiplicity one in the cuspidal spectrum.
The map $r:\Sigma^\infty\longrightarrow L^2_{\rm cusp}([J])$ takes
values in the smooth vectors and preserves Whittaker periods:
$W_{rh}(1)=W_h(1)$.
\end{lemma}
\begin{proof}
As in the proof of \cite[Lemma~3.5]{LM}, the identification
of parabolic radicals and Whittaker data under $p$ gives cuspidality
and equality at one. For the actual projection, consider the multiplier
$\nu:[H]\longrightarrow C=\A^\times/(F^\times\A^{\times2})$.
The local--global principle for squares identifies the fiber
$\nu^{-1}(1)=p([J])$. Disintegrating the probability measure along $\nu$,
we obtain
\[
 \int_C\int_{\nu^{-1}(c)}|h|^2\,d\mu_c\,dc=\|h\|^2_{[H]} .
\]
The inner integral is locally constant by finite level and the
identity component at infinity, hence finite everywhere by Fubini.
For smooth $h$, decompose $h=h_{\mathcal U}+h_\perp$ orthogonally
with respect to the Petersson inner product on $\Sigma$, where
$h_\perp\in\mathcal U^\perp$. By local generic uniqueness,
$W_{h_\perp}(1)=0$, so $W_{h_{\mathcal U}}(1)=W_h(1)$.
Translating to a nonzero value at one proves nonvanishing on $\mathcal U$.
The continuous form on smooth vectors restricts to the $K_\infty$-finite
module and extends in Petersson norm by invariant duality.

The $k$ distinct orthogonal blocks of total determinant one give
$\phi\in\bar\Phi_2(J)$ by \cite[Theorems~1.1, 7.2]{CKPSS}.
Arthur's multiplicity formula \cite[Theorem~1.5.2]{Arthur}, in the
form of \cite[Theorem~3.13 and Remark~3.14]{Xu}, gives $m(\sigma_J)=1$
and the trivial global packet character. There is no outer ambiguity,
so $\sigma_J$ is strongly generic.
\end{proof}

\begin{lemma}[Self-twists and restriction of the norm]\label{res:twist}
Let $\widetilde\Sigma$ be the inflation of $\Sigma$ to $\mathrm{GSp}_6$,
with trivial central character. For the multiplier $\nu$ put
\[
 Y=\{\chi:\chi^2=1,\ \chi\text{ automorphic},\
       \widetilde\Sigma\otimes(\chi\circ\nu)\simeq\widetilde\Sigma\}.
\]
Then the cuspidal multiplicity $m(\Sigma)$ is one and $Y=D_\pi$.
On $\mathcal U$ and its dual the probability-normalized pairings satisfy
\[
 B_J^{\rm prob}(rh,rh^\vee)=|D_\pi| B_H^{\rm prob}(h,h^\vee).
\]
\end{lemma}
\begin{proof}
The general norm comparison is \cite[Lemma~3.5]{LM}. We determine
its self-twist factor and check the probability measures.
For $\chi\in Y$ the Satake parameters in $\mathrm{SO}_7(\mathbb C)$ at good
places are unchanged, but the nontrivial dual central element acts by $-1$
on the spin representation. Thus its isobaric transfer
$1\boxplus\Pi_\pi$ is twisted by $\chi$. By \cite[(4.4)]{JS},
\[
 (1\boxplus\Pi_\pi)\otimes\chi=1\boxplus\Pi_\pi.
\]
Comparing the trivial constituents, we obtain
$Y\subseteq\{1\}\cup\{\Pi_i:\deg\Pi_i=1\}\subseteq D_\pi$. In Xu's notation,
Lemma~\ref{res:cusp} gives $m_\phi=1$ and packet-character average
one on $\mathcal S_{\tilde\phi}$. By \cite[(6.3), Lemma~6.6]{Xu},
\[
 \alpha(\mathcal S_\phi)=
 \left\{\prod_{i\in I}\omega_{\Pi_i}:
 I\subseteq\{1,\ldots,k\},\ \sum_{i\in I}\deg\Pi_i\equiv0\pmod2\right\}=D_\pi .
\]
Each block occurs once. Complementary subsets have opposite parity
(total degree seven) and equal product (total determinant one).
For the restriction containing $\sigma_J$, by \cite[Lemma~5.5]{Xu},
\[
 1\le m(\Sigma)\le\bar m(\Sigma)
 =|Y|/|\alpha(\mathcal S_\phi)|=|Y|/|D_\pi|\le1 .
\]
Hence $m(\Sigma)=1$ and $Y=D_\pi$. Every self-twist is quadratic
by the central character, so $X(\widetilde\Sigma)=D_\pi$. By
multiplicity one, the automorphic spaces of $\widetilde\Sigma$ and
$\widetilde\Sigma\otimes(\chi\circ\nu)$ are orthogonal for every
automorphic character $\chi\notin D_\pi$, the condition in
\cite[Lemma~3.5]{LM}.

The surjection $\mathrm{GSp}_6(\A)^1\to H(\A)$ uses integral lifts
at good places and a scalar idele to normalize the multiplier norm.
Its central kernel modulo rational scalars is the compact norm-one
idele class group, hence probability pushes forward to probability.
The unipotent groups, characters and Haar measures agree under $p$,
with adelic unipotent quotient volume one. The probability identity of \cite[Lemma~3.5]{LM} applied to the
restriction on $\mathcal U$ is the asserted equality.
\end{proof}

\begin{lemma}[Local Whittaker forms]\label{res:forms}
Write $P_{\mathcal U_v}$ and $P_{\mathcal U_v^\vee}$ for the orthogonal
projections onto the generic summand and its dual. Denote the local
Whittaker pairings by $I_{\Sigma_v}$ and $I_{\mathcal U_v}$. With restricted
pairings and the identified characters and measures, we have
\[
 I_{\Sigma_v}(x,y)=
 I_{\mathcal U_v}(P_{\mathcal U_v}x,P_{\mathcal U_v^\vee}y)
 \qquad(x\in\Sigma_v,\ y\in\Sigma_v^\vee).
\]
The dual assertion holds with inverse character.
\end{lemma}
\begin{proof}
At finite places the stable-cutoff matrix coefficients agree on $N_H$,
and the stable form vanishes on nongeneric summands. At infinity we use the tempered induction of square-integrable-mod-center Levi data as in
\cite[Section~2.5]{LM}. Since $H_v=P_H(F_v)pJ_v$, restriction identifies
the spaces
\[
 P_J(F_v)\backslash J_v\simeq P_H(F_v)\backslash H_v.
\]
The moduli satisfy $\delta_{P_J}=p^*\delta_{P_H}$.
Thus the induced pairings \cite[(2.5)]{LM} agree under restriction, with
the restricted Levi data split orthogonally by the finite-index argument.
The lifted Weyl representative, open-cell quotient measure and Levi
unipotent integration coincide. Thus \cite[(2.6), Section~2.5]{LM}
identifies the Jacquet forms on each summand, with cross terms zero.
Restricting to the tempered summand and projecting to $\mathcal U_v$
proves the asserted identity, also with the inverse character on the dual.
\end{proof}

By Lemma~\ref{res:cusp} and Section~\ref{inf:char}, $\sigma_J$ is strongly
generic \cite[Definition~3.2]{LMM} and tempered at infinity. The character,
probability pairing, local forms and exceptional set agree with
\cite[Sections~3.3--3.5]{LMM}. By \cite[Theorem~4.1 and (3.16)]{LMM},
$a_J^{\rm prob}=2^{1-k}$. The comparison of pairings in
Lemmas~\ref{res:twist} and~\ref{res:forms} then yields
\[
 a_H^{\rm prob}=|D_\pi|a_J^{\rm prob}=2^{1-k}|D_\pi|.
\]
We absorb $|D_\pi|$ in one restricted pairing in $\mathcal B$ and use local
projection for arbitrary pure tensors. The dyadic calculation
\cite[Theorem~16.1]{LMM} applies to symplectic descent after the
character reduction in \cite[Section~14]{LMM}. In the present paper
Section~\ref{exponents} treats the exceptional lift separately.

By Kottwitz \cite[(5.1.1)]{Kottwitz},
$\operatorname{vol}([H])/\operatorname{vol}([J])=2$ for Tamagawa measure:
the dual center has order two and no nontrivial quadratic character is
everywhere locally trivial. By the simply connected Tamagawa theorem
\cite{Kot88}, $\operatorname{vol}([J])=1$, hence $\operatorname{vol}([H])=2$. Dividing $a_H^{\rm prob}$ by two, we obtain
\begin{equation}
 a_\Sigma=2^{-k}|D_\pi|.\label{eq:tag-P2}
\end{equation}

\paragraph{The standard $L$-function at $s=1$.}
At good places, applying $\mathrm{Spin}_8$ to the Satake parameter of
$\Sigma^\vee$ gives the direct sum of the trivial parameter and that
of $\Pi_\pi$. Together with the exponent bound of CKPSS
\cite[Corollary~10.1]{CKPSS}, this verifies the hypotheses of
Theorem~\ref{thm:globalbg}. Thus the upper standard $L$-function is regular
and nonzero at one. On the lower branch the weak standard transfer is
$1\boxplus\tau\boxplus\tau^\vee$, and nonvanishing of the two
cuspidal standard factors implies a simple pole at one.

\subsection{Cuspidality of the reverse lift}\label{upper-reverse-cusp}\label{app:upper-reverse-cusp}
For the lift $T_\Phi f$ of Section~\ref{r3tower}, define its transpose
\[
 U_\Phi h^\vee(g)=\int_{[H]}K_\Phi(g,h')h^\vee(h')\,dh'.
\]
For the similitude kernel, see \cite[Theorem~3.1]{GinzburgJiang01}.
For the connected kernel we need only the cuspidal constituent $\Sigma$
in the upper branch. Suppose the space spanned by the functions
$U_\Phi h^\vee$ has a nonzero proper constant term. By transitivity
there is a minimal standard Levi $M$ such that the constant term
along the corresponding standard parabolic $P$ is cuspidal. We allow all kernel vectors, all vectors of $\Sigma$ and all
translates. Thus for smaller Levi subgroups the constant terms vanish at
every argument.

To analyze this constant term, we fix finitely many $K_\infty$-finite
vectors and vary all finite components. Only finitely many infinitesimal
characters occur, by
restriction of $H$ Weyl invariants to the $G_2$ plane (Section~\ref{inf:char}).
The Cartan dual coordinate ring of $H$ is finite over its invariants,
and passage to the plane followed by $G_2$ invariants preserves module
finiteness. After integration by parts onto the cuspidal vector, the normalized
constant term is finite under the center by Harish-Chandra restriction
and finiteness of Levi invariants over $G_2$ Weyl invariants.

Solving the common finite constant-coefficient system in logarithmic
split-center coordinates $X$, we obtain expansions
\[
 \sum_{\lambda}e^{\lambda(X)}
 \sum_{|\alpha|\le N}c_{\lambda,\alpha} X^\alpha
\]
of uniformly bounded degree. We project to one exponent and take a
nonzero coefficient of maximal total degree across the family.
Translation by $Y$ multiplies it by $e^{\lambda(Y)}$.

After removing the real twist, we project onto a cuspidal summand on
the norm-one Levi with nonzero image, denoted by $\rho$ after restoring
the twist. This construction commutes with finite Levi translation.
At each good finite place, fixing the other factors and taking a nonzero
local evaluation, we obtain a map
\[
 \Pi_v\longrightarrow i_{P_v}^{G_v}(\rho_v)\otimes\Sigma_v
\]
from the minimal representation of $E_7(F_v)$, where
$i_{P_v}^{G_v}$ denotes normalized parabolic induction and
$P_v=P(F_v)$, $G_v=G(F_v)$. We use the convention of
\eqref{eq:tag-T1}. In fact one uses the normalized Jacquet action and
Frobenius reciprocity on the $G_2$ side. On the other side the compact invariance of a fixed kernel vector restricts us to a finite-dimensional fixed space of the smooth dual.

We take an irreducible quotient of the image, which has finite length since normalized induction from
$\rho$ has finite length. By Gan--Savin \cite[Theorem~15.1(ii),(iii)]{GSHowe},
its $G_2$ factor agrees with
the source in the simultaneous quotient. By the spherical Satake
transform the same $\rho$ determines the weak standard transfer of $\pi$
outside a finite set.

For the dual simple roots $\alpha$ short and $\beta$ long, the weights
are $0,\pm\alpha,\pm(\alpha+\beta),\pm(2\alpha+\beta)$.
For a maximal Levi with associated cuspidal automorphic representation
$\sigma$ of $\GL_2(\mathbb A)$, the corresponding constituents of the weak
standard transfer are determined by the following table:
\[
 \begin{array}{c|c|c}
 \text{Levi root}&\text{defining pair}&\text{constituents besides }\sigma,\sigma^\vee\\ \hline
 \beta&(\alpha,\alpha+\beta)&1,\det\sigma,(\det\sigma)^{-1}\\
 \alpha&(\alpha+\beta,2\alpha+\beta)&\Ad\sigma
 \end{array}
\]
Each defining pair is an integral basis. Here $\det\sigma$ denotes
the central character of $\sigma$. For the adjoint lift $\Ad\sigma$ to $\GL_3(\mathbb A)$
we use the general linear cuspidal support of Gelbart--Jacquet \cite[Theorem~9.3 and Remark~9.9]{GJ}.
For a torus all nonzero weights occur in reciprocal pairs.

Equality of the isobaric constituents, including real twists, follows from
Jacquet--Shalika \cite[(4.4)]{JS}, as explained in Section~\ref{center-matching}.
Every such pair either repeats or fails individual
self-duality, contradicting the distinct orthogonal blocks of
\cite[Theorem~7.2]{CKPSS}. Thus the reverse lift is cuspidal.

\subsection{Forward and reverse Whittaker coefficients}

For the bilinear Petersson pairings, the transpose $U_\Phi$ uses
the same kernel as $T_\Phi$; the adjoint for a Hermitian pairing
linear in the first argument uses $\overline{K_\Phi}$.
Integrating $K_\Phi(g,h)$ against the two cusp forms $f(g)$
and $h^\vee(h)$, we obtain
\begin{equation}
                 (T_\Phi f,h^\vee)_{[H]}=(f,U_\Phi h^\vee)_{[G]} .
 \label{eq:tag-T1}
\end{equation}
The kernel and its fixed derivatives are of joint polynomial growth
on Siegel sets, and cusp forms absorb arbitrary powers in each variable.
This proves absolute convergence.

For automorphic forms $u$ on $[H]$ and $u'$ on $[G]$, denote their Whittaker
functions with respect to $\psi_H$ and $\bar\psi_G$ by $W_H(u)$ and
$W_G^\vee(u')$, respectively. Let $c_A$ be the nonzero scalar in
the Albert expansion of Section~\ref{period:albert}. The forward
unfolding is that of Savin's appendix \cite{HKT} (see also \cite[Theorem~3.4]{GinzburgJiang01}).
By \eqref{frame:action}, with the quotient Haar measures induced by
the fixed $F$-rational differentials, for pure global
Whittaker functions and the fixed spherical data outside $\mathcal B$,
\begin{equation}
 W_H(T_\Phi f)(1)
   =\frac{c_A}{\Delta_G^{\mathcal B}}
           \prod_{v\in\mathcal B} A_v(\Phi_v,W_v)(1).
 \label{eq:tag-T2}
\end{equation}
Indeed the last scalar frequency cuts out the rank-one Albert
fiber. The upper Levi characters annihilate the contribution of the dependent triples of octonions. The open orbit is identified with $V'\backslash G$ with the compensating
$V'\backslash V$ character of Section~\ref{sec:albertR3}.
Unfolding that quotient, we pair $R\Phi$ with $W_f$.
At good places the contribution from $VK_G$ is $\operatorname{vol}K_G$.
At infinity, absolute local convergence follows from \eqref{local:W}
and \eqref{local:T} in Appendix~\ref{sec:bound}.
This unfolding uses cuspidality only on $G$, so \eqref{eq:tag-T2}
holds in both branches and for every right translate.

Ginzburg--Jiang's reverse model-comparison identity
\cite[Theorem~3.2]{GinzburgJiang01} is the corresponding quotient
integral in root coordinates. With the same evaluation scalar $c_A$
as in \eqref{eq:tag-T2}, the reverse identity is
\begin{equation}
 W_G^{\vee}(U_\Phi h^\vee)(1)
   =\frac{2c_A L_7^{\mathcal B}}{\Delta_H^{\mathcal B}}
       \prod_{v\in\mathcal B}\mathcal D_v(\Phi_v,J_{{\rm coord},v}W'_v)(1).
 \label{eq:tag-T3}
\end{equation}
To determine the scalar we identify the orbit and its measure. We take the
$X_\theta$ constant term, expand in $N_\theta/X_\theta$ and then
restrict the frequencies by $U_G$. Here $N_\theta$ is the Heisenberg
radical of $E_7$ with center $X_\theta$, and $U_G$ is the Heisenberg
radical in $G$ (Appendix~\ref{sec:pin}). Exactly the rational nilpotent
matrices of Section~\ref{sec:fil} remain.

Their coefficients are
$c_A\prod f_{\Phi_v}(X)$ by the root exchanges at the leading half-spin frequency in
Proposition~\ref{ex:phase} and rational translation. The short root acts by the
translation of \eqref{an:artwo}. The short character eliminates the contribution from $X^2=0$.
The regular orbit has stabilizer $S^0$. Sorting by the lines
$X_0+rX_0^2$ and unfolding the rational $r$-sum against the
short-root integral, we obtain
\[
 W_G^\vee(K_\Phi(\cdot,h))(1)=
       c_A\sum_{\gamma\in S(F)\backslash H(F)}
                   \prod_v Q_v\Phi_v(\gamma h_v).
\]
Integrating against $h^\vee$ and unfolding the rational cosets, we
pair $Q\Phi$ with the translated Shalika period over
$S(\mathbb A)\backslash H(\mathbb A)$. The Shalika period uses
the sign in \eqref{gbg} and the fixed quotient measure on $[S]$.

To justify the unfolding we first sum the absolute values of
the nonzero additive Fourier coefficients before the short-root
integration. On compact sets of the unipotent variables and on a
Siegel set for $h$, it is bounded by a polynomial in the height of
$h$. Indeed finite level bounds denominators on the finite compact
representatives. In the archimedean variables, repeated differentiation
along the compact additive quotient yields arbitrary decay in the
frequency, with polynomial height losses from adjoint translation
and moderate growth of each derivative.

The same estimate applies
with bounded right translates. The sum is therefore integrable
against the cusp form. Grouping terms, integrating a compact short
quotient and unfolding preserve this absolute majorant.

Once the
period is factored, the infinite-place quotient integrals are
absolutely convergent by \eqref{eq:rev-QD}, \eqref{eq:rev-QF} and the polynomial
growth of the translated continuous functional.
At each good place $Q^\circ$ has support $SK_H$ and the volume
of its image is $\zeta_v(2)/\Delta_{H,v}$ since the compact part
of $S$ has volume $1/\zeta_v(2)$. Taking the product over
$v\notin\mathcal B$ as in \eqref{gbg}, we obtain \eqref{eq:tag-T3}.
Applying the same argument at every translate determines the full Whittaker function.

\subsection{Identifying the projections}\label{upper:projections}

Assume $\pi$ is the strongly generic realization in the upper branch, tempered
at infinity. Let $P_\Sigma$ denote the chosen generic cuspidal projection
of type $\Sigma$, nonzero on $T$, and $P_{\pi^\vee,\mathrm{gen}}$ the
orthogonal projection onto $\mathcal H_{\pi^\vee}^{\rm gen}$.
The projections preserve smooth vectors by equivariance.
Fixing the input vectors away from $v$ and pairing the projected
lift $P_\Sigma T_\Phi f$ with fixed dual vectors in those factors
gives local equivariant maps into $\Sigma_v$. At infinity these
maps are continuous into the smooth representation by the derivative
bounds and the smooth projection argument of Appendix~\ref{app:growth}.

At a finite place we use smooth duality. Composing each nonzero local
map with the Whittaker functional of $\Sigma_v$ gives a nonzero
functional by irreducibility. It is proportional to
$A_v(\cdot,\cdot)(1)$ by \cite{HKT} and Frobenius
reciprocity at finite places and by Theorem~\ref{thm:fwdnew} at infinity.
By equivariance the functions $A_v$ belong to the Whittaker model of
$\Sigma_v$, with full algebraic image on $K_\infty$-finite vectors.
These are the local maps required in Theorem~\ref{fulljoin}.

The full restricted tensor Whittaker model in \eqref{eq:tag-T2} is therefore
that of $\Sigma$. For $K_\infty$-finite data, the cuspidal decompositions
are finite by the center matching above.
The images of different simple types in the Whittaker functions
are linearly independent as modules: the sum is an image of a
semisimple direct sum and its kernel is a sum of isotypic parts.
Consequently \eqref{eq:tag-T2} is the Whittaker coefficient of $P_\Sigma T$.
By \eqref{eq:adjunction-j}, continuity from Theorem~\ref{thm:globalbg}
and cuspidality of $U$, the same argument identifies \eqref{eq:tag-T3}
with the Whittaker coefficient of $P_{\pi^\vee,\mathrm{gen}}U$.
Smooth approximation extends these identities. In \eqref{eq:tag-T1}
we may therefore replace the two lifts by these projections, regardless
of their other automorphic components.

\subsection{The Whittaker formula for the upper branch}
\begin{theorem}[Upper cuspidal branch]\label{upper}
Let $\pi$ be a strongly generic cuspidal realization of $G(\mathbb A)$
(Definition~\ref{def:strong}), tempered at infinity and in the upper branch.
\begin{enumerate}
\item The coefficient in Theorem~\ref{both} is
\[
                        a_G=2^{1-k}|D_\pi|.
\]
\item For pure tensors $\Phi,\Phi'$ in the global minimal representation
and $f,f'\in\pi$, we use local pairings factoring the Petersson pairing and giving the
spherical vectors norm one at good places. Let $Z_v$ be the
Hermitian specialization of the pairing in Theorem~\ref{thm:fwdnew}
with these local pairings. For identical spherical data outside
$\mathcal B$, the Petersson pairing on the cuspidal projection $P_\Sigma$
is
\begin{equation}
 \displaystyle
 (P_\Sigma T_\Phi f,P_\Sigma T_{\Phi'} f')_{\rm Herm}
  = \frac{2|c_A|^2 L_7^{\mathcal B}}
           {\Delta_G^{\mathcal B}\Delta_H^{\mathcal B}}
      \prod_{v\in\mathcal B} Z_v(\Phi_v,f_v;\Phi'_v,f'_v).
 \label{eq:tag-N7}
\end{equation}
\end{enumerate}
\end{theorem}

\begin{proof}
To compare the Petersson scalars, we apply \eqref{pairing-P} to both sides of \eqref{eq:tag-T1}, using \eqref{eq:tag-T2}, \eqref{eq:tag-T3}.
At the places in $\mathcal B$ the quotient of the two local pairings
is $\prod_{v\in\mathcal B}\bar b_v^{-1}=1$ by
Theorem~\ref{fulljoin} and Proposition~\ref{common}. For other rational
differentials the coarea determinants satisfy the same product formula.
Since the generic image is nonzero and duality is perfect, we can choose
local tests with nonzero pairings. Cancelling, we obtain
\begin{equation}
 \frac{c_\pi^{\mathcal B}}{c_\Sigma^{\mathcal B}}
       =\frac{\Delta_H^{\mathcal B}}
                    {2\Delta_G^{\mathcal B}L_7^{\mathcal B}} .
 \label{eq:tag-N1}
\end{equation}
The adjoint representation of the dual $\mathrm{SO}_7$ is
$\bigwedge^2\mathrm{Std}_7$, with restriction
$\left.\bigwedge^2\mathrm{Std}_7\right|_{G_2(\mathbb C)}\simeq
\Ad_{14}\oplus\mathrm{Std}_7$.
For the exterior square of the symplectic transfer,
\[
 L_{H,\mathrm{ad}}^{\mathcal B}(s)=
 \prod_{i=1}^k L^{\mathcal B}(s,\Pi_i,\wedge^2)
 \prod_{i<j}L^{\mathcal B}(s,\Pi_i\times\Pi_j).
\]
The exterior-square factors are regular and nonzero at one,
since each $\Pi_i$ is orthogonal; a degree-one exterior square
factor is one. The mixed Rankin--Selberg factors are regular,
because the blocks are distinct and self-dual, and are nonzero
by nonvanishing on the line $\operatorname{Re}s=1$ (see \cite[Section~3.4]{LMM}).
All omitted unramified factors are regular and nonzero there by
the strict standard exponents.

Thus $L_{G,\mathrm{ad}}^{\mathcal B}(s)=
L_{H,\mathrm{ad}}^{\mathcal B}(s)/L_7^{\mathcal B}(s)$ continues
meromorphically near one with regular nonzero value.
Substituting in \eqref{pairing-P1} and \eqref{eq:tag-N1}, we obtain
\[
 \frac{1}{a_G}\frac{\Delta_H^{\mathcal B}}{\Delta_G^{\mathcal B}L_7^{\mathcal B}}
 =\frac{1}{2a_\Sigma}\frac{\Delta_H^{\mathcal B}}{\Delta_G^{\mathcal B}L_7^{\mathcal B}}.
\]
Thus $a_G=2a_\Sigma=2^{1-k}|D_\pi|$ by \eqref{eq:tag-P2}.
With the spherical vectors of norm one at good places, the squared
source Whittaker scalar is $1/c_\pi^{\mathcal B}$. The target pairing pulls
back to $Z$ by Section~\ref{join}. The multiplier in \eqref{eq:tag-N7} therefore follows from \eqref{eq:tag-N1},
\[
 \left|\frac{c_A}{\Delta_G^{\mathcal B}}\right|^2
 \frac{c_\Sigma^{\mathcal B}}{c_\pi^{\mathcal B}}
 =\frac{2|c_A|^2 L_7^{\mathcal B}}
 {\Delta_G^{\mathcal B}\Delta_H^{\mathcal B}} .
\]
Rescaling the entire minimal embedding to $c_A=1$ leaves the
numerical factor $2$. The identity holds for every normalization.
\end{proof}

\begin{remark}
For fixed $\Phi,\Phi'$ the identity computes the projected composition
in a weak pairing. Covariance translates $\Phi$ together with $f$, so
Schur's lemma does not give a scalar operator for fixed kernel data.

For another isometric embedding of the same representation, projection
onto the strongly generic line in the multiplicity space has norm $t$,
giving the coefficient $t^2a_G$ in the Whittaker period formula.
\end{remark}

\section{The Siegel boundary and its cuspidal transpose}\label{sec:lower}
\subsection{The boundary Whittaker function}\label{sec:eisen}

We evaluate the Whittaker function of the noncuspidal $E_7$ lift on $H$
using the intertwining relation at zero. The related equivalence in
\cite[Theorem~3.7]{GinzburgJiang01} concerns $\PGL_3\times G_2$ in $E_6$.
We assume that the source is tempered at infinity and use the paired
basis of Section~\ref{rev-zeta}.

Write $P=MN$ for the Siegel parabolic of $H$,
$N=n(\operatorname{Sym}_3)$, and $D$ for the Albert radical of $E_7$.
The Siegel Levi coordinate $j$ of Section~\ref{r3tower} identifies
$M\simeq\GL_3$: its kernel on the similitude Levi is exactly the scalar
torus, and it is onto (take $g={}^ta^{-1}$, $\nu=(\det a)^{-1}$ for $j=a$).
We have $\delta_P=|\det j|^2$ and retain the notation $d(y)$ for the
center and $m(g)$ as above. We identify $M/Z_M$ with $\PGL_3$ by
$[g,\nu]\mapsto[g]$,
so that the inducing representation labelled $\tau$ acts by
$\tau(g)$, even if its expression in the $j$-coordinate is dual.

Let $T=T_\Phi f$ with $f$ in
a globally generic cuspidal realization whose weak standard transfer
is $1\boxplus\tau\boxplus\tau^\vee$ for a cuspidal representation
of $\PGL_3$. Nothing below depends on which member of
$\{\tau,\tau^\vee\}$ is called $\tau$. The normalized Siegel constant
term is
\[
 C(h)(g)=\delta_P(m(g))^{-1/2}\int_{[N]}T(nm(g)h)\,dn.
\]
Its $\tau$-projection is $C_\tau(h)=\operatorname{pr}_\tau C(h)$,
computed by Petersson pairing against cusp forms on $[\PGL_3]$. All these pairings converge.
\begin{theorem}[Whittaker function of the noncuspidal theta lift]\label{thm:eisen}
For $T$, $C$ and $C_\tau$ as above, with $K_\infty$-finite data, one has:
\begin{enumerate}
\item Let $E(s,F)$ denote the ordinary Eisenstein series for normalized
induction from $\tau(g)|\det j|^s$, with a flat section extending $F$
at zero. With $e_\tau$ as in Theorem~\ref{both}, the Whittaker functions satisfy
\begin{equation}\label{eisen-whit}
 W_H(T)=e_\tau^{-1} W_H(E(0,C_\tau)).
\end{equation}
\item For a decomposable $F$ in the induced model, we use the global
Whittaker functions of its inducing cusp forms, taken with respect to
$\psi_3$. Put
$w_P=\left(\begin{smallmatrix}0&J_3\\-J_3&0\end{smallmatrix}\right)$,
where $J_3=(\delta_{i,4-j})$ is the antidiagonal permutation matrix of size
three, and let $dC$ be the product measure over the six independent entries.
The local functional $\lambda_{\mathcal I,v}$ is characterized by
Whittaker equivariance and, on compact tests in the open cell, by the integral
\[
 \int_{\operatorname{Sym}_3(F_v)}
  F_v(w_P n(C))(1)\bar\psi_v(C_{33})\,dC.
\]
Write $F_v^\circ$ for the spherical section with inducing Whittaker
value one. With this tensor identification and $F_v=F_v^\circ$
outside $\mathcal B$,
\begin{equation}\label{eisen-whit-local}
 W_H(E(0,F))(1)=
 \frac{\prod_{v\in\mathcal B}\lambda_{\mathcal I,v}(F_v)}
 {L^{\mathcal B}(1,\tau)L^{\mathcal B}(1,\tau^\vee)}.
\end{equation}
\item As a function of $g$, $C(h)$ descends to $[\PGL_3]$. Its
constant-term integral is obtained using the full $[D]$ average of
the kernel in place of the $[N]$ average, as in Proposition~\ref{directex}.
\end{enumerate}

For general smooth sections at zero, the right side of
\eqref{eisen-whit} is understood by continuously extending only the
Whittaker function from $K_\infty$-finite sections.
\end{theorem}

\begin{proof}
By Proposition~\ref{tower-boundary} the normalized Siegel
term is cuspidal on the connected Levi quotient and invariant
under the adelic center. Cusp decay makes the projection
absolutely convergent, so $C_\tau$ is a section at $s=0$.

\paragraph{Cuspidal support.}
For $K_\infty$-finite vectors, $T$ is finite under the infinitesimal
center by Section~\ref{inf:char} and has moderate growth by
Appendix~\ref{app:growth}. By \eqref{tower-ct} and transitivity its
only possible proper standard constant term is the Siegel one,
with cuspidal normalized term $C$ of central exponent zero.
Thus $T$ is a tempered automorphic form in the sense of Delorme
\cite[Proposition 3.6]{Delorme}, and its weak Siegel term equals
its full Siegel term.

At almost every finite place the lift factors, on varying the local data,
through the smooth big lift of $\pi_v^\vee$. By
\cite[Theorem 15.1(ii)]{GSHowe} the latter has finite length and
only one irreducible quotient type. Its generalized Bernstein character is therefore unique: distinct
generalized eigenspaces would have distinct simple quotients. The spherical generic subquotient of
\cite{HKT} identifies this character in the
unramified block with the Satake parameter under
$G_2(\mathbb C)\to\operatorname{Spin}_7(\mathbb C)$, unchanged by
dualizing the source.

By equivariance of constant terms and Levi projections, the weak standard
transfers satisfy
$1\boxplus\eta\boxplus\eta^\vee\simeq1\boxplus\tau\boxplus\tau^\vee$
for every cuspidal type $\eta$ of $C$ (Section~\ref{center-matching}).
By isobaric uniqueness, $\eta\simeq\tau$ or $\tau^\vee$.

\paragraph{The intertwining operator at zero.}\label{lower:intertwining}
We first take $K_\infty$-finite flat sections $F$ in the sum of these two inducing
spaces, counting a self-dual type once. The ordinary Eisenstein sum
$E(s,F)$ is holomorphic on $\Re s=0$ by Langlands
\cite[Corollary to Lemma 7.6, Appendix II, p.~173 of the IAS text]{LanglandsEis}.
Indeed the Levi data are unitary cuspidal, hence discrete modulo center,
with fixed finite level. In his notation $\delta=\delta_P^{1/2}$
and the variable twist $|\det j|^s$ is unitary on that line.

For meromorphic continuation in the space of functions of uniform moderate
growth, the functional equations and the constant term, we use \cite[theorem of Section~2.3, (1), (3)--(5),
and (6.17)]{BernsteinLapid}. Pointwise regularity forces every polar coefficient
in this space to vanish. With $u=\log|\det j|_{\mathbb A}$ the
normalized Siegel constant term is
\[
 e^{su}F+e^{-su}\mathcal M(s)F .
\]
Here $\mathcal M(s)$ is the standard global intertwining operator
in the constant term of the ordinary Eisenstein series. It exchanges
the inducing data $(\tau,s)$ and $(\tau^\vee,-s)$. By compact unipotent averaging, $\mathcal M(s)F$ is regular on the unitary axis.
The other maximal parabolics are not associate to $P$, and smaller
terms vanish by Levi cuspidality.

To prove invariance under the intertwining operator at zero, we apply \cite[Theorem 7.1(i)]{Delorme} to $E(s,F)$ and $T$.
The whole-group term uses only the discrete part of the first entry
by the definition after \cite[(3.7)]{Delorme}. It vanishes by \cite[(4.6)]{Delorme} since $P\ne H$.
By \cite[(4.3)]{Delorme} only the Siegel term remains. In \cite[(7.8)]{Delorme} its half-line
$u\le u_0$ has measure $c\,du$ for a single $c>0$. Integrating the
two exponentials in their respective half-planes and continuing, we obtain
\[
 \frac{c}{s}\left(e^{su_0}(F,C)-e^{-su_0}(\mathcal M(s)F,C)\right),
\]
with norm-one Levi and compact-picture Hermitian pairing linear in
the first entry. Write $M_0=\mathcal M(0)$. By analyticity, the residue of the
preceding expression at zero vanishes, so
\[
 ((1-M_0)F,C)=0\quad(\forall F).
\]
The same calculation with $T=E(0,F')$ shows that
\[
 \operatorname{im}(1-M_0)\perp\operatorname{im}(1+M_0).
\]
Since $M_0^2=1$ by the functional equation, it follows that $M_0C=C$.
Hence $T-\tfrac12 E(0,C)$ is cuspidal. At good places both inductions have standard
Satake parameter $1\oplus t_\tau\oplus t_\tau^\vee$, so the corresponding generalized
eigencharacters persist for Hecke operators from invariant polynomials
on $\mathrm{SO}_7$. At fixed level and compact types the center-finite
difference lies in a finite sum of irreducible cuspidal constituents with these parameters.

If the difference had a nonzero Whittaker function, it would have
a generic cuspidal constituent on $H$ whose restriction to $\Sp_6(\mathbb A)$
has a globally generic cuspidal constituent, by Section~\ref{center-matching},
contradicting
\cite[Theorem 7.2]{CKPSS} and isobaric uniqueness (repetition or a
non-self-dual pair). Thus
\[
 W_H(T)=\tfrac12 W_H(E(0,C)).
\]
If $\tau\not\simeq\tau^\vee$, then $C_{\tau^\vee}=M_0 C_\tau$
and the functional equation identifies $E(0,C_{\tau^\vee})$ with
$E(0,C_\tau)$. If $\tau\simeq\tau^\vee$, then $C=C_\tau$.
In either case $E(0,C)=2e_\tau^{-1}E(0,C_\tau)$, proving
\eqref{eisen-whit}.

\paragraph{Whittaker evaluation of the boundary.}
For $\Re s$ large, we unfold over the compact quotient of the maximal unipotent subgroup.
A shortest left-Levi coset representative sending no simple root into
the positive inducing radical satisfies $w_{0,M}w=w_{0,H}$. Every other
cell integrates a nontrivial character on the radical. The open-cell term is the symmetric integral of the Levi Whittaker function.

The inducing
cusp forms are bounded modulo center for compact flag representatives,
so the integral converges absolutely for the real dominant Eisenstein weight.
It factors as the open Jacquet integrals at $t=2s$.
At a good place with Satake eigenvalues $a_i$ of $\tau_v$, the ratio
of the Borel and Levi Jacquet products is computed by the spherical
Whittaker formula \cite[Corollary~5.3 and Theorem~5.4]{CS}, as in
\cite[proof of Proposition 2.14]{LM}:
\[
 \prod_i(1-q^{-1-2s}a_i)\prod_{i<j}(1-q^{-1-4s}a_i a_j).
\]
Indeed induction in stages splits the open integral into Levi and
symmetric integrations with unit Jacobian. We first take generic strictly dominant characters and then continue in the unramified characters.
The spherical Levi Jacquet value is nonzero for these generic spherical
data. The dual roots are $e_i,e_i+e_j$, $\prod_i a_i=1$ and
$\det j(m(g))=(\det g)^2$. Since the symmetric lattice has volume one,
the product of the normalized spherical Jacquet values outside
$\mathcal B$ is
$\big(L^{\mathcal B}(1+2s,\tau)L^{\mathcal B}(1+4s,\tau^\vee)\big)^{-1}$.

At places in $\mathcal B$, we use the archimedean continuation in
Section~\ref{app:closed} and, at finite places, Laurent polynomiality
in $q^{t/2}$ proved there by the flag filtration. For $\Re s$ large these
are the absolute integrals by open-cell restriction and uniqueness.
The regularity just established and general-linear nonvanishing at one
allow us to continue the scalar identity and specialize at zero. This
proves
\eqref{eisen-whit-local} at the identity for $K_\infty$-finite sections.
With the finite level and the spherical sections outside $\mathcal B$ fixed, the product extends the
Whittaker functional continuously to smooth sections, uniquely by
compact-type density.

\paragraph{Right translates.}
For $K_\infty$-finite data we differentiate the flat family by any monomial
in the archimedean enveloping algebra. This yields a finite sum of
flat sections with polynomial coefficients in $s$, by differentiating
the Iwasawa factors in the compact picture. Right differentiation
commutes with summation in the convergence region and hence by
continuation at zero. On the product side, we apply the continuous
functional to the translated section. For the global and factorized
Whittaker functions $W_1,W_2$, we thus have
$(R(D)W_1)(1)=(R(D)W_2)(1)$ for every $D$ in the archimedean
enveloping algebra, acting by right differentiation.

Both functions are smooth, right $K_\infty$-finite and finite under the
infinitesimal center, by normalized induction on the local side and
differentiation under the compact unipotent integral on the global side.
Let $\Omega_H$ and $\Omega_{K_\infty}$ be the Casimirs formed using the
Killing form of the real semisimple group. By the Cartan decomposition,
$\Omega_H-2\Omega_{K_\infty}$ is elliptic.
Since the two operators commute and each acts finitely on either
function, $p_i(\Omega_H-2\Omega_{K_\infty})W_i=0$ for some nonzero
polynomials $p_i$ ($i=1,2$). Analytic elliptic regularity proves real analyticity, including for
complex groups viewed over the reals. Thus the functions agree on the identity component. Compact
representatives of other components
and finite translates preserve compact finiteness, giving equality
everywhere. Finally, continuity of the section map (Appendix~\ref{app:growth}) extends the identity to smooth theta data.

\end{proof}

\subsection{The transpose of the Albert constant term}\label{sec:lowerct}

With $P$ and $D$ as in Section~\ref{sec:eisen}, we use the paired
coordinates $m_3(a)=\diag{}(a,a^{-t})$ for
$a\in\GL_3$. The corresponding map to the adjoint Levi
of $P$ is the usual projection to $L_3$. We have
$\delta_P(m_3(a))^{1/2}=|\det a|^2$ and
$\delta_P(d(y))^{1/2}=|y|^3$. We use the character $\psi_3$ of $U_3$ and the fixed kernel $K_\Phi$,
so the $E_6$ term inherits its normalization.

\paragraph{Separating the central exponents.}
For the constant term $\mathcal C_\Phi$ of \eqref{tower-ct} on the
Albert Levi, fix a finite place $v_0$ and choose
$z=d(\varpi_{v_0})$. On the top quotient of ordinary $D$-coinvariants in
\cite[Proposition 13.5(1)]{GSHowe}, the normalized action is
\[
 Z=\delta_P(z)^{-1/2}\Pi_{\rm p}(z)=
 \begin{cases}
 1&\text{on the minimal }E_6\text{ term},\\
 \lambda=|\varpi_{v_0}|^3&\text{on the one-dimensional term}.
 \end{cases}
\]
Here $\lambda$ is the absolute determinant in their $\bigwedge^2$
identification of the Siegel Levi with $\GL_3$. We use the Siegel
modulus throughout. Put $e_{E_6}=(Z-\lambda)/(1-\lambda)$ and define
\begin{equation}
 K^D_\Phi(g,a)=\delta_P(m_3(a))^{-1/2}
                 \mathcal C_{e_{E_6}\Phi}(g m_3(a)).
 \label{eq:tag-D0}
\end{equation}
The argument $a$ in \eqref{eq:tag-D0} descends to $[L_3]$. Here and below
a matrix lift of $a$ may be used wherever the expression
is independent of that lift.

Indeed $d(y)$ belongs to the center of the Albert Levi, as it
acts by the scalar $y$ on all of $D$. A second projection to the one-dimensional term at a different finite
place $w$ would produce an automorphic function on the Albert Levi
invariant on the right by all its derived root subgroups at $w$. Such a function is
right invariant by these subgroups at every place. To see this, we translate the argument arbitrarily, use invariance under the
normal subgroup generated by the roots at $w$ and left rational
invariance, then use density of $F$ in $\mathbb A^{w}$ in each
root coordinate.

Left invariance under all adelic root subgroups so obtained implies right invariance by normality. This
contradicts the nontrivial irreducible minimal term at $v_0$
unless the function is zero: the map on that local term would
factor through its trivial quotient under the simply connected
derived group. Thus the normalized center acts trivially at
every finite place. By rational central invariance, density of $F^\times$ at the infinite
places and the product formula for the modulus, the assertion holds
there as well.

The summand annihilated by $e_{E_6}$ at $v_0$ is itself invariant under the
derived root subgroups everywhere by the same argument. Its
$G$ Whittaker coefficient and its pairing with a cusp form
of $G$ vanish. Accordingly $e_{E_6}$ can be omitted in either operation.
This also proves independence of the auxiliary place for those
operations.

\begin{theorem}[Albert constant term and lower Whittaker function]
\label{thm:lowerct}
Let $\tau$ be a cuspidal automorphic representation of $L_3(\mathbb A)$,
and let $h^\vee\in\tau^\vee$ have global Whittaker function
$\prod_v W^\vee_v$ with respect to $\overline{\psi_3}$, normalized to have
spherical value one at almost all places. Suppose $\Phi$ is decomposable in the global minimal
representation and $\mathcal B$ is sufficiently large for these data,
as in Section~\ref{main}.
Then:
\begin{enumerate}
\item The function
\[
 U^D_\Phi h^\vee(g)=
   \int_{[L_3]} K^D_\Phi(g,a)\,h^\vee(a)\,da
\]
defined using Tamagawa measure is cuspidal.
\item At each place put
\begin{align}
 q_{\Phi_v}(a)
 &=|\det a|^{-2}\int_{F_v^3}
 Q_{\rm p}\Phi_v\big(n(C(b_1,b_2,b_3))m_3(a)\big)\,d^3 b ,
 \notag\\
 \mathcal D_{3,v}(\Phi_v,W^\vee_v)
 &=\int_{U_3(F_v)\backslash L_3(F_v)}
              q_{\Phi_v}(a)W_v^\vee(a)\,d\dot a .
 \label{D1}
\end{align}
With $c_A$ the scalar in the Albert expansion of
Section~\ref{period:albert}, the Whittaker coefficient satisfies
\begin{equation}
 W_{\bar\psi_G}(U^D_\Phi h^\vee)(1)
  =\frac{c_A}{\Delta_3^{\mathcal B}}
       \prod_{v\in\mathcal B}\mathcal D_{3,v}(\Phi_v,W^\vee_v).
 \label{D2}
\end{equation}
The formula at $g$ is obtained by replacing $\Phi$ by $\Pi(g)\Phi$.
The function $q_{\Phi_v}$ has left character $\psi_{3,v}$.
Both integrals in \eqref{D1} are absolutely convergent, the first at
each fixed $a$.
\end{enumerate}
\end{theorem}

\begin{proof}
\textit{The local integral.}
For a nilpotent three-by-three matrix $Y$ write
\[
 L_\Phi(Y)=\int_{B'{}^t=-B'}
 f_\Phi\left(\begin{pmatrix}Y&B'\\0&Y^t\end{pmatrix}\right)dB'.
\]
We take $Y_0=E_{12}+E_{23}$.
We use the three entries above the diagonal as coordinates. The integral is the
restriction of a Schwartz function on matrix space. At finite
places this follows by extending the compact locally constant
chart function from the closed nilpotent fiber. At infinity we use \eqref{an:arone}. In paired coordinates $X_0$ becomes
$\diag(Y_0,Y_0^t)$. For $Y=Y_0+rY_0^2$, the changes of variables
and their absolute Jacobians are as follows:
\[
 \begin{array}{c|c}
 &\text{absolute Jacobian}\\ \hline
 (YC-CY^t)_{12,13,23}=(b_1+rb_2,b_2+rb_3,b_3)&1\\
 B'\mapsto a^{-1}B'a^{-t}\quad\text{under }m_3(a)^{-1}&|\det a|^{-2}.
 \end{array}
\]
The integral defining $q_\Phi(a)$ therefore becomes
\begin{equation}
 q_\Phi(a)=\int_k
     L_\Phi\big(a^{-1}(Y_0+rY_0^2)a\big)\psi(r)\,dr
 \quad (k=F_v).
 \label{eq:tag-D3}
\end{equation}
By these changes of variables, the integral converges absolutely
even before integration in $r$ in \eqref{eq:rev-Q}. Central invariance and the stated left character follow by conjugating $Y_0$.

For $a=\diag{}(a_1,a_2,a_3)k_0$ set
$p=a_2/a_1,\ t=a_3/a_2$. Denote by $L_{k_0}(p,t,s)$ the
restriction to the $k_0$-conjugate of
$pE_{12}+tE_{23}+sE_{13}$. Formula \eqref{eq:tag-D3} is
$|pt|^{-1}\widehat L_{k_0}(p,t,(pt)^{-1})$ with positive
Fourier sign in the last coordinate. These Schwartz functions
are bounded uniformly in Schwartz seminorms as $k_0$ varies
over a maximal compact subgroup. The three arguments control
$p,t$ and their inverses polynomially. Consequently $q$ is
compact modulo $U_3$ at finite places and decays faster than
every power of the diagonal height at infinity. This proves
the convergence in \eqref{D1}, including with any moderate Whittaker
function at infinity.

For the normalized spherical vector at a good place the condition on the three coordinates
in $L_{k_0}$ is integrality. The
Fourier formula then requires $p,t$ to be units. Hence $q$
is supported on $U_3K_{L_3}$ and equals one on $K_{L_3}$.

\textit{Two expansions.}
Let $D^+,D^0,D^-$ be the positive, zero and negative parts of $D$
under $\theta^\vee$, respectively (Section~\ref{sec:albertR3}).
We take the $(U_G,\bar\psi_G)$ coefficient of $\mathcal C_\Phi$
before introducing the short root. The result does not change
if the $D$ integral is replaced by its restriction to $D^+D^0$.
Indeed, we expand the latter constant term in the remaining $D^-$
coordinates.

Each nonzero surviving frequency in $D^*$ has
$\theta^\vee$-degree $+1$, the top degree. It is fixed by $U_G$,
all of whose root degrees are strictly positive. The nonzero
Albert coefficients are rank-one evaluations by \cite{HKT}.
Thus each such coefficient is invariant under $U_G$ by
the geometric action. The nontrivial long-root character makes its integral vanish.

We reorder the resulting integration as $[D^+U_G]$ first, then
$[D^0]$. Commutators of $D^0$ with $U_G$ are in $D^+$.
As in Proposition~\ref{common}, we expand after the $X_\theta$
constant term along $N_\theta/X_\theta$. The surviving
frequencies are exactly the block matrices in $L_\Phi(Y)$
with $Y^3=0$, $B'{}^t=-B'$, all rational. For fixed $Y$
the $D^0$ action translates all three skew entries. With
$M=F^2\otimes F^3$ as in Section~\ref{ex:coordinates}, the graph meets $M$ in
$T=\{(v,Yv)\}$. Projection of the graph to $M^*$ is
$T^\perp$. Its remaining coordinates form a skew map
$T^\perp\to M/T$, with $M/T$ identified by
$(v,w')\mapsto w'-Yv$. The action of $\bigwedge^2 M$ adds
its projection to $\bigwedge^2(M/T)$, with exact sequence
\[
 0\longrightarrow T\wedge M\longrightarrow \bigwedge^2 M
  \longrightarrow \bigwedge^2(M/T)\longrightarrow 0.
\]

The stabilizer contributes the trivial character,
by the geometric spin action at finite places and rational
invariance and weak approximation at infinity. Equivalently
the shear on the graph leaves the fixed first character
coordinate unchanged and acts by translation in these three
coordinates. We unfold the rational $B'$ sum against $[D^0]$.
The stabilizer has adelic quotient volume one and the
rational linear Jacobians have product one. We obtain
\[
 c_A\sum_{\substack{Y\in M_3(F)\\Y^3=0}}\prod_v L_{\Phi_v}(Y)
\]
at the identity by Proposition~\ref{ex:phase}. Both expansions
are absolutely summable on compact parameter sets by the
finite-level and integration-by-parts argument in Section~\ref{period:albert}.

After translation by $m_3(a)$ and normalization by $|\det a|^{-2}$,
the determinant in \eqref{eq:tag-D3} cancels this factor, replacing $Y$
by $a^{-1}Ya$. Translation by $x_\alpha(t)$ on the right
replaces $Y$ by $Y+tY^2$ by \eqref{an:artwo} and the finite chart
action. On skew entries the extra operator
$B'\mapsto B'+t(YB'+B'Y^t)$ has determinant one, since the
two commuting summands of its linear increment are nilpotent
on all matrices and their sum preserves skew matrices.

We now integrate $t$ over $F\backslash\mathbb A$ against $\psi(t)$.
If $Y^2=0$, then $Y+tY^2=Y$ and
$\int_{F\backslash\mathbb A}\psi(t)\,dt=0$, so these terms vanish.
Each regular $Y$ has a rational
cyclic basis and is conjugate to $Y_0$. Its centralizer in
$L_3$ is the kernel in $U_3$ of $u\mapsto u_{12}-u_{23}$,
by the polynomial description of the centralizer.
Consequently the rational regular matrices occur once as
$\gamma^{-1}(Y_0+rY_0^2)\gamma$ for
$\gamma\in U_3(F)\backslash L_3(F)$, $r\in F$, after
choosing representatives. Unfolding $r$, we obtain
\begin{equation}
 W_{\bar\psi_G}\big(K^D_\Phi(\,\cdot\,,a)\big)(1)
   = c_A\!\!\sum_{\gamma\in U_3(F)\backslash L_3(F)}
                 \prod_v q_{\Phi_v}(\gamma a).
 \label{eq:tag-D4}
\end{equation}
Before unfolding, finite coordinates bound denominators. For fixed
$a$ and $t$ in a compact fundamental set,
\[
 Y\mapsto Y+tY^2,\qquad Z\mapsto Z-tZ^2
\]
are inverse with uniformly bounded coefficients. Schwartz decay and lattice counting imply absolute uniform convergence.

To obtain the transpose Whittaker coefficient, we pair \eqref{eq:tag-D4} with $h^\vee$. The pairing defining $U^D$ and the
compact unipotent integral commute by moderate growth and
cusp decay. For the remaining unfolding one may use absolute
values in \eqref{eq:tag-D4} after the Fourier integration. The cusp form
is bounded, $[U_3]$ has volume one, and the absolute product
of the $q$ functions is integrable on
$U_3(\mathbb A)\backslash L_3(\mathbb A)$ by the local
bounds.

At good places the local integrals equal
$\mathrm{vol}(K_{L_3})=\Delta_{3,v}^{-1}$, with
$\mathrm{vol}(U_3(\mathcal O_v))=1$. Thus unfolding identifies the Whittaker function of $h^\vee$ with respect to $\overline{\psi_3}$ and yields \eqref{D2}. In particular neither the component involution nor a residue of $\zeta_F(s)$
contributes a factor to the transpose defined by $K^D_\Phi$.

\textit{Cuspidality.}
We apply the minimal-support argument to the connected constant term itself.
We begin with $K_\infty$-finite algebraic data at infinity. The functions
are smooth of moderate growth with uniform polynomial bounds
for each fixed derivative by reduction theory and cuspidal decay.
Indeed on a Siegel set of $L_3$ the representatives $m_3(a)$ can
be chosen of polynomial height, by lifting diagonal ratios and
compact factors. The result is $K_\infty$-finite on $G$, and is
finite under the archimedean enveloping algebra center of $G$.
The latter assertion follows from the $E_7$ center relation in
Section~\ref{inf:char}.

The ring of invariants
for $G$ is finite over the image of the $H$ center, by restricting
the finite Cartan quotient to the infinitesimal-character plane.
An $H$-central element acts on \eqref{eq:tag-D0} by its normalized
Harish-Chandra restriction to the Siegel Levi: terms with a
leftmost Siegel radical derivative integrate to zero since
this radical is contained in $D$, and the normalizing factor
is precisely $\delta_P^{-1/2}$. More explicitly one uses the
projection modulo $\mathfrak n_P U(\mathfrak h)$ for a central
element, whose remaining terms are in the Levi enveloping
algebra by split central weight.

At a Levi point the leftmost
radical derivative on the translated vector is along a left
radical translation after conjugating by that point.
The restricted center acts through the trivial normalized
central character and the fixed infinitesimal character of
$\tau$, by integration by parts against $h^\vee$.
The argument applies to both Lie factors at a complex place.

For a nonzero proper constant term, we apply the minimal Levi argument of Section~\ref{upper-reverse-cusp}. Here the center
finiteness just proved also passes to the normalized constant
term by Harish-Chandra restriction. On a minimal such Levi $M'$ we select a highest polynomial coefficient of one split-center
exponent and project onto a cuspidal summand modulo the positive
center, restoring its real twist. These operations commute with the finite-place action and select a
single datum $\rho$. Fixing the other variables and applying smooth
duality and normalized Frobenius reciprocity, we obtain at almost
every finite place a nonzero map
\[
 \Pi_{E_6,v}\longrightarrow
          i_{P'_v}^{G_v}(\rho_v)\otimes\tau_v.
\]
Here the $D$ quotient and normalization are exactly \eqref{eq:tag-D0}.
In the $L_3$ coordinate of Gan--Savin one may have $\tau_v^\vee$
instead, since $a\mapsto\bigwedge^2 a$ induces the outer
involution on the adjoint group. This has no effect on the
result. We take a simple quotient of the finite-length image.
By Gan--Savin~\cite[Theorems 8.2(i),(ii) and 8.5]{GSHowe}, its $G$ parameter
is the $\SL_3$ inclusion of the spherical parameter
of $\tau_v$ at good places. For this identification we use finite-index induction
from $L_3$ to the extension by the involution. For a self-dual
unramified determinant-one triple there is an eigenvalue one,
so the negative extension has zero lift.

The positive lift is
the specified spherical representation (equivalently the
unramified correspondence of Gan--Savin~\cite[Corollary 12]{GS04}). In particular
this simple quotient is spherical. Thus the unramified parameters from
$\rho$ match the weak standard transfer $1\boxplus\tau\boxplus\tau^\vee$
at almost all places.

By the two maximal-Levi weight decompositions in
Section~\ref{upper-reverse-cusp}, the transfer from a maximal Levi contains
$\sigma\boxplus\sigma^\vee$, with $\sigma$ cuspidal of degree two
(including the real twist). For a torus it is a sum of characters.
Neither can be $1\boxplus\tau\boxplus\tau^\vee$, even if
$\tau\simeq\tau^\vee$, by isobaric uniqueness with twists as in
Section~\ref{center-matching}. This proves cuspidality for the
$K_\infty$-finite algebraic data. Each compact radical integral is continuous by
rapid cusp decay, so $U^D_\Phi h^\vee$ is cuspidal for smooth data by density.
\end{proof}

By Theorem~\ref{thm:eisen} on the full Albert constant term,
the exact transpose relation is
\begin{equation}
  (C_\tau(h),h^\vee)_{[L_3]}
       =(f,U^D_{\Pi_{\rm p}(h)\Phi}h^\vee)_{[G]} .
 \label{eq:tag-D5}
\end{equation}
Indeed the term omitted by $e_{E_6}$ in \eqref{eq:tag-D0} pairs to zero, and both cuspidal factors absorb the polynomial growth of the projected kernel. The $L_3$ measure here is Tamagawa, of volume three \cite[(5.1.1)]{Kottwitz}.

\section{Siegel induction and the Whittaker formula}\label{sec:lowernorm}
\subsection{The Shalika functional on Siegel induction}\label{sec:closed}\label{app:closed}
We work locally in the paired basis of Section~\ref{r3tower}. Let $P$ be
the Siegel parabolic of $H$, with Levi elements
$m(A,\nu)=\diag{}(A,\nu A^{-t})$ modulo scalars. Put
$e(m)=|\det A|\,|\nu|^{-3/2}$. The modulus formula of
Section~\ref{sec:eisen} gives $\delta_P=e^4$.
For $\tau$ on $\PGL_3(k)$ we use the normalized induction
\[
 \mathcal I_t=\operatorname{Ind}_P^H(\tau^\vee([A])e^t).
\] Let $\lambda$ denote a nonzero Whittaker
functional on $\tau^\vee$ for $\overline{\psi_3}$.
With the antidiagonal permutation matrix $J_3$ of Section~\ref{sec:eisen}, we use
$w_0=\left(\begin{smallmatrix}0&-J_3\\J_3&0\end{smallmatrix}\right)
=\Delta_{\rm p}(w_2)$ and $w_2=\left(\begin{smallmatrix}0&-1\\1&0\end{smallmatrix}\right)$.
We normalize the Jacquet integral on the open cell by
\begin{equation}
 W_{F_t}(h)=\int_{\operatorname{Sym}_3(k)}
        \lambda(F_t(w_0 n(C)h))\psi(C_{33})\,dC .                 \label{eq:tag-I1}
\end{equation}
At $t=0$ this means the canonical extension from compact open-cell
sections. The induced character is $\bar\psi_H$, since
$u\mapsto J_3 u^{-t}J_3$ preserves $u_{12}-u_{23}$.
For symmetric matrices we take one additive measure for each independent entry.
The parameter $t$ equals twice the Eisenstein parameter of
Theorem~\ref{thm:eisen}.

\begin{theorem}\label{thm:closed}
Suppose that $\tau$ is an irreducible generic unitary
representation of $\PGL_3(k)$, tempered if $k$ is
archimedean. Put $M(p,q,r)=\left(\begin{smallmatrix}p&q&r\\q&r&0\\r&0&0\end{smallmatrix}\right)$
and $B_S=P\cap S$, and write $A(s)$ for the two-by-two unipotent coordinate of $S$.
For all smooth $F\in\mathcal I_0$, the following integrals are absolutely
convergent and equal:
\begin{align}
 J_{\rm coord}(W_F)
 &:=\int_{k^\times\times k^2}
 W_F(d(y)\bar n(B(x,z)))|y|^{-2}\,dx\,dz\,\frac{dy}{|y|}
 \notag\\
 &=\int_{k^3}\lambda(F(w_0n(M(p,q,r))))\,dp\,dq\,dr                 \label{eq:tag-I2}\\
 &=\int_{B_S\backslash S}\lambda(F(s))\psi(\tr{}A(s))\,d\dot s .
 \label{eq:tag-I3}
\end{align}
The quotient integral in \eqref{eq:tag-I3} is on densities.
The functional $J_{\rm coord}$ on the Whittaker image of $\mathcal I_0$
transforms by the dual Shalika character, and the full zeta integral
with the coordinate measures at $1$ is $m(f)J_{\rm coord}(W_F)$.
\end{theorem}

\begin{proof}
On both sides we take flat sections $F_t$ with weight $e^t$ and
on the first side of \eqref{eq:tag-I2} replace $-2$ by $-2+3t/2$.
\paragraph{Finite places with the inducing representation fixed.}
At a finite place we allow any irreducible smooth generic unitary \(\tau\)
on \(M_0=\PGL_3(k)\) and use its dual for the reverse functional. Let \(q_0\) be
the cardinality of the residue field and \(\varpi\) a uniformizer.
The inducing factor is \(\delta_P^{1/2}e^t\), with \(e=|\det A||\nu|^{-3/2}\).
We deform the left integral to
\[
 \mathcal J(t)=\int W_{F_t}(d(y)\bar n(B(x,z)))\,
 |y|^{-2+3t/2}\,dx\,dz\,dy/|y|.
\]

To construct the Laurent-polynomial Whittaker family, we work over $\mathbb C[q_0^{t/2},q_0^{-t/2}]$ in the flat compact picture and filter flag sections by the finitely many upper-unipotent
orbits, using locally constant extension on compact pieces. A Weyl
representative acts by signed permutations on the characters $e_i$
of the diagonal torus of $\Sp_6$ on $\mathbf e_i$. A positive
last sign takes $2e_3$ into the positive radical, and adjacent signs
$(+,-)$ do the same for a simple difference. Only the all-negative
open coset survives.

On every excluded orbit a stabilizer element acts trivially on the
inducing fiber with nontrivial character. We take a compact open unipotent
subgroup containing it and compact representatives of the section
support. Translation by this element forces the character average to vanish at
the representative, hence on the enlarged support, over the Laurent
ring. Exactness of twisted coinvariants follows by directed compact
averages. On the open orbit, integration in the six radical coordinates
identifies the module of twisted coinvariants with the Levi twisted
module. With this smooth open-cell normalization, including specialization,
\[
 W_{F_t}(h)\in\mathbb C[q_0^{t/2},q_0^{-t/2}]
 \quad\text{for every flat section and fixed translate }h .
\]

For a smooth representation $\rho$ of $H(k)$ or $\PGL_3(k)$, let
\(P_K\) denote averaging over a sufficiently deep principal congruence
subgroup \(K\).
The multiplication map from the upper unipotent, diagonal and lower unipotent
parts of \(K\) preserves product probability by the big cell
over the valuation ring, since the torus Jacobian is a unit. Equivalently one
can use the corresponding block decomposition for a standard parabolic.
These facts hold for the split adjoint models in residue characteristics two and three.

If diagonal elements \(a,b\) contract the upper unipotent weakly, put \(T_a=P_K\rho(a)|_{\rho^K}\). Then
\[
 T_aT_b=T_{ab},\qquad
 \lambda(\rho(a)v)=\lambda(T_av)\quad(v\in\rho^K),
\]
for a Whittaker functional whose character is trivial on the upper part
of \(K\). Indeed, in the middle average we move the upper part to the left
through \(a\), and the lower part to the right through \(b\), leaving compact
diagonal factors. For the second formula we insert the average on the left
of \(\rho(a)v\), discard the upper part by the character and move diagonal
and lower parts to the right. The identities hold also for nonunitary induction.

For $i=1,2$ put $a^{(i)}=\diag(\varpi 1_i,1_{3-i})$.
On each fixed level of $\tau^\vee$ the spectral radius satisfies
$\operatorname{spr}(T_{a^{(i)}})<1$.
Indeed, with $\rho=\tau^\vee$, if $T_{a^{(i)}}v=\lambda v$ with
$v\ne0$ and $|\lambda|=1$, then
$\|P_K\rho(a^{(i)})v\|=\|\rho(a^{(i)})v\|=\|v\|$.
Equality in the projection norm implies $\rho(a^{(i)})v=\lambda v$. Conjugating its invariances by all integral powers, we
obtain invariance under both directions of every inter-block root
group. Commutators generate the remaining elementary
groups. The image of $\SL_3(k)$ is normal and contains the maximal
unipotent, contradicting irreducible genericity.
Thus $\|T_{a^{(i)}}^j\|\ll q_0^{-\epsilon j}$ for some $0<\epsilon<1$
on this level. By the two-generator identity,
\begin{equation}
 |W_{\tau^\vee}(a)|\ll
 |a_1/a_3|^\epsilon
 =\delta_{B_3}^{1/2}(a)|a_1/a_3|^{-(1-\epsilon)}                  \label{eq:tag-I5}
\end{equation}
where the \(a_i\) in the ratios denote torus entries. Large simple ratios
are excluded by fixed level and equivariance. Bounded shifts of the two
contracting rays can be absorbed by taking finitely many translated vectors,
then one common deeper level. The estimate holds uniformly for compact
families of translates of a fixed smooth vector.

We bound the normalized Jacquet actions for the two block
cuts. In the ordinary radical quotient the image of \(T_{a^{(i)}}v\) equals
the image of \(\rho(a^{(i)})v\) by the block factorization of \(K\). A fixed
level maps into a stable finite dimensional subspace of this quotient,
and these subspaces exhaust it. On normalizing, the additional factor is
\(\delta_{P_i}(a^{(i)})^{-1/2}=q_0\). Thus every eigenvalue has modulus strictly below \(q_0\).

A common strict bound \(q_0^{1-\epsilon}\) follows from finite length of
the Jacquet modules and centrality on each Levi, decreasing \(\epsilon\)
if necessary. For finiteness, we embed into cuspidal induction and apply the geometric lemma, using exactness and finite length of cuspidal induction.
All estimates used for a given vector may share a smaller positive \(\epsilon\).

By the geometric lemma~\cite[Lemma~2.12]{BZ}, the four pieces of
$r_P \mathcal I_t$ correspond to the double cosets
$S_3\backslash W(C_3)/S_3$ indexed by sign changes.
The minimal representatives pull $d(\varpi)$ back to
\[
 [\diag(\varpi 1_i,1_{3-i}),\varpi]\quad(0\le i\le3).
\]
At these representatives the inducing factor satisfies
$|e^t|=q_0^{-(i-3/2)\Re t}$.
The extremes act trivially on $M_0$, the middle two through the
normalized block quotients. Centrality removes any further modulus
in induction inside $M$. Hence the normalized eigenvalues satisfy
$|\lambda|\le q_0^{1-\epsilon+3|\Re t|/2}$.

On $\mathcal I_t^K$ the quotient map intertwines compression with ordinary
Jacquet translation. Its kernel consists of finite sums of radical
differences killed by $P_K\rho(d(\varpi)^j)$ for $j\gg0$ by
contraction. Every nonzero eigenvalue of $T_{d(\varpi)}$ therefore
comes from the ordinary quotient. Passing back to the unnormalized
Jacquet action multiplies eigenvalues by $q_0^{-3}$, so their moduli are
at most $q_0^{-3}q_0^{1-\epsilon+3|\Re t|/2}=q_0^{-2-\epsilon+3|\Re t|/2}$.
Hence
\begin{equation}
 |W_{F_t}(d(\varpi^j)h)|\ll (1+j)^b
 q_0^{-j(2+\epsilon-3|\Re t|/2)} ,\qquad j\ge0                         \label{eq:tag-I4}
\end{equation}
uniformly on compact parameter sets and compact \(h\)-sets. Indeed the
compact-picture matrices have fixed size and bounded entries there. Upper
triangularization by a unitary change of basis bounds all powers by a polynomial
times the stated spectral bound, including collisions and zero eigenvalues.
The Jacquet evaluation on the finite level is bounded by the Laurent assertion.

For fixed level, put $T=\max(1,|z|)$ and $D=\max(1,|z|^2,|x|)$.
The simple-root magnitudes expressed by the last-row minors are
$T$, $D/T^2$ and $|y|T^2/D^2$. They are bounded above on support
by fixed-level root invariance. Thus \(x,z\) and
\(|y|\) are bounded.

Multiplication by the radial weight in \eqref{eq:tag-I4} leaves the geometric
exponent \(\epsilon+3(\Re t-|\Re t|)/2\). Consequently \(\mathcal J(t)\) is holomorphic
on \(\Re t>-\epsilon/3\), also with \(z\) or \((x,z)\) fixed in compact sets.

\paragraph{Archimedean Whittaker families.}\label{par:whitfam}
We realize each tempered generic representation of the semisimple groups under
consideration as a direct summand of unitary induction from data square-integrable
modulo the split center, as in \cite[Section~2.5]{LM}. We extend the functional by orthogonal projection. This projection commutes with the group and is
bounded on all smooth Sobolev norms. If the representation is itself induced,
we use the whole induction.

To pass from van den Ban's right $N$-equivariance to left equivariance,
we invert the argument and take the corresponding inverse character. The
open-cell value determines the functional by
\cite[Theorem~8.6 and Corollary~8.11]{vdB}. By \cite[Theorem~14.4 and Corollary~14.5]{vdB}, the Jacquet family with this value is holomorphic,
including at reducibility points. On open-cell tests its restriction
continues from the convergent chamber. The estimates in \cite[Remarks~15.2--15.3, Theorem~15.5 and Corollary~15.6]{vdB} then give, on the full split torus,
\[
 |W_t(a)|\le n(F)(1+\|\log a\|)^N
       \delta_B(a)^{1/2}\exp(c|\operatorname{Re}t|\,\|\log a\|).
\]
Here $t$ deforms the inducing exponent on a fixed real line through a unitary
point, $|t|$ is small, and $n$ is continuous on smooth compact-picture
sections. Inversion changes $a^{-\rho}$ to $a^\rho$. The groups have no
positive real split central factor, as required by van den Ban's $G={}^{\circ}G$.

The same estimate for all derivatives inserts arbitrary negative powers
of $1+|\alpha_i(a)|$ simultaneously for the simple roots. Indeed, for a
simple-root Lie algebra element $X$, left Whittaker equivariance with
character $\xi$ implies
\[
 (R(X)W_t)(a)=d\xi(\Ad(a)X)W_t(a).
\]
Conjugation by $a$ scales the root coordinate by $\alpha_i(a)$.
Iteration uses the same identity on each differentiated vector. At a complex place we sum the squares of the two real character derivatives before taking
powers. Compact translates are bounded in these seminorms.

For the Siegel family, $\tau_v$ and its dual on $\GL_3$
are full unitary inductions from square-integrable blocks modulo
center by \cite[Theorem~3.1, Sections~9.1--9.2]{BR}. The blocks
are characters over $\mathbb C$, and over $\mathbb R$ a
$\GL_2$ discrete series block is also possible. By induction in stages
we reduce to one of the families just considered. In a section compactly supported in
both successive open cells, we integrate first over the Levi and then the
six symmetric coordinates. The product decomposition is unipotent triangular,
with Haar measures chosen as the given product, and $u\mapsto J_3 u^{-t}J_3$
preserves $u_{12}-u_{23}$.

The first integral is normalized by the given Levi functional. At $w_Pn(C)$
the twist is carried solely by the section, so the second integral is exactly
\eqref{eq:tag-I1}, with the appropriate dual sign. This fixes the inducing
functional for all parameters at once.

To check the equality on a section compact only in the outer cell, we first regard restriction there as a distribution in $C$. Translation equivariance
makes it the prescribed additive character times a continuous linear functional
on the Levi representation, by uniqueness of translation-invariant distributions.
Levi equivariance and uniqueness on the Levi determine that functional
from the smaller tests. This obtains the required holomorphic family on
the entire complex parameter line including singular points.

By the same argument as in Section~\ref{sec:globalbg},
the root sizes are comparable to $T,D/T^2,r_0=|y|T^2/D^2$.
The loss is at worst a fixed power of $D$ times
$\max(r_0,r_0^{-1})^{C'|\Re t|}$. The radial exponent at $t=0$ is
one, and all positive simple directions have arbitrary decay by right
differentiation uniformly in the family. Thus $C'|\Re t|<1/2$ suffices
for domination, also for fixed $z$ or fixed $(x,z)$ in compact sets.

\paragraph{Three Fourier inversions.}
Recall that \(w_0=(\begin{smallmatrix}0&-J_3\\J_3&0\end{smallmatrix})\)
and \(B(x,z)_{33}=x\), \(B(x,z)_{23}=B(x,z)_{32}=z\), all other entries
zero. We first work at a real \(t>0\) sufficiently small at infinity, and
at \(t>1-\epsilon\) at finite places. On the open cell put
\[
  H_t(C;h)=\lambda(F_t(w_0 n(C)h)),\quad
  \lambda(\tau^\vee(u)v)=\bar\psi(u_{12}-u_{23})\lambda(v).
\]
At \(h=1\) the first halves of the ordered bottom rows are distinct standard
basis vectors. Successive perpendicular lengths are at least one (use ratios
of exterior minors at finite places), so the three top torus magnitudes
\(a_i\le1\). Compact right translation changes these estimates by bounded
factors. At infinity the Levi bound at the unitary axis leaves at most
logarithms times \(\delta_{B_H}^{1/2}(a)(a_1a_2a_3)^t\). At finite places
\eqref{eq:tag-I5} leaves at worst the extra factor \((a_1a_2a_3)^{-(1-\epsilon)}\).
Thus both are dominated by the positive Borel intertwining integrand with
common exponent \(0<c<t\) at infinity and \(0<c<t-1+\epsilon\) at finite places.

Its integral converges by factoring the inversion roots of \(w_0\), namely
\(2e_i,e_i+e_j\), into rank-one integrations with tail \(|u|^{-1-c'}du\)
for \(c'=c,2c\) respectively. Successive Bruhat root coordinates are triangular
with constant Jacobian. Each positive spherical rank-one integral gives
a spherical function with Weyl-transformed exponent. Tonelli's theorem
applies to the majorant.

For fixed entries of \(C\) the same bound is integrable in the remaining
entries. We vary the fixed entries by a unit ball using right unipotent translation.
All minors change by bounded ratios there, so the slice majorant is bounded
by the average of an integrable full majorant over those omitted variables.

The marginals are therefore continuous, also after fixed linear recombinations of entries.
The absolutely convergent integral is Whittaker equivariant by the
unipotent change of variables in Lemma~\ref{pairind}. Its
open-cell values determine it at finite places by the flag
argument, and at infinity by injectivity of $\mathrm{ev}_e$
in \cite[Corollary~14.5]{vdB} after induction in stages.

For the first inversion, we fix $x,z$ and move $d(y)$ left in \eqref{eq:tag-I1}, replacing $C$ by $yC$.
The Jacobian is $|y|^6$ and the inducing factor is
$|y|^{-3-3t/2}$, since the Levi class is scalar. Including the
modified weight, the measure becomes
\[
 |y|^6|y|^{-3-3t/2}|y|^{-2+3t/2}\frac{dy}{|y|}=dy.
\]
Fourier inversion in $y$ therefore
sets $C_{33}=0$. The marginal is continuous and integrable by
the slice estimate, and its transform is integrable by the preceding
bounds. Write the remaining entries as
$(C_{11},C_{12},C_{13},C_{22},C_{23})=(p,q,r,a,b)$.
For the second inversion we move $\bar n(xE_{33})$ left using the matrix identity in the proof of \eqref{eq:bridge-b2}.
The lower factor passes through $w_0$ into the inducing
radical.

The Levi contributes $\bar\psi(-bx)$. Here $e_3$ in the matrix expression
denotes the third standard column of $k^3$. At fixed $(r,b)$ the change
\[
 C\mapsto C-xCe_3e_3^tC,\qquad
 (p,q,a)\mapsto(p-xr^2,q-xrb,a-xb^2)
\]
is a translation. Inversion in $x$ sets $b=0$. For $B=B(0,z)$,
\[
 \begin{aligned}
 ((1+CB)_{12},(1+CB)_{23})&=(rz,az),\\
 (p,q,r,a,0)&\mapsto(p-2rqz+ar^2z^2,q-arz,r,a,0).
 \end{aligned}
\]
The phase $\bar\psi((r-a)z)$ sets $a=r$ by inversion.

Each inversion
has a continuous integrable marginal by the same slice estimate.
Integrability of its transform follows from the original absolute
integral after the previous inversions, including the fixed-$z$
bound.

\paragraph{The limit at zero.}
To pass to zero, let \(R=\max(1,|r|), RN=\max(R^2,|q|)\), and let \(RNL\) be the third exterior
minor norm of the bottom rows. The corresponding torus magnitudes are
comparable to \((R^{-1},N^{-1},L^{-1})\), with \(N\ge R,L\gg1\). The third norm dominates
both \(|p|\) and \(|pr-q^2|\). For each fixed \((r,q)\) in a dyadic or
valuation shell, this puts \(p\) in a ball of additive volume \(O(NL)\),
by using \(|p|\) for \(|r|\le1\) and the second expression otherwise. The
shell therefore has volume \(O(R^2N^2 L)\).

Multiplying the shell volume bound by the half modulus, we obtain
$R^2N^2L\cdot R^{-3}N^{-2}L^{-1}=R^{-1}$. At infinity
there is arbitrary extra decay in \(N/R,L/N\), up to log powers. The sum
over \(L\le N\) costs a logarithm, over \(L>N\) it is a decaying geometric
tail, and \(N\ge R\) is handled by the other decay.

This proves dominated convergence for \(t\downarrow0\). At finite places
the same two ratios are bounded above on support. By \eqref{eq:tag-I5}
the loss is $O(R^{1-\epsilon})$, and the twist contributes
$O(R^{3\max(0,-\Re t)})$. The shell contribution is thus
\[
 O\bigl(R^{-1} R^{1-\epsilon}R^{3\max(0,-\Re t)}\bigr)
   = O\bigl(R^{-\epsilon+3\max(0,-\Re t)}\bigr).
\]
Therefore the resulting three-variable integral is holomorphic on \(\Re t>-\epsilon/3\).
By continuation from the real interval above it equals \(\mathcal J(t)\)
throughout this half-plane. In particular both integrals in
\eqref{eq:tag-I2} converge absolutely at zero, with $W_F$ defined by
the canonical extension specified after \eqref{eq:tag-I1}.
Finally $B_S$ consists of the upper unitriangular Levi, the
$n(M)$ subgroup and $d(k^\times)$, by the block description
in Section~\ref{app:spin-unfold}. Its modulus on $d(y)$ is $|y|^3$,
equal to $\delta_P^{1/2}$ there. Thus
$\lambda(F(s))\psi(\tr{}A(s))$ has precisely the
density transformation. The open representatives are
\[ \bar n(B(-p,-q))\Delta_{\rm p}(w_2 n(r))=w_0n(M(p,q,r)).\]
The two lower coordinates have trivial Shalika character.
The coordinate differential on this chart is $dp\,dq\,dr$, by first
quotienting the unipotents and then using the open flag coordinate
of \eqref{eq:spin-gauge}. The omitted flag point has measure zero.
This proves \eqref{eq:tag-I3} and hence the asserted equivariance.
\end{proof}

\begin{unnumberedremark}[Unramified normalization]
With $q_0$ as above, we use the three exterior-minor
norms $R,RN,RNL$ in the proof above.

When $\psi$ has conductor $\mathcal O$, we take the unramified section with inducing
Whittaker value one. At fixed spherical level, $N/R,L/N\le1$.
If $R=1$ only integral entries occur and contribute one. For
$R=|r|>1$ the determinant $-r^3$ forces $N=L=R$, or equivalently
$|q|\le R^2$, $|pr-q^2|\le R^3$. Then $M^{-1}$ is integral and
the upper block after right multiplication by $\bar n(-M^{-1})$ is
\[
 J_3M^{-1}=r^{-1}
 \begin{pmatrix}1&-q/r&(q^2-pr)/r^2\\0&1&-q/r\\0&0&1\end{pmatrix}.
\]
The simple entries cancel in the character. The integrand is
$R^{-6}$ on a shell of volume $(1-q_0^{-1})R^5$ since $p$ runs
over a ball of volume $R^2$ centered at $q^2/r$. The total is
$1+(1-q_0^{-1})\sum_{j\ge1}q_0^{-j}=1+q_0^{-1}$, agreeing with
the spherical spin integral with the coordinate measures for a section of Jacquet value
$(L_v(1,\tau)L_v(1,\tau^\vee))^{-1}$.
\end{unnumberedremark}

\begin{corollary}[Disintegration of the reverse pairing]\label{cor:closeddis}
Let $\Phi\in\Pi^\infty$ and $F\in\mathcal I_0$ be smooth vectors.
Write $M_0=\PGL_3(k)$ and $\widetilde m$ for any Levi
representative above $m\in M_0$. In paired coordinates write
$Q(h)$ for $Q_{\rm p}\Phi(h)$, and set
\[
 Q_M(h)=\int_{k^3} Q(n(C(a,b,c))h)\,da\,db\,dc
\]
with $C(a,b,c)$ as in \eqref{eq:bridge-b1}. With the unnormalized open-cell flag
density on $P\backslash H$ one has
\begin{align*}
 &\int_{S\backslash H} Q(h) J_{\rm coord}(W_{\mathcal I_0(h)F})\,d\dot h\\
 &=\int_{P\backslash H}\int_{U_3\backslash M_0}
     \delta_P^{-1/2}(\widetilde m)\,Q_M(\widetilde m k_0)\,
     \lambda(\tau^\vee(m)F(k_0))\,d\dot m\,d\dot k_0 .
\end{align*}
The disintegration is absolute, with the Fourier transform along the short-root orbits defining $Q$ performed first.
\end{corollary}
\begin{proof}
Inserting \eqref{eq:tag-I3} reduces the disintegration to the integral of $Q(h)\lambda(F(h))$ on $B_S\backslash H$.
Absolute convergence follows for compact support modulo $S$ from
the shell proof, uniformly on compact translates. For smooth
data we use \eqref{eq:rev-QD} and \eqref{eq:rev-QF} after taking the Fourier transform along the short-root orbits.

The shell bound involves a continuous seminorm of the
translated section and thus costs at most polynomial height in
the representatives of \eqref{eq:rev-QF}. That integral of the absolute value
is finite by the stated decay. The absolute inner integral is invariant
in the choice of lift modulo $S$, by the density transformation.
Consequently either order of quotient integration is permissible.

We now disintegrate through $P$. Its left Haar measure is
$\delta_P(\widetilde m)^{-1}dC\,d\widetilde m$.
Quotienting first by $n(M)$ leaves the trailing block $C(a,b,c)$,
with determinant one in the six coordinates up to sign.
The upper Levi unipotents preserve this quotient measure and
$d(y)$ scales it by $|y|^3$. The latter cancels the change of
$\delta_P^{-1/2}$, so the displayed integrand is independent of
the lift.

The Levi has primitive diagonal coordinates
$A_1/A_3,A_2/A_3,A_3^2/\nu$; the last takes the value $y$ on $d(y)$.
Thus the quotient measure on the Levi modulo $d(k^\times)$ and $U_3$ is exactly $d\dot m$ with the indicated factor.
Equivalently the remaining power is
$\delta_P^{-1}\delta_P^{1/2}$, the second factor from $F$.
The outer density is the ordinary quotient of the invariant
differentials, equal to $dC$ in the chart $w_0n(C)$ by translation
and the root coordinates at zero.
\end{proof}

\subsection{Comparison of the induced pairings}\label{lowerassembly}

We evaluate the pairing of $C_\tau$ with a dual test section in two
ways, using the inducing Petersson pairing on $\PGL_3$ and the
transpose on $G$. We retain $e_\tau$ from Theorem~\ref{both} and
$P_\tau^{\mathcal B}$ from Section~1.2. By unitarity the two standard
$L$-values are conjugate, so $P_\tau^{\mathcal B}$ is finite, positive
and nonzero.
Write $\mathcal I_v$ for the normalized Siegel induction of $\tau_v$
at zero, and $\mathcal I_v^\vee$ for that of $\tau_v^\vee$. We use $I_B$ as in Section~\ref{whittakermetrics}.
The two matrices $w_P$ and $w_0$ used in the previous sections
represent the same element of $H$.

\begin{lemma}[Invariant pairing on normalized Siegel induction]\label{pairind}
In the local Whittaker model of the inducing representation we use
$B_{\tau_v}$ from \eqref{pairing-P}. For smooth sections $F\in\mathcal I_v$
and $F^\vee\in\mathcal I_v^\vee$, put
\begin{equation}
 B_{\mathcal I_v}(F,F^\vee)=
 \int_{P_v\backslash H_v}
          B_{\tau_v}(F(h),F^\vee(h))\,d\dot h .
 \label{eq:tag-L8}
\end{equation}
The pairing of section values defines a density on $P_v\backslash H_v$.
On $w_P n(C)$ we use the product of the six independent additive
measures. With respect to the Hermitian inner product corresponding
to \eqref{eq:tag-L8}, the kernel of the Whittaker map on smooth sections consists of the
vectors orthogonal to the unique generic summand $\sigma_v$.
In its image the normalized invariant pairing
$B_{\sigma_v}$ is the restriction of \eqref{eq:tag-L8}, using the Jacquet
normalization of Theorem~\ref{thm:eisen}.
\end{lemma}
\begin{proof}
Under a change of representatives the two normalized inducing factors
cancel the inverse modular factor of the quotient density:
$\delta_P^{1/2}\delta_P^{1/2}\delta_P^{-1}=1$. The unitary admissible induction of finite length has a
one-dimensional Whittaker space by heredity, so its unique generic
summand has multiplicity one. At finite places we apply \cite[Proposition~2.8 and Remark~2.9]{LM}: their compatibility with
induction follows in stages from \eqref{eq:tag-L8} and
\cite[(2.5)--(2.6)]{LM}. In this application the Levi datum is
the full induction of essentially square-integrable blocks in
\cite[Theorem~3.1]{BR} or the three characters of
Proposition~\ref{actualfinite}; the compact open-cell tests surject
onto twisted coinvariants by \cite[Lemma~2.6]{LM}.
For the same Jacquet map, right translation by $m(u)n(C')$ induces
the coordinate change $C\mapsto u^{-1}Cu^{-t}+C'$ and the Levi
action $J_3u^{-t}J_3$. The change of variables has
$|\det\mathrm{Jac}|=1$, and $(u^{-1}Cu^{-t})_{33}=C_{33}$.
Thus the phases agree with Theorem~\ref{thm:eisen}.
At infinity $\tau_v$ is tempered by Section~\ref{inf:char};
the archimedean construction of \cite[Section~2.5]{LM} and
induction in stages use the same product differentials. Agreement
on compact open-cell tests identifies the continuous extensions,
so $B_{\sigma_v}$ is the restriction of \eqref{eq:tag-L8}
under the stated Jacquet normalization.
\end{proof}

At a good place, disintegrating the characteristic function of $K_H$
through $P$ with $K_M=K_H\cap M(F_v)$ and
$\operatorname{vol}N(\mathcal O_v)=1$, we obtain mass
$\operatorname{vol}K_H/\operatorname{vol}K_M
=\zeta_v(1)\Delta_{3,v}/\Delta_{H,v}$.
No product of these local $\zeta_v(1)$ factors over the good places is used.

\begin{lemma}[Local maps in the lower branch]\label{pointD}
Let $\pi$ be a strongly generic cuspidal realization in the lower
branch, tempered at infinity.
\begin{enumerate}
\item The local forward maps take values in $\sigma_v$.
\item For smooth vectors $\Phi_v\in\Pi_v^\infty$ and
$F^\vee\in\mathcal I_v^\vee$, write $W_{F^\vee(h)}^\vee$ for the Whittaker
function of the inducing vector $F^\vee(h)$ in $\tau_v^\vee$. Then the
following identity in the Whittaker model of $\pi_v^\vee$ holds:
\begin{align}
 \mathcal D_v(\Phi_v,J_{\rm coord}W_{F^\vee})(g)
   =\int_{P_v\backslash H_v}
 \mathcal D_{3,v}\big(\Pi(g)\Pi_{\rm p}(h)\Phi_v,W_{F^\vee(h)}^\vee\big)\,d\dot h .
 \label{eq:tag-L9}
\end{align}
\item The function $g\mapsto \mathcal D_{3,v}(\Pi(g)\Phi_v,W^\vee)$ belongs
to the Whittaker model of $\pi_v^\vee$ for fixed compact type of
$\Phi_v$ under $G_v$ (at a finite place, for every smooth $\Phi_v$).
\end{enumerate}
\end{lemma}
\begin{proof}
By \eqref{eq:tag-T2} and Theorem~\ref{thm:eisen}, the projection
of $C_\tau$ onto $\sigma_v$ in the $v$-factor is nonzero. Indeed
one can take $K_\infty$-finite data with nonzero Whittaker function,
and then the section is a finite sum of tensors by admissibility.
The Whittaker map vanishes on the complementary summand by
Lemma~\ref{pairind}.

Fixing the data away from $v$, we apply a bounded linear functional
on the Hilbert space of the other factors to the projected section,
choosing it so that the resulting local map is nonzero.
This map into $\sigma_v^\infty$ is $G_v$-invariant and $H_v$-equivariant.
It is continuous at infinity by Appendix~\ref{app:growth}, since both
the projection and the linear functional commute with $H_v$
derivatives and are bounded. Composition with the Whittaker
functional of $\sigma_v$ is nonzero by irreducibility and proportional to
$A_v(\cdot,\cdot)(1)$ by Theorem~\ref{thm:fwdnew} at infinity and
\cite{HKT} with Frobenius reciprocity at finite places.

At finite places this already identifies the image with the generic
summand, by irreducibility. Only compact support of $R_v$ modulo $V_v$
is needed to define $A_v$ here, as shown after \eqref{local:T}.
The bounds on the exponents follow
from Proposition~\ref{actualfinite}.

At infinity $\sigma_v$ is
tempered by unitary induction from tempered data.
Thus Theorem~\ref{fulljoin} applies, with continuity and
section independence from Theorem~\ref{thm:closed}. Formula
\eqref{eq:tag-L9} is Corollary~\ref{cor:closeddis} with \eqref{D1}. In
changing basis in this integral we use
$h_{\rm old}=w^{-1}h_{\rm paired}w$ on both factors, as in \eqref{eq:spin-z}.

For the last assertion we trivialize the induction in a flag chart
about the identity coset. For a fixed inducing vector $u^\vee$ with
Whittaker function $W^\vee$, take $F_\epsilon^\vee(h)=\eta_\epsilon(\dot h)u^\vee$,
where $\eta_\epsilon\ge0$ is smooth, $\int\eta_\epsilon\,d\dot h=1$, and
the supports shrink to the identity coset. Since $H_v$ commutes with $G_v$,
the left side of \eqref{eq:tag-L9} has the fixed $G_v$ type or level of
$\Phi_v$ and belongs to a finite-dimensional space by admissibility
and \eqref{eq:adjunction-j}. By \eqref{eq:tag-L9}, \eqref{eq:tag-D3}
and continuity for translates,
\[
 \lim_{\epsilon\to0}\mathcal D_v(\Phi_v,J_{\rm coord}W_{F_\epsilon^\vee})(g)
       =\mathcal D_{3,v}(\Pi(g)\Phi_v,W^\vee).
\]
Finitely many point evaluations determine the coordinates in a basis
of this finite-dimensional space, so the limit lies in the Whittaker
model of $\pi_v^\vee$ with the same compact type or level.
\end{proof}

\subsection{The Whittaker formula for the lower branch}
\begin{theorem}[Lower branch]\label{lower}
Let $\pi$ be a strongly generic cuspidal realization of $G(\mathbb A)$
(Definition~\ref{def:strong}), tempered at infinity and in the lower branch
with weak standard transfer $1\boxplus\tau\boxplus\tau^\vee$.
\begin{enumerate}
\item With the Tamagawa measures on $[G]$ and $[L_3]$, the coefficient
in Theorem~\ref{both} is
\[
              a_G=\frac{1}{3e_\tau} .
\]
\item For $K_\infty$-finite pure tensors $\Phi=\otimes_v\Phi_v$ in the
global minimal representation and $h^\vee=\otimes_v h_v^\vee\in\tau^\vee$
on $L_3=\PGL_3$, we use the normalized Albert constant term \eqref{eq:tag-D0}
and local pairings factoring the Petersson pairing and giving the
spherical vectors norm one at good places.
For $v\in\mathcal B$, let $W^\vee_{h_v^\vee}$ be the Whittaker function of
$h_v^\vee$ defined by the canonical Whittaker functional. Denote by $Z_{3,v}$
the squared norm, for the Hermitian pairing associated to $B_{\pi_v^\vee}$,
of $g\mapsto\mathcal D_{3,v}(\Pi(g)\Phi_v,W^\vee_{h_v^\vee})$ from
\eqref{D1} (equivalently, the specialization of \eqref{eq:tag-L9}).
For the orthogonal projection $P_{\pi^\vee,\mathrm{gen}}$ onto
$\mathcal H_{\pi^\vee}^{\rm gen}$, the norm is
\begin{equation}
 \displaystyle
 \|P_{\pi^\vee,\mathrm{gen}}U^D_\Phi h^\vee\|^2
  =\frac{e_\tau|c_A|^2 P_\tau^{\mathcal B}}
         {\Delta_3^{\mathcal B}\Delta_G^{\mathcal B}}
       \prod_{v\in\mathcal B} Z_{3,v}(\Phi_v,h_v^\vee).
 \label{eq:tag-N6}
\end{equation}
The identity polarizes to two vectors.
\end{enumerate}
\end{theorem}

\begin{proof}
To compare the two Petersson scalars, we pair $C_\tau$ of Theorem~\ref{thm:eisen} with a pure test section $F^\vee$
with the fixed spherical sections outside $\mathcal B$. We use the Petersson pairing on the inducing cusp
spaces and integrate the flag variable only at the places of $\mathcal B$, with
the density \eqref{eq:tag-L8}, evaluating at the identity outside. Denote this
pairing by $\mathcal P(C_\tau,F^\vee)$. At each good place the sections
are $K_H$-fixed and the inducing Whittaker vector
at the identity is normalized to have value one.

The induced
spherical section itself has Jacquet value
$(L_v(1,\tau)L_v(1,\tau^\vee))^{-1}\ne0$ by the local
computation for \eqref{eisen-whit-local}. Since the space of spherical
invariants is one-dimensional, $\mathcal I_v^{K_H}=\sigma_v^{K_H}$.
Similarly, at a good place the function $\mathcal D_{3,v}$ lies
in the spherical line by Lemma~\ref{pointD} and equals
$\Delta_{3,v}^{-1}$ at one. Thus \eqref{pairing-P} for
$\tau$ supplies exactly $c_\tau^{\mathcal B}$. All flag integrations
are local integrations of \eqref{eq:tag-L8} in compact charts.

For the first evaluation we take $F^\vee$ in the tensor of generic summands. By
\eqref{eisen-whit}, \eqref{eisen-whit-local} and \eqref{eq:tag-T2}, the
Whittaker image of $C_\tau$ at the places in $\mathcal B$ is
\begin{equation}
 e_\tau P_\tau^{\mathcal B}\frac{c_A}{\Delta_G^{\mathcal B}}
                       \bigotimes_{v\in\mathcal B} A_v(\Phi_v,W_v).
 \label{eq:tag-L10}
\end{equation}
Here the $W_v$ come from the global Whittaker function
of $f$. In all three identities we take every right translate at
$v\in\mathcal B$ while keeping the good places fixed. We obtain equality in the tensor
Whittaker model and hence, by injectivity, on the entire generic summand.
Orthogonality and
Lemma~\ref{pairind} now evaluate the pairing as
\begin{equation}
 c_\tau^{\mathcal B}e_\tau P_\tau^{\mathcal B}
   \frac{c_A}{\Delta_G^{\mathcal B}}
   \prod_{v\in\mathcal B} B_{\sigma_v}(A_v,W_{F_v^\vee}) .
 \label{eq:tag-L11}
\end{equation}
We pair only $C_\tau$ since the factor $e_\tau$ in \eqref{eq:tag-L10}
already accounts for the intertwining relation at zero.

For the second evaluation we replace the constant term by \eqref{eq:tag-D0}
inside its cuspidal pairing, using Theorem~\ref{thm:eisen}.
The projection $e_{E_6}$ there may be inserted since the term it annihilates has zero $G$ cuspidal pairing. The two bounds from cuspidal decay and compact
representatives for the flags ensure joint absolute convergence.
By Fubini,
\[
 \mathcal P(C_\tau,F^\vee)=
 \int_{\prod_{v\in\mathcal B}(P_v\backslash H_v)}
 (f,U^D_{\Pi_{\rm p}(k)\Phi}F^\vee(k))_{[G]}
 \prod_{v\in\mathcal B}d\dot k_v ,
\]
with the same flag measures as in \eqref{eq:tag-L8} and the identity
representatives outside $\mathcal B$. Theorem~\ref{thm:lowerct} establishes cuspidality and computes
the Whittaker function of $U^D_{\Pi_{\rm p}(k)\Phi}F^\vee(k)$.
By Lemma~\ref{pointD} and the isotypic argument of
Section~\ref{whittakermetrics}, this is also the Whittaker function of
the smooth cusp form obtained by applying
$P_{\pi^\vee,\mathrm{gen}}$ to it. For this step we take kernel vectors finite under a compatible maximal compact subgroup of $E_7$, choose compact flag representatives and take
$K_\infty$-finite sections. These span finite sums of tensor values
under compact translation. The smooth identities follow by
continuity. Applying \eqref{pairing-P}, \eqref{D2} and \eqref{eq:tag-L9} yields
\begin{equation}
 c_\pi^{\mathcal B}\frac{c_A}{\Delta_3^{\mathcal B}}
  \prod_{v\in\mathcal B}
   B_{\pi_v}\big(W_v,\mathcal D_v(\Phi_v,J_{\rm coord}W_{F_v^\vee})\big).
 \label{eq:tag-L12}
\end{equation}
$K_\infty$-finite tests suffice by density and these identities
also apply if the projector onto a generic summand is taken
after compact projection, since these projections commute.

By \eqref{eq:adjunction-j} and the product formula
$\prod_{v\in\mathcal B}\bar b_v^{-1}=1$, the local products in
\eqref{eq:tag-L11} and \eqref{eq:tag-L12} satisfy
\[
 \prod_{v\in\mathcal B}B_{\sigma_v}(A_v,W_{F_v^\vee})
 =\prod_{v\in\mathcal B}B_{\pi_v}
   \bigl(W_v,\mathcal D_v(\Phi_v,J_{\rm coord}W_{F_v^\vee})\bigr).
\]
Since the forward image is nonzero and local duality is perfect,
we can choose tests for which both products are nonzero. Thus
\begin{equation}
 \frac{c_\pi^{\mathcal B}}{c_\tau^{\mathcal B}}
   = e_\tau P_\tau^{\mathcal B}
                \frac{\Delta_3^{\mathcal B}}{\Delta_G^{\mathcal B}}.
 \label{eq:tag-N2}
\end{equation}
At the good places the weak standard transfer comes from
$\SL_3(\mathbb C)\subset G_2(\mathbb C)$, and
\[
 L_{3,\mathrm{ad}}^{\mathcal B}(s)
   =\frac{L^{\mathcal B}(s,\tau\times\tau^\vee)}
           {\zeta_F^{\mathcal B}(s)}.
\]
The numerator \cite[Proposition~(3.6)]{JS} and denominator have
simple poles with nonzero residues at one. The strict generic unitary
exponent bound makes all further omitted Rankin--Selberg factors
regular and nonzero there. Hence the adjoint value is regular and
nonzero for every such $\mathcal B$. The decomposition under $\SL_3$, using the six complementary root
spaces, is
\[
 \mathfrak g_2|_{\SL_3}=\mathfrak{sl}_3\oplus\mathbf 3\oplus\mathbf 3^\vee .
\]
Comparing good Euler factors and continuing,
\[
 L_{G,\mathrm{ad}}^{\mathcal B}(s)
  = L_{3,\mathrm{ad}}^{\mathcal B}(s)
    L^{\mathcal B}(s,\tau)L^{\mathcal B}(s,\tau^\vee).
\]
Thus the incomplete $G$ adjoint factor is regular and nonzero at one.

Since $\operatorname{vol}([L_3])=3$ \cite[(5.1.1)]{Kottwitz}, the Lapid--Mao formula
\cite[Corollary~4.2 and (3.3)]{LM} for the Petersson pairing
with Tamagawa measure takes the form
\[
 c_\tau^{\mathcal B}=
 \frac{3L_{3,\mathrm{ad}}^{\mathcal B}}
      {\Delta_3^{\mathcal B}}.
\]
Substituting into \eqref{eq:tag-N2},
\[
 c_\pi^{\mathcal B}=3e_\tau
 \frac{L_{G,\mathrm{ad}}^{\mathcal B}}{\Delta_G^{\mathcal B}}.
\]
The formula for $a_G$ now follows from \eqref{pairing-P1}. Applying the pairing \eqref{pairing-P}
directly to \eqref{D2} multiplies the local norms by
$|c_A|^2 c_\pi^{\mathcal B}/
((\Delta_3^{\mathcal B})^2 c_\tau^{\mathcal B})$, which is
\eqref{eq:tag-N6} for the transpose defined by $K^D_\Phi$.
\end{proof}

\begin{remark}
On the lower branch,
\[
 L^\mathcal B(s,\pi,\mathrm{Std}_7)
   =\zeta_F^\mathcal B(s)L^\mathcal B(s,\tau)
     L^\mathcal B(s,\tau^\vee)
\]
has a simple pole at one of residue
$(\operatorname{Res}_{s=1}\zeta_F^{\mathcal B}(s))P_\tau^{\mathcal B}$.
This pole distinguishes the boundary calculation from the cuspidal
norm identity \eqref{eq:tag-N7}.
\end{remark}

\begin{proof}[Proof of Theorem~\ref{both}]
By Proposition~\ref{tower-boundary}, there are two cases. In each, the
local comparisons of Section~\ref{bridge} evaluate the same global
pairing in two orders. Cancelling the common nonzero test factors, we obtain
Theorems~\ref{upper} and~\ref{lower}. We now apply \eqref{pairing-P1} and use Whittaker equivariance, uniqueness and continuity of the canonical
local pairings to pass to smooth vectors.

Enlarging $\mathcal B$ transfers the factor
$I_v(f_v^\circ,f_v^{\vee\circ})=\Delta_{G,v}/L_v(1,\pi,\Ad_{14})$
from the incomplete quotient to the local product
\cite[Proposition 2.14]{LM}. At such good places the absolute real
Weil exponents of the standard representations are bounded strictly
below $1/2$ (Sections~\ref{upperassembly} and~\ref{exponents}).
The exterior-square inclusion or the lower decomposition therefore
excludes an adjoint pole at one.

Finally, the formula is independent of the rational Whittaker character. Since the simple roots form a basis, the split adjoint torus acts transitively
on rational nondegenerate characters. The moduli of the resulting rational
changes of variables have product one.
\end{proof}

\section{The component-group interpretation}
\label{sec:components}

We define $\mathcal S_\pi$ from the weak standard transfer of $\pi$,
whose isobaric constituents are unique up to permutation by
Section~\ref{center-matching}.

\paragraph{Upper branch.}
Write $\boxplus_{i=1}^k\Pi_i$ for this transfer and let $n_i$ be the degree
of $\Pi_i$. In the notation of Theorem~\ref{both}, set
\[
 A_\pi=\left\{(\epsilon_i)\in\{\pm1\}^k:
                   \prod_{i=1}^k\epsilon_i^{n_i}=1\right\}.
\]
We define $\mathcal S_\pi$ as the kernel of the map
$\kappa_\pi:A_\pi\longrightarrow D_\pi$ given by
$\kappa_\pi((\epsilon_i))=\prod_{\epsilon_i=-1}\omega_{\Pi_i}$.
Since $\Pi_i\simeq\Pi_i^\vee$, each $\omega_{\Pi_i}^2=1$, so
$\kappa_\pi$ is a homomorphism. The equality $\sum_i n_i=7$ implies
$|A_\pi|=2^{k-1}$. Moreover, every product of the central characters
can be represented by a subset $I$ with $\sum_{i\in I} n_i$ even:
replacing a subset for which this sum is odd by its complement preserves
the product since
$\prod_i\omega_{\Pi_i}=1$. Thus $\kappa_\pi$ is surjective and
\[
 |\mathcal S_\pi|=\frac{2^{k-1}}{|D_\pi|}.
\]

\paragraph{Lower branch.}
The weak standard transfer is $1\boxplus\tau\boxplus\tau^\vee$.
Following Takanashi \cite[Section~0.2]{Tak26}, define
\[
 \mathcal S_\pi=
 \begin{cases}
 \mu_3,&\tau\not\simeq\tau^\vee,\\
 \mu_3\rtimes\mathbb Z/2\mathbb Z\simeq S_3,&\tau\simeq\tau^\vee,
 \end{cases}
\]
where $\mu_3$ is the group of cube roots of unity and the nontrivial
element of $\mathbb Z/2\mathbb Z$ acts by inversion. This definition
is unchanged on replacing $\tau$ by $\tau^\vee$, and
\[
 |\mathcal S_\pi|=3e_\tau.
\]

\paragraph{Comparison with global parameters.}
For a split group of type $G_2$ the dual center is trivial. For an
elliptic global parameter $\phi$ of Ramanujan type as in
\cite[Section~3]{LM}, the group $\mathcal S_\phi$ is therefore the
finite centralizer of its image in $G_2(\mathbb C)$. Since the Tamagawa
volume of $[G]$ is one, the coefficient predicted by
\cite[Conjecture~3.3]{LM} is $|\mathcal S_\phi|^{-1}$.

\begin{proposition}\label{prop:centralizers}
Let $\Gamma$ be a group and $\phi:\Gamma\to G_2(\mathbb C)$ a
homomorphism. Write $V=\mathrm{Std}_7\circ\phi$ and
$C_{G_2(\mathbb C)}(\phi)$ for the centralizer of $\phi(\Gamma)$.
\begin{enumerate}
\item Suppose the seven-dimensional representation $V$
is the direct sum of $k$ pairwise inequivalent irreducible orthogonal
representations $V_i$, none trivial. If $D_\phi$ is the group of
characters generated by $\det V_i$, then
\[
 |C_{G_2(\mathbb C)}(\phi)|=2^{k-1}/|D_\phi|.
\]
\item Suppose $\phi$ factors through $\SL(U)$ in the usual
$\SL_3$ subgroup of $G_2(\mathbb C)$, with $U$ an irreducible
three-dimensional representation of $\Gamma$. Then
\[
 |C_{G_2(\mathbb C)}(\phi)|=3(1+\mathbf 1_{U\simeq U^\vee}).
\]
\end{enumerate}
\end{proposition}
\begin{proof}
For (1) write $V_I=\bigoplus_{i\in I}V_i$ and let $\epsilon_I$ act
as $-1$ on $V_I$ and $1$ on its complement. Then
\[
 C_{\mathrm{SO}(V)}(\phi)=\{\epsilon_I:\dim V_I\equiv0\pmod2\}.
\]
Its order is $2^{k-1}$.
To compute the centralizer in $G_2(\mathbb C)$ we use its inclusion in $\mathrm{Spin}(V)$ on the octonions.
The two lifts $\pm u_I$ are signed Clifford products of an orthonormal
basis of $V_I$, so
\[
 \phi(\gamma)u_I\phi(\gamma)^{-1}=\det V_I(\gamma)u_I.
\]
Thus the commuting spin lifts correspond to the kernel of
\[
 \kappa:C_{\mathrm{SO}(V)}(\phi)\longrightarrow D_\phi,
 \qquad \epsilon_I\longmapsto\det V_I=\prod_{i\in I}\det V_i.
\]
The map is surjective: if $\dim V_I$ is odd, its complement has even
dimension and the same determinant character, since $\det V=1$.

The spin module restricts to $G_2$ as $\mathbf 1\oplus V$.
Since $V^\Gamma=0$, its fixed space is exactly the line of the
octonion unit. Of the two commuting spin lifts exactly one fixes
the unit, since the central element of order two acts by $-1$
and a spin lift preserves the quadratic norm of the unit.

The stabilizer of that vector in $\mathrm{Spin}(V)$ is $G_2$. Indeed, Clifford
multiplication by a traceless octonion is its left multiplication,
and a spin transformation fixing the unit therefore intertwines the
octonion multiplication with the induced orthogonal transformation.
This identifies its stabilizer with the automorphisms of the
octonions. Consequently,
$|C_{G_2(\mathbb C)}(\phi)|=|\ker\kappa|=2^{k-1}/|D_\phi|$.

For (2) we apply the algebraic argument of
\cite[proof of Lemma~2.4(i)]{GSLLC}. It uses only irreducibility of
$U$, so works for the present $\Gamma$: the fixed line in
$\mathbf 1\oplus U\oplus U^\vee$ has stabilizer
$\SL(U)\rtimes\mathbb Z/2\mathbb Z$, with the involution acting
by inverse transpose. The centralizer in $\SL(U)$ is $\mu_3$.
The other coset contains an element centralizing $\phi(\Gamma)$
exactly if $U\simeq U^\vee$, in which case a determinant-one
intertwiner gives three such elements.
\end{proof}

Suppose that $\pi$ has an elliptic global parameter $\phi$ of
Ramanujan type. In the upper branch assume that its standard
representation is a sum of pairwise inequivalent nontrivial irreducible
orthogonal representations $V_i$ corresponding to the $\Pi_i$, with
$\det V_i$ corresponding to $\omega_{\Pi_i}$. In the lower branch
assume that $\phi$ factors through the standard subgroup
$\SL_3\subset G_2(\mathbb C)$, with irreducible defining block
corresponding to $\tau$ and the same self-duality. By
Proposition~\ref{prop:centralizers} and the definitions above,
\[
 |\mathcal S_\phi|=|\mathcal S_\pi|=
 \begin{cases}
 2^{k-1}/|D_\pi|,&\text{upper branch},\\
 3e_\tau,&\text{lower branch}.
 \end{cases}
\]
Under these parameter compatibilities, Corollary~\ref{cor:global-parameter}
is the component-group formula of \cite[Conjecture~3.3]{LM}.

\part{Proof of the local comparison}

Under the hypotheses of Section~\ref{join}, we prove
Theorems~\ref{thm:fwdnew} and~\ref{fulljoin} by identifying $Z_1$
with the normalized pairing on the generic quotient and proving
\[
 B_\sigma(A(\Phi,f),V^\vee)
   =\bar b_v^{-1}B_\pi(f,\mathcal D(\Phi,J_{\rm coord}V^\vee)).
\]
The forward map $A$ uses the Albert evaluation $R$, whereas the
transpose involves the half-spin evaluation $Q$ on the Shalika quotient.
Comparing the two expansions of a single global Fourier coefficient in
Sections~\ref{periods}--\ref{ex:global}, we obtain
$R_v=b_vR_{*,v}$ with $\prod_v b_v=1$ and the inverse integral \eqref{eq:bridge-b2}.

Section~\ref{sec:forward-pairing} computes the Whittaker form
\eqref{eq:fwdnewI} of $Z$; Section~\ref{sec:co} expresses the
$V$-character integral of a matrix coefficient of $\Pi$ as a pairing
on $S\backslash H$ in \eqref{eq:rev-RM}. In Section~\ref{sec:adjproof}
the latter identity and the inverse integral imply the transpose formula
and the vanishing of $Z_1$ on the two kernels of the lift maps.
The induced pairing on their images is normalized by \eqref{eq:fwdnewI}.
The exponent bounds for the two global branches are proved in
Section~\ref{exponents}.

\section{The Albert and half-spin evaluations}\label{periods}

Let $D$ be the Albert radical and let $D^+,D^0$ be its positive and
zero parts under $\theta^\vee$. Put $D_*=(D^+D^0)\rtimes(V\times U_3)$.
With the measures induced by the fixed root differentials, the period
under consideration is
\[
  \mathcal P(\Phi)=\int_{[D_*]}K_\Phi(d)\overline{\chi_*(d)}\,dd ,
\]
where $\chi_*$ is the $A_0$ frequency on the first factor times
$\bar\psi_G(v)\psi(h_{12}-h_{23})$ on the second.
Appendix~\ref{sec:pin} fixes the root coordinates and signs in
\eqref{eq:pin1}--\eqref{eq:pin6}. In particular $D_*$ has dimension
$21+9=30$. Its intersection with $N_\theta$ has dimension $11$, and the quotient
has dimension $19$.

\subsection{The Albert orbit and its measure}\label{sec:albertR3}

\subsubsection{Albert coordinates}
We use Savin's split octonion model \cite{HKT}.
In the basis $e=s_4,f=t_4,S_i=s_i,T_i=t_i$ ($1\le i\le3$), we write
$q=(a,b,u,v)=ae+bf+S(u)+T(v)$, where
$S(u)=\sum_i u_iS_i$ and $T(v)=\sum_i v_iT_i$ for columns $u,v\in F^3$.
For $q'=(c,d,w,l)$, octonion multiplication is given by
\[
 qq'=(ac+u\cdot l,\ bd+v\cdot w,\
 aw+du+v\times l,\ bl+cv-u\times w).
\]
Here $\bar q=(b,a,-u,-v)$, $\operatorname{Tr}q=a+b$ and $N(q)=ab-u\cdot v$.
In particular $T_2T_3=S_1$. The polar form
$B(q,q')=\operatorname{Tr}(q\bar q')$ pairs $e,f$ with entry $1$
and $S_i,T_i$ with entry $-1$, hence is unimodular also at $2$.

In the Albert coordinates of Section~\ref{sec:fwdnew},
\[
 A=\begin{pmatrix}
 a_1&x&\bar y\\ \bar x&a_2&z\\ y&\bar z&a_3
 \end{pmatrix}.
\]
Recall that $A_0$ has coordinates
$(a_3,a_2,a_1;x,y,z)=(1,0,0;S_1,T_2,T_3)$.
The pairing on the radical $D$ is
$\langle A,B_0\rangle=\sum_i a_i(B_0)_{ii}+
B(x,(B_0)_{12})+B(y,(B_0)_{31})+B(z,(B_0)_{23})$.
In particular the scalar off-diagonal coordinates pair by the full trace.
The rank-one equations for $A\ne0$ are
\[
\begin{array}{lll}
 N(x)=a_1a_2,& N(y)=a_1a_3,& N(z)=a_2a_3,\\
 a_3\bar x=zy,&a_2\bar y=xz,&a_1\bar z=yx .
\end{array}
\]
These are the gradient equations of the cubic with mixed term
$\operatorname{Tr}((xz)y)$. For $a_3\ne0$, the Schur complement identity on the cone is
\[
 (a_1,a_2,x)=a_3^{-1}(N(y),N(z),\bar y\bar z).
\]

The $\theta^\vee$-weights on the $S$- and $T$-triples are
$\pm(1,-1,0)$, respectively. With $\langle\cdot\rangle$ denoting linear span, the positive and zero parts are
\[
 D^+=\langle S_1,T_2\rangle^{\oplus3},\qquad
 D^0=\{\text{diagonals}\}\oplus\langle e,f,S_3,T_3\rangle^{\oplus3}.
\]
Write $D_{\ge0}=D^+D^0$ for their product.
Since $B$ pairs opposite weights perfectly, agreement with $A_0$
on $D_{\ge0}$ forces the negative-degree entries to vanish and fixes degree zero.
In particular $a_3=1$, excluding the constant term and the chart
complement. Now $x,y,z-T_3\in\langle S_1,T_2\rangle$. The span of
$S_1,T_2,T_3$ is traceless and null; multiplying, we obtain
\begin{equation}\label{eq:albert-d}
 y=uS_1+dT_2,\qquad z=T_3+wT_2+lS_1,\qquad x=dS_1,
 \qquad (u,d,w,l)\in F^4 .
\end{equation}
The parameter $d$ is a free frequency.
The restriction to $D^0$ reads
$(B_0)_{33}-[(B_0)_{23}]_{S_3}$ in the argument of $\psi$.

\subsubsection{Action, stabilizers and the quotient differential}
With $\alpha=-\epsilon_3$ and $\beta=\epsilon_3-\epsilon_2$, we take the
diagonal torus of the long-root $\mathrm{SL}_3$. Its characters $\epsilon_i$
on $S_i$ satisfy $\sum_i\epsilon_i=0$.

For $v=\prod_{i=1}^6\exp(t_iY_i)$ in the order of
Appendix~\ref{sec:pin}, the only nonzero actions on the three off-diagonal entries of $A_0$ are
$Y_1T_2=S_1$, $Y_2T_3=-T_2$, $Y_3T_3=S_1$. In the ordered basis
$(S_1,T_2,T_3)$ the action is
\[
 \rho(v)=\begin{pmatrix}1&\lambda&\eta\\0&1&\mu\\0&0&1\end{pmatrix},
\]
where $(\lambda,\mu,\eta)=(t_1,-t_2,t_3-t_1t_2)$.
In these coordinates $\psi_G(v)=\psi(\lambda-\mu)$.
The subgroup $V'$ is the product of the last three factors. The triangular
substitution has determinant $-1$, so
\[
 dv/dv'=d\lambda\,d\mu\,d\eta .
\]
For $h=h(a,b,c)$ with entries $12,23,13$ respectively, the action on
$D$ and its dual is
\[
 B_0\mapsto hB_0h^t,\qquad A\mapsto h^{-t}Ah^{-1}.
\]
On the indicated traceless triples the latter action reads
\[
 (x,y,z)\mapsto(x,y+bx,z+ay+cx).
\]
The subgroups $V,U_3$ commute, preserve $D_{\ge0}$, and preserve the restriction of $A_0$ to $D_{\ge0}$. Therefore on $D_{\ge0}\rtimes B_{\mathrm A}$,
$B_{\mathrm A}=V\times U_3$, the character restricting to $A_0$ and to
\[
 \chi(v,h)=\psi(-\lambda+\mu+a-b)
\]
is well defined. In particular on the simple directions the
compensating parameters for $A_0$ are $t_1=-b,\ t_2=a$.

Let $A[d]$ denote \eqref{eq:albert-d} with $u=w=l=0$, so
$A[1]=A_0$. At fixed $d$ the actions on $(u,w,l)$ are
\[
\begin{array}{c|ccc}
 v&u+d\lambda&w+\mu&l+\eta+w\lambda\\
 h&u+bd&w+ad&l+au+cd .
\end{array}
\]
For $d\ne0$, $V$ is transitive with coordinate determinant $d$.
At $A[d]$ the joint action is
\[
 (d(\lambda+b),\mu+ad,\eta+cd+ad\lambda).
\]
The six-dimensional stabilizer $K_d$ is parametrized by
$(v',h)\in V'\times U_3$, with
$(\lambda,\mu,\eta)=(-b,-ad,d(ab-c))$. Its character is
$\chi|_{K_d}=\psi((1-d)a)$.
The average of $\chi|_{K_d}$ over $[K_d]$ vanishes unless $d=1$. For $d=0$, $u$ is fixed
and $V$ acts transitively on $(w,l)$. At $(u,0,0)$ the stabilizer has
dimension seven ($\mu=0,\ \eta=-au$, $\lambda$ free).
For every $u$, $h(0,b,0)$ fixes the whole stratum with character
$\psi(-b)$.

At $d=1$ the stabilizer equations give the exact sequence
\[
 1\longrightarrow V'\longrightarrow K_1\longrightarrow U_3
 \longrightarrow1.
\]
The resulting quotient identification is
$V'\backslash V\simeq K_1\backslash B_{\mathrm A}$,
via $v\mapsto K_1(v,1)$.
Modulo $V'$, the section over $h$ transforms under right multiplication by $(v,1)$ as follows:
\[
 (\lambda,\mu,\eta)\longmapsto
 (\lambda-b,\ \mu-a,\ \eta+ab-c-b\mu).
\]
This shear has determinant one. Thus $K_1$ has measure
$dv'\,da\,db\,dc$ and $[K_1]$ has volume one, with squared
modulus for complex determinants.

\subsection{The two polarizations of the Heisenberg group}\label{ex:coordinates}

Let $N_\beta$ be the Heisenberg radical of the $\beta^\vee$-grading
of $E_7$, with center $X_\beta$. For the two polarizations we fix
the central character $x_\beta(z)\mapsto\psi(-z)$ and use the
commutator convention $[a,c]=aca^{-1}c^{-1}$. In the notation of
Appendix~\ref{sec:pin}, $(\theta,\theta)=2$ and
$\beta=(\theta-\sum e_i)/2$. The pinned tangent vector of $X_\gamma$ is denoted by $E_\gamma$.

\paragraph{A Weyl representative.}
For $E=F^2$ and $L=F^3$ as in Appendix~\ref{sec:pin}, we order the
six weights of $M=E\otimes L$ as $e_1,e_2,e_3,-e_4,-e_5,-e_6$. Thus the Albert grading element (half the
Siegel scalar grading) and the root of its $33$ entry are
\[
 d=\tfrac12(e_1+e_2+e_3-e_4-e_5-e_6),\qquad \delta=e_3-e_6 .
\]
Indeed the diagonal is the exterior product of the two copies of the
third line in $M$. In this notation a grading element is identified
with a vector by the root inner product. The auxiliary roots are
\[
 \kappa=-e_5-e_6,\qquad r_1=\delta-\kappa,\qquad r_2=\kappa-\beta .
\]
Since $(\kappa,\delta)=(\kappa,\beta)=1$ and $E_7$ is simply laced,
$r_1,r_2$ are roots and
\[
 \delta\xrightarrow{s_{r_1}}\kappa\xrightarrow{s_{r_2}}\beta.
\]
For each step $\lambda\mapsto\lambda-r$, write
$[E_{-r},E_\lambda]=\epsilon E_{\lambda-r}$ in the given Chevalley
bases. We take the representative
$n_r(t)=x_r(t)x_{-r}(-t^{-1})x_r(t)$ with $t=-\epsilon$.
On the length-one string,
$\Ad(n_r(t))E_\lambda=-t^{-1}\epsilon E_{\lambda-r}$.
Thus, with $w_A=n_{r_2}(-\epsilon_2)n_{r_1}(-\epsilon_1)$, we have
$w_A x_\delta(z)w_A^{-1}=x_\beta(z)$.
The evaluation at $ae_{33}$ therefore uses $a=-1$.
For representatives $n_r(1)$ we take $a=-\epsilon_1\epsilon_2$,
or generally $a=-\epsilon_w$ if $\Ad(w_A)E_\delta=\epsilon_wE_\beta$.
Since $(d,r_1)=0$ and $(d,r_2)=1$,
\[
 d'=w_A d=d-\kappa+\beta=\tfrac12\theta-e_4 .
\]

\paragraph{The two Lagrangians and their intersection.}
For an even subset $J\subset\{1,\dots,6\}$, let
$\gamma_J=\beta+\sum_{j\in J}e_j$, with $\gamma_{ij}$ denoting the
case $J=\{i,j\}$.
$N_\theta$ has roots $\theta$ and all $\gamma_J$.
The complementary pairs in $N_\beta/X_\beta$ have the following
$d'$-degrees:
\[
\begin{array}{c|r|c|r|c}
 L_C&d'&\text{partner}&d'&\text{number}\\ \hline
 \theta&1&\beta-\theta&0&1\\
 \gamma_{ij},\ 4\notin\{i,j\}&1&-e_i-e_j&0&10\\
 \gamma_{ij},\ 4\in\{i,j\}&0&-e_i-e_j&1&5
\end{array}
\]
These pairs exhaust degree one since $(\beta,e_i)=-1/2$ and
$(\beta,\gamma_J)=2-|J|/2$. The conjugate radical $D_A=w_ADw_A^{-1}$
contains the member of $d'$-degree one in each pair. These span $L_A$.
Besides $X_\beta L_A$ it contains
\[
 e_i-e_4\quad(i\ne4),\qquad \gamma_J\quad(|J|=4,\ 4\notin J),
\]
all of $\beta$-degree zero. Both Lagrangians lift to abelian
products since only partners have a root sum. Their intersection
$I=X_\theta\prod_{i<j,\;4\notin\{i,j\}}X_{\gamma_{ij}}$
has dimension $11$. For $\mathcal P_4=\{14,24,34,45,46\}$
(labels for ordered pairs $i<j$), the complementary products are
\[
 A'=\prod_{ij\in\mathcal P_4} X_{-e_i-e_j},\qquad
 C'=\prod_{ij\in\mathcal P_4} X_{\gamma_{ij}}.
\]
Thus $L_A=IA'$ and $L_C=IC'$. The products are taken in the displayed order. We have
$[I,A']=[I,C']=1$, and counting incidences in $J$ yields the weight sums
\[
 \sum_{\gamma\in\mathrm{wt}(L_C)}\gamma=6\theta+5\beta,\qquad
 \sum_{\gamma\in\mathrm{wt}(N_\theta/X_\theta)}\gamma=16\theta .
\]

\paragraph{Signs of the perfect pairing.}
To fix the signs in the commutator pairing, we use the pinned vector
$E_\beta$ as the lowest vector in the half-spin module $N_\theta/X_\theta$. With the usual opposite pair
$U_{ij},U^-_{ij}$ of root vectors for $\pm(e_i+e_j)$, normalized by
$[U_{ij},U^-_{ij}]=(e_i+e_j)^\vee$, we orient the $\gamma_{ij}$ coordinate
by $[U_{ij},E_\beta]$. Since the root string has length one, this vector
is primitive up to sign. In the exterior realization the two operators are
wedge by the ordered pair and contraction in reverse operator order.
The identity
\[
 [U^-_{ij},[U_{ij},E_\beta]]
 =-[(e_i+e_j)^\vee,E_\beta]=E_\beta
\]
uses $[U^-_{ij},E_\beta]=0$. The mixed brackets for distinct pairs
in $\mathcal P_4$ vanish as their root sums are absent. No higher roots
occur in these commutators. Writing $a(u),c(v)$ for the resulting
coordinates on $A',C'$ and using the pairing
$\langle u,v\rangle=\sum_{ij\in\mathcal P_4}u_{ij}v_{ij}$, we have
\begin{equation}
 [a(u),c(v)]=x_\beta(\langle u,v\rangle).
 \label{ex:comm}
\end{equation}
In preassigned coordinates with $[U_{ij},E_\beta]=s_{ij}E_{\gamma_{ij}}$,
the substitution $v_{ij}\mapsto s_{ij}v_{ij}$ has absolute determinant
$|\det\diag(s_{ij})|=1$. The pairing is
$\langle u,v\rangle_{\rm pinned}=\sum_{ij\in\mathcal P_4}s_{ij}u_{ij}v_{ij}$.
Modulo $I$ the measures are products of the additive root measures.
Since the coefficients are $\pm1$, the two products are Fourier dual
even over dyadic fields.

For any other pinned choice taking $\delta$ to $\beta$ the two
$d'$-degrees still sum to one and lie in $\{-1,0,1\}$.
We take $I$ from the degree-one entries of $L_C$. If the pair
$(\theta,\beta-\theta)$ is exchanged, its orientation is determined by
$[E_{\beta-\theta},E_\theta]=\pm E_\beta$.

\subsection{Partial Fourier transform and evaluation on smooth vectors}\label{an:local}

In the unitary Albert model of \cite{HKT}, the radical acts by trace
characters and the Levi by inverse pullback times a positive character. At infinity the topology on $\Pi^\infty$
is given by the norms $\|d\Pi(D)\Phi\|$ for words in the real Lie algebra.
At finite places we use the inductive limit of the fixed-level spaces.
Throughout, $\mathcal S(k^n)$ denotes the Schwartz--Bruhat space, which
is $C_c^\infty(k^n)$ at finite places.

\subsubsection{The open chart and the change of polarization}

Let $L_A'$ be the product of $X_{\beta-\gamma}$ paired with $X_\gamma$
in $L_A$ (in $N_\beta/X_\beta$, see Section~\ref{ex:coordinates}),
with the commutator pairing oriented by
\[
 [a,c]=a c a^{-1}c^{-1}=x_\beta(a\cdot c),
 \qquad a\in L_A,\quad c\in L_A'.
\]
Thus $C'\subset L_A'$ is dual to $A'$ as in \eqref{ex:comm}.
Let $j=\dim C'$. The function $p_\Phi(\lambda,z)$ is the restriction
of $\Pi(w_A^{-1})\Phi$ at diagonal frequency $\lambda\ne0$ and at
$z=(z_I,u)$ in the coordinates dual to $I,A'$. In particular
$\ell_A(\Phi)=p_\Phi(-1,0)$.
The trace-dual octonion basis is a signed permutation even over
$\mathbb Z_2$.

\begin{lemma}[Change of polarization and smooth sections]\label{an:chart}

On this chart the measure and the unitary change of coordinates
are given by
\begin{align}
 d\mu&=m(\lambda)\,d\lambda\,dz,\qquad m(-1)=1, \label{an:dens}\\
 P_\Phi(\lambda,z_I,\xi)
  &=|\lambda|_k^{-j/2}\int_{k^j}p_\Phi(\lambda,z_I,u)
                  \psi(\xi\cdot u/\lambda)\,du .                 \label{an:four}
\end{align}

Both restriction maps take values in
$C^\infty(k^\times,\mathcal S(k^{16}))$ and are continuous on
compact frequency sets. Conversely, every such section supported in
a fixed compact subset of $k^\times$ is realized by a smooth vector,
continuously. At finite places these sections are locally constant
and compactly supported in all coordinates.
\end{lemma}

\begin{proof}
The commuting complementary roots $\beta-\gamma$ for $\gamma\in L_A$
have Albert degree zero after conjugation. Their Levi multiplier is trivial.
Since $\lambda,z$ determine the cone point, we read off the action
from the commutator relations:
\begin{equation}
 \bigl(\Pi(x_\beta(b)a c)p\bigr)(\lambda,z)
     =\psi(\lambda b+a\cdot z)\,p(\lambda,z-\lambda c).
 \label{an:sch}
\end{equation}
Translations fix the density in $z$, while $m$ is smooth and positive
by scalar homothety. To evaluate $m$ at the frequency corresponding to $A_0$, we translate $A_0$ to the diagonal. The torus sign $-1$ has unit multiplier,
and both the Weyl move and the trace-dual coordinate changes are signed
permutations. Hence $m(-1)=1$ (with frequency $\epsilon_w$ for a general representative).
Equation \eqref{an:four} follows from Plancherel's identity. For
$c\in C'$ and $a\in A'$ the actions in these coordinates are
\[
 \begin{aligned}
 P_{\Pi(c)\Phi}(\lambda,z_I,\xi)&=\psi(\xi\cdot c)P_\Phi(\lambda,z_I,\xi),\\
 P_{\Pi(a)\Phi}(\lambda,z_I,\xi)&=P_\Phi(\lambda,z_I,\xi+\lambda a).
 \end{aligned}
\]

On compact subsets of $k^\times$, the lattices in $L_A,L_A'$ in
\eqref{an:sch} bound the support in $z$ and fix a common translation
level at finite places (with scalar homotheties in $\lambda$).
At infinity the coordinate multipliers and derivatives in $z$ occur
among the derived Schr\"odinger operators. The $\lambda$-derivatives
away from zero are obtained from dilation (and rotation over $\mathbb C$)
by subtracting the contributions of these operators and the scalar term. Thus the weighted
Sobolev norms of $\chi(\lambda)p_\Phi$, $\chi\in C_c^\infty(k^\times)$,
are controlled by smooth-vector seminorms. The Schwartz bounds
follow by Sobolev embedding and partial Fourier transform.

Conversely, by density and scalar homothety there is a smooth $v$
with $\|p_v(\lambda,\cdot)\|_2>0$ near each $\lambda_0\ne0$. For a section
$p$ supported over a compact subset of this neighborhood, set
\[
 \begin{aligned}
 K(\lambda,z,z')&=
 p(\lambda,z)\overline{p_v(\lambda,z')}/\|p_v(\lambda,\cdot)\|_2^2,\\
 \widehat\varphi_+(\lambda,z,c)&=|\lambda|_k^{16}K(\lambda,z,z-\lambda c).
 \end{aligned}
\]
We extend by zero in $\lambda$. Applying \eqref{an:sch}, Fourier
inversion in $(b,a)$ and the substitution $z'=z-\lambda c$, we obtain
\[
 p_{\Pi(\varphi)v}=p .
\]
The lift is continuous by polynomial growth
of the adjoint action on derived words (or finite summation on
fixed levels). A partition in $\lambda$, followed by \eqref{an:four},
completes the proof.
\end{proof}

\subsubsection{Evaluation functionals and their stabilizers}
In the exterior algebra model the vacuum is the vector $1$.
The corresponding character $\chi_0$ of $N_\theta$ has frequency
$-1$ on $X_\beta$ and zero on the other root subgroups. The characters on the graph chart are its translates by $l_X$.

\begin{lemma}[Evaluation functionals]\label{an:eval}

For $\lambda_0\ne0$ every continuous joint eigenfunctional for
$X_\beta L_C$ of frequency $(\lambda_0,z_I^0,\xi_0)$ is a multiple
of the corresponding evaluation of $P$.

In particular
\[
 \ell_C(\Phi)=P_\Phi(-1,0,0)
     =\int_{C'}\ell_A(\Pi(c)\Phi)\,dc
\]
is a nonzero $N_\theta$ eigenfunctional for the vacuum character
$\chi_0$, with $\chi_0(x_\beta(b))=\psi(-b)$.
The inverse exchange has scalar one.
\end{lemma}

\begin{proof}
A compact $X_\beta$-frequency cutoff equal to one near $\lambda_0$
reduces to the Schwartz sections of Lemma~\ref{an:chart}. Character
projection (finite places) or Taylor division by the real coordinate
differences (infinity) annihilates the kernel of evaluation. The same
argument for $X_\beta X_\theta$ uses just the two normal $k$-coordinates
at $(-1,0)$, with Schwartz bounds in the other fifteen. Restriction
has a continuous section given by fixed bumps off $\lambda=0$.

The integral for $\ell_C$ is exactly \eqref{an:sch} at $\lambda=-1$.
For $a\in A'$ one has
\[
 \ell_C(\Pi(a)\Phi)=
     \int_{C'}\psi(a\cdot c)\ell_A(\Pi(c)\Phi)\,dc .
\]
By self-dual Fourier inversion on these Schwartz functions,
$\ell_A(\Phi)=\int_{A'}\ell_C(\Pi(a)\Phi)\,da$.
At any nonzero leading frequency the remaining $N_\theta$ roots
preserve the eigenline, since new brackets lie in $X_\theta$.
Their scalar characters are trivial since the torus $\beta=1$
preserves the line and dilates each such root nontrivially.
In particular, $\ell_C$ has character $\chi_0$.
\end{proof}

Let $M_\theta$ be the Levi of the Heisenberg parabolic. Write
$\theta(m)$ for the character by which it acts on $X_\theta$.
The graph translation $l_X$ uses the opposite pair roots
$-e_i-e_j$.

Let $W=L\oplus L^*$ with its symplectic form of matrix $J_W$
as in Appendix~\ref{sec:pin}. In the fifteen coordinates dual to the roots
$\beta+e_i+e_j$ we use the values of the linear form
$v\mapsto \chi_0(l_X^{-1}v l_X)$ inside $\psi$. These are precisely
the two-form entries of $J_W X$ with the signed root orientations:
the commutator of a pair with its opposite partner is $x_\beta(\pm t u)$,
and all other pairings are zero. The graph convention fixes the signs
by this formula. Denote these fifteen coordinates by $X$ inside $P$,
and the $X_\theta$ frequency by $s$. By \eqref{an:sch} and \eqref{an:four}, the action of $l_X^{-1}$
is translation in these coordinates. The evaluation on the graph chart is
\begin{equation}
 f_\Phi(X)=\ell_C(\Pi(l_X^{-1})\Phi)=P_\Phi(-1,X,0).
 \label{an:arone}
\end{equation}
The map $\Phi\mapsto f_\Phi$ is continuous and surjective onto
$\mathcal S(\mathcal J)$, with a continuous section, where
$\mathcal J$ is the fifteen-dimensional space of Section~\ref{sec:fwdnew}. We write $p_X$ for the monic cubic given by the
Pfaffian ratio in Section~\ref{sec:fil}.
The measure at $(-1,0)$ has density $dX$ in these coordinates by
\eqref{an:dens}. This is a restriction of smooth vectors. A slice of
two fixed frequencies has measure zero for the spectral measure in this chart.

\begin{lemma}\label{an:stab}
On the stabilizer of the vacuum vector in $M_\theta(k)$, the scalar
in $\ell_C(\Pi(m)\Phi)$ is $|\theta(m)|_k^3$. For arbitrary $h\in H$
one has $f_{\Pi(h)\Phi}(X)=f_\Phi(h^{-1}Xh)$. On the nilpotent
fiber $p_X(T)=T^3$ one has
\begin{equation}
 f_{\Pi(x_\alpha(t))\Phi}(X)=f_\Phi(X+tX^2). \label{an:artwo}
\end{equation}
\end{lemma}

\begin{proof}
The vacuum line stabilizer is the parabolic preserving its
annihilator, with Levi roots $e_i-e_j$ and the pair-root radical
fixing the vacuum. By split Bruhat decomposition its vector
stabilizer on adjoint $k$-points is generated by these root subgroups
and the torus $\beta=1$. The root subgroups act trivially on the
functional line by the dilation argument of Lemma~\ref{an:eval}.

For a torus element $t$ with $\beta(t)=1$, the moved diagonal point
is fixed. In the spectral chart the map in the pullback has Jacobian
$|\det(\operatorname{Ad}(t)|L_A)|_k$ there, by the dual action on
the last-row and last-column coordinates. Unitarity and positivity give the positive square root as the multiplier
of $\ell_A$; moving $t$ through the exchange integral contributes the
determinant on $C'$. By duality of $A'$ and $C'$ on this torus and the
weight sum $6\theta+5\beta$ of Section~\ref{ex:coordinates}, the multiplier is
\[
 \begin{aligned}
 |\det(\operatorname{Ad}(t)|L_A)|_k^{1/2}
    |\det(\operatorname{Ad}(t)|C')|_k
 &=|\det(\operatorname{Ad}(t)|L_C)|_k^{1/2}\\
 &=|\theta(t)|_k^3.
 \end{aligned}
\]
This holds at every nonzero leading frequency. Since $H$ fixes
the vacuum, centralizes $X_\theta$ and acts on graphs by conjugation,
its multiplier is one.

Each cyclic subspace of $X$ is isotropic by self-adjointness.
Thus $X^3=0$ on this fiber, so the inverse shear satisfies
\[
 X(1-tX)^{-1}=X+tX^2.
\] Its scale is one by \eqref{eq:pin6},
since $\det(1-tX)=1$ and the lift is one at $t=0$.
Thus $l_X^{-1}x_\alpha(t)l_{X+tX^2}$ stabilizes the vacuum vector
and has $\theta$-character one. This proves \eqref{an:artwo}.
\end{proof}

\subsection{Restriction to the Albert chart and nonvanishing of \texorpdfstring{$R_v$}{Rv}}\label{albert:tests}

\begin{lemma}[Restriction and radical eigenfunctionals]\label{lem:albert-tests}

On each slice $a_3=a_*\ne0$, in particular $a_3=1$, restrictions
of smooth local minimal vectors are Schwartz in $(y,z)$, continuously
at infinity. At finite places their supports on the slice are compact,
uniformly at fixed level. Every compactly supported smooth function
in the chart is realized as such a restriction.

A continuous radical eigenfunctional of nonzero frequency is
zero off the cone and a multiple of evaluation on the cone.
\end{lemma}
\begin{proof}
The eigenfunctional assertion and inclusion of compact tests are
Savin's results in \cite{HKT} (see also \cite[Lemma~8.1 and Propositions~7.2, 8.3]{KS15}). For the restriction estimates we use Lemma~\ref{an:chart}: undoing $w_A$ identifies $\lambda$ with
$\pm a_3$ and $z$ with the signed trace-dual coordinates of the
incident pair.

For transport of evaluation lines the $y$ translations are
\[
 y\mapsto y+a_3q,\qquad x\mapsto x+\bar q\bar z,\qquad
 a_1\mapsto a_1+B(q,y)+a_3 N(q)
\]
with $z,a_2,a_3$ fixed. In $z$ they are
$z\mapsto z+a_3q,\ x\mapsto x+\bar y\bar q,\
a_2\mapsto a_2+B(q,z)+a_3 N(q)$.
These transformations preserve the Schur expression and are linear
Levi operations on the dual cone. The dual action of
$\operatorname{diag}(t,1,1)$ sends $(a_3,y,z)$ to $(ta_3,y,tz)$.

These operations and permutations act transitively: if necessary,
we use $B(q,y)\ne0$ and permutations to obtain $a_3\ne0$, then translate
$y,z$ to zero and rescale. The evaluation lines are thus transported
throughout the nonzero cone.
\end{proof}

For $R_v\Phi_v(1)$ in Section~\ref{sec:fwdnew}, the orbit in
\eqref{eq:albert-d} has $d=1$ and $(u,w,l)=(-\lambda,-\mu,\lambda\mu-\eta)$,
with absolute determinant one. By the lemma the integral on this affine slice converges absolutely and is continuous. At a good place the integral
is over $\mathcal O_v^3$, with vector and character both one, by
Section~\ref{bridge} and \cite{HKT}. Elsewhere we extend the inverse phase times a compact test of integral one
using a compactly supported smooth function in the transverse coordinates. This realizes $R_v\Phi_v(1)=1$.

\section{Comparison of Fourier coefficients}\label{ex:global}
The Albert expansion expresses $\mathcal P$ in terms of $R$ and the scalar $c_A$.
We denote the corresponding factorization scalar in the half-spin expansion
by $c_C$. To compare them we exchange the five complementary root pairs
of Section~\ref{ex:coordinates}.
Factoring both expansions of $\mathcal P$ into local integrals gives
the relation between $R_v$ and $R_{*,v}$ in Proposition~\ref{common}.
We then obtain the inverse integral needed for \eqref{local:J1}.
For the self-dual additive measures, $\operatorname{vol}(F\backslash\A)=1$
and the dual lattice is $F$. By triangularity, reordering the unipotent factors
by height preserves the iterated root measure.

\subsection{The Albert expansion}\label{period:albert}
For nonzero rational rank-one $A$, we define
\[
 K_{\Phi,A}(g)=\int_{[D]}K_\Phi(ng)\,
             \overline{\psi(\langle A,n\rangle)}\,dn .
\]
The nonconstant Fourier support and factorization of evaluations are
described in \cite{HKT}. With the data away from one place fixed, the resulting local
functionals are continuous eigenfunctionals as in
Lemma~\ref{lem:albert-tests}. At $A_0$, all but finitely many
spherical evaluations are one. Fixing auxiliary factors of value one and varying a finite set of
components, we obtain a single scalar $c_A$ with
\[
 K_{\Phi,A_0}(g)=c_A\prod_v (\Pi_v(g_v)\Phi_v)(A_0).
\]
The same argument factors the other nonzero rank-one coefficients,
initially with a scalar for each index.
This scalar cannot vanish. Otherwise rational transitivity and automorphy
would force every nonconstant coefficient to vanish on every translate.
Fourier expansion then implies left $D(\mathbb A)$-invariance.
Conjugating by rational Weyl elements, we obtain left invariance under every local root subgroup. At each place these generate a normal subgroup
by Bruhat decomposition, since the torus normalizes it and the
Weyl representatives are products of root elements.

Right invariance by each local radical would follow, contradicting
injectivity and its multiplication action. For $m$ in the rational Levi,
substitution yields
\[
 K_{\Phi,mA}(g)=K_{\Phi,A}(m^{-1}g).
\]
Conjugation has Jacobian
$\prod_v|\det(\operatorname{Ad}(m)|_D)|_v=1$.
In particular the same scalar applies along each $B_{\mathrm A}(F)$-orbit
because $B_{\mathrm A}$ is unipotent. To compare $A_0$ with a single diagonal entry, we use the two translations above, which send $A_0$ to $e_{33}$ using $q=-T_2$ then $q=-T_3$. The sign $-e_{33}$ can be reached
by the dilation $t=-1$, whose positive multiplier is one by finite
order. Both moves preserve the evaluation scalar at every place.

We first expand on all $[D]$ and then restrict the integration to
$[D_{\ge0}]$. To justify this, on compact representative sets for
the remaining unipotent variables, smoothness at the finite places supplies a
common compact open translation subgroup in the finite part of $D$
by conjugating a fixed right level and taking a common smaller
subgroup. Surviving frequencies thus lie in a fixed fractional
lattice in the real vector space at infinity.

Integration by parts
in all real directions bounds coefficients uniformly by
$C_N(1+\|A\|_\infty)^{-N}$ for each $N$, since the relevant
derivatives are bounded on compact sets. The series is absolutely and uniformly summable for $N>27[F:\mathbb Q]$. This justifies restriction,
regrouping and unfolding, also with absolute values.

The remaining indices are those in \eqref{eq:albert-d}.
For each $B_{\mathrm A}(F)$-orbit with representative $A$ and stabilizer
$K$ the contribution to the Fourier coefficient $\mathcal P$ at $1$ is
\[
 \int_{K(F)\backslash B_{\mathrm A}(\mathbb A)}
              K_{\Phi,A}(m)\,\overline{\chi(m)}\,dm .
\]
This follows by indexing the orbit by $m_0^{-1}A$ for
$m_0\in K(F)\backslash B_{\mathrm A}(F)$ and using the substitution above.
The evaluation formula makes $K_{\Phi,A}$ left $K(\mathbb A)$-invariant
since the Levi character is trivial on unipotents. Integration over $[K]$ imposes the stabilizer character conditions
computed in Section~\ref{sec:albertR3}. Only $d=1$ remains, and the representative $(v_0,1)$ contributes
$\overline{\chi(v_0,1)}=\psi_G(v_0)$. The common Fourier coefficient is
therefore
\[
 \displaystyle
 c_A\int_{V'(\mathbb A)\backslash V(\mathbb A)}
        \prod_v\Phi_v(v_{0,v}^{-1}A_0)\,\psi_G(v_0)\,dv_0
      =c_A\prod_v R_v\Phi_v(1).
\]
The absolute integrals at good places are exactly one. The chosen
tests prove nonvanishing on a pure global tensor. The formula at any fixed element of $G$ follows by right translation. For the contragredient, replacing the test vectors by their complex
conjugates and $\psi$ by $\bar\psi$ conjugates the scalar and all
character factors, with the same densities. In the alternative
$\psi(a+b)$ character convention we replace $\psi_G$ by
$\psi(-\lambda-\mu)$: on $K_d$ the exponent becomes
$\lambda+\mu+a+b=(1-d)a$ again. The short-root parameter
for this convention is $-\lambda$. The comparison of the two evaluations
uses the transported convention $\lambda$ throughout.

\subsection{Exchange of the five root pairs}
\begin{proposition}[Factorization of the half-spin Fourier coefficients]\label{ex:phase}
For $X$ rational in the graph chart, let
$\chi_X(n)=\chi_0(l_X^{-1} n l_X)$ on $N_\theta$, where
$\chi_0$ has the single nontrivial coordinate $\psi(-z)$ on
$X_\beta$. Let $\Phi=\otimes_v\Phi_v$ and let $c_A\ne0$ be the scalar at the
original rank-one element $A_0$. With $\ell_C$ defined by
\eqref{eq:rev-pol}, the Fourier coefficient along $N_\theta$ is
\begin{equation}
 \int_{[N_\theta]} K_\Phi(n g)\chi_X(n)^{-1}\,dn
   =c_A\prod_v\ell_{C,v}\!\left(\Pi_v(l_X^{-1}g_v)\Phi_v\right).
 \label{ex:e2}
\end{equation}
Every other character with restriction $z\mapsto\psi(-z)$ to
$X_\beta$ has zero coefficient.
\end{proposition}

\begin{proof}
\emph{The Albert constant.}
We use the factorization in Section~\ref{period:albert}
and the tests of Section~\ref{albert:tests}. For the specific passage $A_0\mapsto a e_{33}$
the operations there are the two translations in the $y,z$ coordinates by $-T_2,-T_3$
and the scalar $a=\pm1$. The change of variables on $D$ is the inverse
dual of the Levi action. The translations have determinant one and the
scalar has determinant $a^{-27}$ on $D$, of absolute value one.
The positive multiplier of the Levi action is one for these elements.

Conjugating now by the rational
$w_A$ permutes the 27 root parameters with signs. Moving the rational element to the left in the automorphic integral,
we are left with the argument $w_A^{-1}g$ in the Albert model,
precisely as in $\ell_A$.

\emph{Reduction to the $X_\beta L_A$-period.} With $Z_\beta=X_\beta$, we first
take the period over $Z_\beta I$:
\[
 K(g)=\int_{[Z_\beta I]} K_\Phi(x_\beta(z)i g)\psi(z)\,dz\,di.
\]
Since the lifts within each polarization commute, the periods over
$Z_\beta L_A$ and $Z_\beta L_C$ are respectively
$K_A(g)=\int_{[A']}K(a g)\,da$ and $K_C(g)=\int_{[C']}K(c g)\,dc$. Expanding in the ten
omitted roots of $D_A$ and conjugating back by $w_A$, the selected
indices have last diagonal $a\ne0$ and the sixteen coordinates of the off-diagonal entries $y,z$ zero. These roots correspond to the last row and column because the
$\delta^\vee$ grading has degree two on the diagonal root,
one on both off-diagonal octonion entries in the last row and column and zero on the complementary block.
The last-index dilation is congruence by
$\operatorname{diag}(1,1,t)$ on the symplectic cover, hence
$g=\operatorname{diag}(t^{-1},t^{-1},1)$ in the convention
$B\mapsto\det(g)^{-1}gBg^t$ of \cite{HKT}.

The action is $(a,(y,z),(a_1,a_2,x))\mapsto
(t^2a,t(y,z),(a_1,a_2,x))$. This is the coroot since the
other diagonal and triality roots have degree zero and together with
$\delta$ span the rational torus space, the diagonal roots being
mutually orthogonal. The ten complementary entries vanish,
\[
 y=z=0,\quad a\ne0
 \quad\Longrightarrow\quad
 (a_1,a_2,x)=a^{-1}(N(y),N(z),\bar y\bar z)=(0,0,0).
\]
The zero index is excluded, so
\begin{equation}
 K_A(g)=c_A\prod_v\ell_{A,v}(\Pi_v(g_v)\Phi_v).
 \label{ex:e3}
\end{equation}

\emph{The sign and the unfolded measure.}
$K$ is left invariant by $A'(F),C'(F)$, which centralize $Z_\beta I$,
and $K(x_\beta(z)g)=\psi(-z)K(g)$. By \eqref{ex:comm}, for
$v\in F^5$ and $v'\in\A^5$,
\[
 K_A(c(v)c(v')g)
  =\int_{F^5\backslash\A^5}K(a(u)c(v')g)
                   \psi(-\langle u,v\rangle)\,du .
\]
Indeed $a(u)c(v)=x_\beta(\langle u,v\rangle)c(v)a(u)$ and $c(v)$
is rational. Each frequency occurs once. By Fourier summation at $u=0$,
\[
 K(c(v')g)=\sum_{v\in F^5}K_A(c(v+v')g).
\]
Integrating over $F^5\backslash\A^5$, we obtain
\begin{equation}
 K_C(g)=\int_{C'(\A)}K_A(cg)\,dc .
 \label{ex:e4}
\end{equation}
For the reversed order the character sign is positive. Locally, with the same convention,
\[
 \ell_C(\Pi(a(u))\Phi)
  =\int_{k^5}\ell_A(\Pi(c(v))\Phi)\psi(\langle u,v\rangle)\,dv,
\]
because this time $c(v)$ passes $a(u)$ from the left.
Integration in $u$ recovers $\ell_A$ by Fourier inversion.

As in Section~\ref{period:albert}, on compact representatives of the
remaining rational unipotent quotients a common compact open subgroup
at the finite places confines the frequencies to a fixed fractional-ideal
lattice at infinity. Applying powers of the real Laplacian (two
coordinates per complex variable) gives the uniform estimate
\[
 \sup_{\rm representatives}|a_\lambda|
 \le C_N(1+\|\lambda\|^2)^{-N}\quad(N\ge0)
\]
for the smooth additive Fourier coefficients $a_\lambda$, since the
derivatives are bounded on the compact set. Absolute uniform summability
and integration of absolute values justify \eqref{ex:e4}.

For a different pinned switch the proof replaces $5$ throughout
by the number of switched pairs, including dimension zero. The group
$X_\theta$ is always in $L_C$ even when not in $I$.

At a good place we normalize $\Phi^\circ$ to have value one on
primitive integral elements of the rank-one cone
as in \cite{HKT} (see also \cite[Theorem~6.1]{SWood07}). Since $w_A$ is integral,
$\ell_A(\Phi^\circ)=1$.

Commuting $a(u)$, $u\in\mathcal O^5$, through $c(v)$ forces support
on the dual lattice $\mathcal O^5$ by \eqref{ex:comm} and conductor
$\mathcal O$. On it $c(v)$ fixes the vector. Hence
$\ell_A(\Pi(c(v))\Phi^\circ)=\mathbf1_{\mathcal O^5}(v)$,
so the integral defining $\ell_C(\Phi^\circ)$ equals one.
Thus \eqref{ex:e3}--\eqref{ex:e4} factor with local integrals equal
to one at good places.
The integrals converge elsewhere by local polarization, so
\begin{equation}
 K_C(g)=c_A\prod_v \ell_{C,v}(\Pi_v(g_v)\Phi_v).
 \label{ex:e5}
\end{equation}
This is an equality of linear functionals, including the phase of the
automorphic realization.

\emph{The $N_\theta$-Fourier coefficient and its support.}
By the local eigenproperty of $\ell_C$,
\[
 K_C(ng)=\chi_0(n)K_C(g),\qquad n\in N_\theta(\A).
\]
Since $X_\theta\subset L_C$, the $X_\beta L_C$-period already averages the
center of $N_\theta$. After that average one has an ordinary Fourier
expansion on $N_\theta/X_\theta$. The $X_\beta L_C$-period prescribes the
$\beta$ coordinate and the fifteen $\gamma_{ij}$ coordinates.
The full period at $\chi_0$ is the further projection of $K_C$ on
the remaining sixteen coordinates, and so equals $K_C$ by covariance
and volume one.

The fifteen commuting $X_{-e_i-e_j}$ normalize $X_\beta L_C$ and
fix $X_\beta,X_\theta$. Equation \eqref{ex:comm} holds for all fifteen
pairs since the sum for distinct pairs has $\beta$-degree two and
is different from $\beta$. For the lower graph translation $l_X$ with signed
alternating entries $t_{ij}$, conjugation by $l_X^{-1}$ yields
\[
 (z,(v_{ij}))\mapsto
 \left(z-\sum_{i<j}t_{ij}v_{ij},(v_{ij})\right).
\]
The corresponding root character is
$\chi_X|_{X_{\gamma_{ij}}}(v)=\psi(t_{ij}v)$.
The central frequency is $-1$ and the shear has determinant one.
Thus each rational full $\chi$ at this frequency determines a unique
rational $l_X$ with $\chi|_{X_\beta L_C}=\chi_X|_{X_\beta L_C}$.
By automorphy the $X_\beta L_C$-period is $K_C(l_X^{-1}g)$, an
$N_\theta$-eigenfunction of character $\chi_X$. Therefore full projection gives
\[
 \int_{[N_\theta]}K_\Phi(ng)\chi(n)^{-1}\,dn
   =\begin{cases}
     K_C(l_X^{-1}g),&\chi=\chi_X,\\
     0,&\chi\ne\chi_X.
    \end{cases}
\]
In the first case \eqref{ex:e5} identifies the value with \eqref{ex:e2}.
\end{proof}

In particular, when the leading coordinate is normalized and the second
component is zero, only the vacuum remains. In exterior coordinates the
vacuum is pure, and the graph is its translate, so every surviving index
at this frequency is pure. For a different nonzero rational leading
frequency, the coroot $\theta^\vee$ scales $X_\beta$ with weight one and
reduces the support assertion to this case.

\subsection{The half-spin expansion}\label{sec:sp}
The coefficient at each graph character is computed in Proposition~\ref{ex:phase},
with $c_C=c_A$. We determine which of these characters contribute
to $\mathcal P$, whose integration multiplier is $\chi_*^{-1}$.
Let $Z=X_\theta$ and $Y=N_\theta/Z$. Put $B_s=D^+U_G$,
$K_*=X_\alpha\times U_3$ and $L_*=D^0\rtimes K_*$. Then
$D_*=B_s\rtimes L_*$.
Here $B_s\subset N_\theta$ contains $Z$ and has dimension $11$.
Averaging over $[Z]$ and then $[B_s/Z]$ amounts to retaining in
the Fourier series on $[Y]$ precisely the rational frequencies
restricting to the prescribed character on $B_s$. In particular the
$\beta$ value is $-1$. This Fourier series is a sum of point
evaluations, with no normal derivatives. By polarization the surviving
indices are $\chi_X$ with the same rational leading frequency and
coefficient $c_C$.

\subsubsection{Character restrictions in the graph chart}
In the coordinates $(v,w')$ on $E\otimes W$, the graph annihilator
plane is $\{(v,Xv)\}$. Its isotropy is expressed by $J_W X=X^tJ_W$. The four coordinates of $U_G/Z$ are obtained by
expanding the orbit of the long simple root under $x_\alpha(t)$
in divided powers. The signed polynomial in \eqref{eq:pin5}--\eqref{eq:pin6}
shows that agreement with the vacuum on these four coordinates is
equivalent to
\[
 \operatorname{pf}(J_W(I-tX))/\operatorname{pf}(J_W)=1 .
\]
By the cyclic-space argument, $X^3=0$. Here we use the polynomial
identity over the characteristic-zero field itself.

For the restriction to $D^+$ we instead grade by the scalar acting on $L$
with weight $1$ and on $L^*$ with weight $-1$.
With $M=E\otimes L$, the spin module in the chart relative to
$M\oplus M^*$ is $\bigwedge^{\rm odd}M$ with the half-determinant
shift. Indeed the vacuum plane intersects $M$ in the three-dimensional
$v(L)$, and the half-spin component is the one of this parity.
In degrees $1,3,5$ the weights are $-2,0,2$ and dimensions $6,20,6$.
The invariant pairing with the opposite weights is perfect.
The six $D^+$ lines are the whole weight $2$ subspace in $Y$,
so the degree-one component of the frequency vanishes.

To prove both directions of the intersection criterion, we take an annihilator
plane $U'$ and put $T=U'\cap M$. Clifford multiplication by
$T$ is wedge, so a spinor it annihilates is divisible by a volume form of
$T$. The projection to $M^*$ has dimension $6-\dim T$ and lies in
$T^\perp$, hence equals it. On a complement of $T$ the remaining
equations are contractions plus wedge by a skew map. The exponential
of the corresponding bivector, with the sign giving cancellation of
these two terms, conjugates these equations to all contractions.
Only a nonzero scalar remains. Thus the least exterior degree equals $\dim T$.

The graph projection on the first copy embeds
$T$ into $L$, hence $\dim T\le3$. It follows that the $D^+$ condition
is equivalent to $\dim T=3$, or $XL\subset L$. Consequently the remaining indices are exactly
\[
 X(P,B')=\begin{pmatrix}P&B'\\0&P^t\end{pmatrix},
 \qquad (B')^t=-B',\qquad P\text{ nilpotent}.
\]
Indeed the Pfaffian polynomial is $\det(TI-P)$ by squaring and its
leading term. This includes $P=0$ and all possible skew blocks.

\subsubsection{Orbits and stabilizer characters}
We identify $M$ with $L_v\oplus L_{w'}$. Now $T=\{(u,Pu)\}$.
The action of $D^0=\bigwedge^2 M$ is exterior multiplication
by the exponential of the bivector (up to the common Clifford sign).
The degree-five term changes by the projected bivector times
the degree-three term. Thus the stabilizer in $D^0$ is
$K_P=T\wedge M$, of dimension $12$, and its quotient is
$\bigwedge^2(M/T)$ of dimension $3$, which is the $B'$-space.
We identify $M/T$ by $(v,w')\mapsto w'-Pv$.
In the ordered basis $(v(L),w'(L))$, a skew matrix
$Z_D=\left(\begin{smallmatrix}U&D_1\\-D_1^t&U'\end{smallmatrix}\right)$
projects to
\[
 q_P(Z_D)=(-P,I) Z_D(-P,I)^t
          =PUP^t-PD_1+D_1^tP^t+U'.
\]
For $(v,w')=((u,y),(Pu+B'y,P^ty))$ the $M^*$ component in
the orthogonal pairing has coordinates $(-P^ty,y)$ on $M$.
The change of $w'-Pv$ on its $L$ coordinates under the upper skew
matrix is therefore $q_P(Z_D)y$. The inverse action changes $B'$
by $-q_P(Z_D)$. This also shows that the graph stays in the chart
with its leading value fixed. Alternatively $D^0$ preserves the
specified restriction to $B_s$. The triangular basis
$(v_i+\sum_j P_{ji}w'_j,w'_i)$ has determinant one, also on
the exterior square. In this basis the twelve kernel coordinates are followed by
$dU'_{12}dU'_{13}dU'_{23}$ on the quotient, without a trace factor.

At any rational frequency, the stabilizer in $L_*$ acts trivially
on its Fourier functional over the adeles. Indeed it is unipotent
and in the graph stabilizer, where the scalar is trivial by the
local stabilizer calculation. Hence a nonzero orbit integral requires
$\chi_*|_{K_P}=1$. Let $p$ be the alternating form corresponding to
$\chi_*|_{D^0}$. Equivalently, $T\subset\operatorname{rad}p$.
In these coordinates $p=(dv_3-dw'_2)\wedge dw'_3$.
Independence of the two covectors in $p$ implies $P_{3j}=0$ and
$P_{2j}=\delta_{3j}$, and nilpotence implies $P_{11}=0$. Thus
\[
  P=\begin{pmatrix}0&s&r\\0&0&1\\0&0&0\end{pmatrix}.
\]
In particular the entry $P_{23}=1$ is already determined.

By $D^0(F)$ we may set $B'=0$ at any rational point. This slice
is preserved by $K_*$. For $h=u(a_1,b_1,c_1)\in U_3$ and $x_\alpha(t)$,
the direct actions there are
\[
 hPh^{-1}=P+(a_1-sb_1)E_{13},\qquad
 P(1+tP)^{-1}=P-tsE_{13}.
\]
The second is the induced fractional action, with spin multiplier
one since its square is $\det(1+tX)^{\pm1}=1$ and the lift is
unipotent. The first is ordinary conjugation. The two actions
commute.

In general, writing $p_0=P_{23}$, the translation coefficients are $(p_0,-s,-sp_0)$. The character
coefficients are $(1,-1,-1)$ by the common character, so triviality
on the kernel requires proportionality. With our choice of character $s=1$ is
necessary and sufficient. In particular $s=0$ fails even for
the $23$ direction alone, regardless of whether the original
skew block made $X^2$ nonzero. Thus only the regular rational orbit represented by
$X_0=X(E_{12}+E_{23},0)$ contributes, as in the three-block description
after the specified basis conversion.

\subsubsection{Quotient differentials and the unfolded integral}
The stabilizer in $L_*$ of $P_0=E_{12}+E_{23}$ is
$L_0=K_{P_0}\rtimes K_0$, with
$K_0=\{(x_\alpha(a_1-b_1),u(a_1,b_1,c_1))\}$.
This follows since $D^0$ does not change $P$, and $K_*$ preserves
the slice. On $L_0$ the character is trivial. The coordinates
$(a_1,b_1,c_1,r)$ on $K_*$ from $k_0x_\alpha(r)$ have
Jacobian of absolute value one. We use the representatives
\[
           x_\alpha(r)n(C(a,b,c))\qquad\text{in } L_0\backslash L_* .
\]
To see both the order and the density, write an element as
$d_0k_0x_\alpha(r)n(C)$ with $d_0\in K_{P_0}$.
The $D^0$ component in semidirect product coordinates is
$d_0+\operatorname{Ad}(k_0x_\alpha(r))n(C)$, interpreting the
last term additively.

The action of $k_0$ on $D^0$ and its
invariant kernel has determinant one. The action of $x_\alpha(r)$
identifies $K_{P_r}$ with $K_{P_0}$ for
$P_r=P_0+rE_{13}$, since it takes $P_r$ to $P_0$.
On $M$ it maps $(u,P_ru)$ to $(u+rP_ru,P_ru)$, a basis change
of determinant $1$ on the graph. Its determinant on $M$ is $1$,
and hence it has determinant $1$ on the quotient, on the exterior
quotient and on the kernel in the triangular bases above.
Finally $n(C)$ is the skew matrix with $D_1=C$, $U=U'=0$.
Its inverse graph action adds
\[
 -q_{P_r}(n(C))=P_r C-CP_r^t,\qquad
 (P_r C-CP_r^t)_{12,13,23}=(a+rb,b+rc,c).
\]
In particular
\[
 \frac{\partial(a+rb,b+rc,c)}{\partial(a,b,c)}
 =\begin{pmatrix}1&r&0\\0&1&r\\0&0&1\end{pmatrix}.
\]
The kernel and quotient coordinates are unique and polynomial, with product measure by block triangularity. Derivatives in $r,k_0$ enter
only the off-diagonal block. At the Lie lattice level
$B_{ij}\mapsto B_{ij}J_2$ on split quaternion blocks permutes the
four matrix units up to signs. The three diagonal entries map to
primitive pairs.

To justify the unfolding, let $\Theta_\chi$ denote the full
$N_\theta$ coefficient at the rational index $\chi$. On compact
sets of $L_*(\mathbb A)$ the sum of absolute values of these
coefficients is bounded by a summable majorant. At fixed finite
level the frequencies are in a fractional lattice and arbitrary
powers of its archimedean norm are absorbed by real integration
by parts on $[Y]$, after the central average.

For a representative $\chi$ with stabilizer $L_\chi$, the orbit sum at $l$ is
$\sum_{\gamma\in L_\chi(F)\backslash L_*(F)}\Theta_\chi(\gamma l)$
by rational conjugation. The explicit elimination above supplies rational sections on the needed slices.

We unfold the absolutely convergent sum over a compact fundamental set.
The integral over $[L_\chi]$, taken first, is either zero or its volume
one. This justifies imposing both character tests before writing the
surviving integral. On the final representatives the inverse character is
$\psi(r)\bar\psi(c)$. By equivariance of the original evaluations,
\[
 \begin{split}
 & f_{\Pi(x_\alpha(r)n(C))\Phi}(X_0)
     =f_\Phi\big(n(C)^{-1}(X_0+rX_0^2)n(C)\big),\\
 &\int_{[D_*]}K_\Phi(d)\chi_*^{-1}(d)\,dd
     =c_C\int_{\mathbb A^4}\prod_v
       f_{\Phi_v}\big(n(C_v)^{-1}(X_0+r_vX_0^2)n(C_v)\big)
               \psi(r)\bar\psi(c)\,dr\,da\,db\,dc .
 \end{split}
\]
Here $n(C)$ inside a group action uses the paired convention.
The inverse action on $X_0$ first increases $r$, then contributes
the skew triple displayed above.

\subsection{The local scalars and their product}\label{sec:end}
To invert the orbit coordinates above, we recover $r$ from the
top-left block. For the skew triple $(u,v,w)$ the polynomial left inverse is
\[
 c=w,\qquad b=v-rc,\qquad a=u-rb .
\]
Polynomial weights in the integration parameters are bounded by
polynomials in the graph norm, and all chain-rule coefficients are polynomial. The restrictions are therefore compact locally constant tests or
Schwartz functions, continuously, also on compact translates and after
infinitesimal differentiation over either infinite field. The integral in $r$ equals $Q_{\rm p}\Phi(n(C))$; the remaining integral equals $R_*\Phi(1)$.

At a good place the normalized spherical vector has vacuum value one by
Proposition~\ref{ex:phase} and its proof. The function on the graph chart
$f_{\Phi^\circ}$ is the indicator of integral $X$ by
\hyperref[par:spherical]{the spherical support calculation}
in Section~\ref{sec:fil}.
That calculation uses the evaluation at the vacuum and integral
root subgroups, independently of the product formula for $b_v$. The four-variable integrand without phase
is therefore the indicator of $\mathcal O^4$, whose twisted integral and absolute
integral are both one. The forward integrand has the analogous
three-variable property. This proves absolute convergence of the adelic integral, including
the product of the compact integral factors outside a finite set.
The two period expansions now give the equality of linear functionals
\[
 c_A\prod_v R_v\Phi_v(1)=c_C\prod_v R_{*,v}\Phi_v(1),
\]
with $c_A=c_C\ne0$.
Let $\Phi^0$ be chosen with nonzero left side, as in the Albert calculation.
Every local value on both sides is nonzero. Varying one component, cancelling the others and translating by $G$, we obtain
\[
 R_v\Phi_v(g)=b_vR_{*,v}\Phi_v(g)
 \quad(\Phi_v\in\Pi_v^\infty,\ g\in G(F_v)),
\]
where $b_v=R_v\Phi_v^0(1)/R_{*,v}\Phi_v^0(1)$.
Thus $b_v=1$ at good places. Evaluating on $\Phi^0$, we obtain
$\prod_v b_v=1$, proving Proposition~\ref{common}.

\paragraph{Dual convention.}
For the formula on the contragredient $\Pi^\vee$ in the Albert model,
we use the inverse character. Complex conjugation commutes with the
ordinary integrals, including
partial Fourier exchange with the conjugate kernel, so
\[
 R_v^\vee(\overline\Phi)=\overline{b_v}R_{*,v}^\vee(\overline\Phi).
\]

The change of pinning is separate. To pass from $(+,+)$ to
$(+,-)$ in $H$ we use the rational element with both paired diagonal
blocks $\operatorname{diag}(-1,-1,1)$ and the corresponding change of signs on $G$. All affected coordinates acquire unit signs.
Thus the dual inverse \eqref{eq:bridge-b2} contributes
$\overline b_v$, so the multiplier in \eqref{eq:adjunction-j} is $\overline b_v^{-1}$ after solving for the transpose.

\subsection{The inverse integral for the Shalika evaluation}\label{sec:inverse}
We invert \eqref{eq:bridge-b1} in the coordinates of Section~\ref{rev-zeta}.
\begin{proposition}\label{prop:inverse}
For all $\Phi\in\Pi^\infty$ over $(F_v,\psi_v)$ as in Proposition~\ref{common} one has
\begin{equation}
 \int_{k^\times\times k^2}
 R(\Pi_{\rm p}(d(y)\bar n(B(x,z)))\Phi)(1)
          |y|_k^{-2}\,dx\,dz\,\frac{dy}{|y|_k}=b_v Q\Phi(1).
 \label{eq:bridge-b2}
\end{equation}
The integral converges absolutely and defines a continuous linear
functional on $\Pi^\infty$.
\end{proposition}
\begin{proof}
First $R(\Pi_{\rm p}(n)\Phi)(1)=\psi_H(n)R\Phi(1)$ for
$n\in N_H$. Indeed $n(C)$ pairs by $C_{33}$ on the orbit of $A_0$.
For $h\in U_3$, we write $hA_0=v_h^{-1}A_0$ with
$\psi_G(v_h)=\psi(h_{12}-h_{23})$. In the amplitude we replace $v$ by $v_h v$ and use normality of $V'$ in $V$.

For this computation let $q_\Phi(h)=Q_{\rm p}\Phi(h)$.
For upper unitriangular $M$, the images under the paired-to-block
permutation and the character factors on $q_\Phi$ are as follows:
\[
 \begin{array}{c|c|c}
 &\text{image}&\text{left action on }q_\Phi\\ \hline
 d(y)&\Delta(\diag(y,1))&1\\
 \bar n(B)&U\text{ of trace }0&1\\
 m_3(M)=\diag(M,M^{-t})&U\text{ of trace }M_{12}-M_{23}&\psi(M_{12}-M_{23})
 \end{array}
\]
The $12$ block in the last row has diagonal $M_{12},(M^{-t})_{32}$.
For $\bar n(B)$ only its lower left entry can be nonzero.
By \eqref{eq:bridge-b1} and $n(C)d(y)=d(y)n(C/y)$, the numerator on the left is
\begin{equation}
 b_v |y|_k^3\int_{k^3}
 q_\Phi(n(C(a,b,c))\bar n(B(x,z)))\bar\psi(yc)\,da\,db\,dc.
 \label{eq:I1}
\end{equation}
Before inversion the weighted measure reduces to
$|y|_k^3\cdot |y|_k^{-2}\,dy/|y|_k=dy$.

At finite places the first two simple-root bounds of
Section~\ref{rev-zeta} bound
$T=\max(1,|z|_k)$ and $D_0/T^2$, where
$D_0=\max(1,|z|_k^2,|x|_k)$. Thus the family of $\bar n(B)$-translates of $\Phi$ is finite.
By \eqref{eq:I1} the support in $y$ is uniformly compact.

At infinity we use the comparable Euclidean exterior norms (squared over
$\mathbb C$). For $\bar n(B)=n_0t_Bk_B$, the height of $t_B^{\pm1}$
is polynomial in $1+D_0$. The four-variable restriction bounds the
Fourier transform in \eqref{eq:I1} with $\bar n$ removed by
$p_N(\Phi)(1+|y|_k)^{-N}$. We apply it to $\Pi_{\rm p}(t_Bk_B)\Phi$
and remove $n_0$ by equivariance, at a cost $(1+D_0)^{j_N}$
from commuting the fixed derived words through $t_B$.
Right differentiation in a simple-root direction at $d(y)t_B$,
before the compact factor, gains the corresponding character
differential (at least a constant times $|\gamma(t_B)|_k^{1/2}$
in one of the two real directions over $\mathbb C$). Iteration
inserts derived vectors after $t_B$, keeping the exponent $j_N$
fixed. Since $\max(T,D_0/T^2)\ge D_0^{1/3}$, we obtain for all
$m,N$
\[
 |y|_k^{-3}|R(\Pi_{\rm p}(d(y)\bar n(B(x,z)))\Phi)(1)|
 \le p_{m,N}(\Phi)(1+D_0)^{-m}(1+|y|_k)^{-N}.
\]
This proves integrability also at $y=0$.

Integrating first in $y$ evaluates the $c$ marginal at zero.
For the subsequent inversion in $x$ we use the identity, with $M=I+CB$,
\[
 n(C)\bar n(B)=\bar n(BM^{-1})m_3(M)n(M^{-1}C).
\]
This follows by multiplication and $M^tB=BM$.
To isolate the $x$-phase in the integral, we first commute $B(x,0)$
past $C(a,b,0)$, keeping $\bar n(B(0,z))$ on the right. Here
$M=I+bx E_{23}$ and $BM^{-1}=B$. The change of variables
$(a,b)\mapsto(a-b^2x,b)$ has absolute determinant one.
Translation in $a$ leaves
\[
 \int_{k^2} q_\Phi(n(C(a,b,0))\bar n(B(0,z)))\bar\psi(bx)\,da\,db.
\]
For fixed $z$ this is a Schwartz transform in $x$ by restriction to
$c=0$ and integration in $a$. Fourier inversion in $x$ then sets $b=0$. To finish the inversion, we apply the same matrix identity to $B(0,z)$ and $C(a,0,0)$:
\[
 M=I+azE_{23},\quad BM^{-1}=B(-az^2,z),\quad M^{-1}C=C .
\]
Inversion in $z$ sets $a=0$. The integral is therefore $b_vq_\Phi(1)$.
The dual assertion follows by conjugation.
\end{proof}

\section{The forward pairing on the Albert orbit}\label{sec:forward-pairing}
With $A$ defined using $dg/dv$ on $V\backslash G$ and $B_\pi$ normalized
as in Section~\ref{join}, the $H$-Whittaker form of $Z_h$ in
Theorem~\ref{thm:fwdnew} is
\begin{equation}
 \mathcal P_H Z_{\cdot}=A(\Phi,f)(1)\,A^\vee(\Psi,f^\vee)(1). \label{eq:fwdnewI}
\end{equation}

By \eqref{local:W} and \eqref{local:T} and the compact tests constructed
there, $A$ is nonzero, absolutely convergent and continuous for the smooth-vector topology. It is diagonally $G$-invariant and
$H$-equivariant with left character $\psi_H$. For $Z$,
by \eqref{local:C}, continuity and absolute convergence follow from
$1-d,3-e>0$, also for the derivatives in Proposition~\ref{prop:reg}.
Section~\ref{sec:descent} uses \eqref{eq:fwdnewI} to normalize
the descended form.

\subsection{The orbit of \texorpdfstring{$A_0$}{A0} and its quotient measure}\label{sec:frame-fiber}
The moment map is
$\mu(A)=(a_1,a_2,a_3,\operatorname{Tr}x,\operatorname{Tr}y,
\operatorname{Tr}z)$, and the prescribed frequency is $m_0=(0,0,1,0,0,0)$.
On $\mu^{-1}(m_0)$ the entries $x,y,z$ are traceless and null, with
$x=yz$ and $xy=xz=0$. For the quotient measure on this fiber we use
root differentials and a cocharacter basis on each torus.

\begin{lemma}[The orbit of $A_0$]\label{frame:measure}
On the open fiber the map $g\mapsto g^{-1}A_0$ induces an isomorphism
$V'\backslash G\simeq\mu^{-1}(m_0)_{x\ne0}$.
Under this isomorphism the quotient measures satisfy
\[
 \frac{d\mu_\Omega}{d\mu}=\frac{dg}{dv'} .
\]
\end{lemma}
\begin{proof}
The finite-place orbit is computed by Savin in \cite{HKT}.
The same algebraic reduction works at infinity: the highest-line
orbit is the projective null quadric (dimension five, primitive short
weight). With $x=S_1$, multiplication puts $y,z$ in the span of
$S_1,T_2,T_3$ with determinant one modulo $S_1$.
The long $\SL_2$ and two shears of the octonion coordinates reduce the pair to $(T_2,T_3)$
with stabilizer $V'$ by Section~\ref{sec:albertR3}.
It remains to compare the densities.

At $A_0$ write subscripts $y,z$ for the two tangent components. Then
\[
 \begin{aligned}
 d\operatorname{Tr}x&=(dy)_{S_3}+(dz)_{S_2},\\
 d\mu\bigl(-(S_2)_y,-(S_3)_z,\partial_{a_3},
             (S_3)_y,e_y,e_z\bigr)&=I_6 .
 \end{aligned}
\]
The torus and four moving long roots supply six independent $T$
coordinates. The $D_2,D_3$ columns complete the two unimodular
bases $(e,f-e)$. For the $S$ block we use rows
$(y_1,y_2,y_3,z_1,z_2,z_3)$ in the $S_i$ coordinates and columns
$(-(S_2)_y,-(S_3)_z,(S_3)_y,D'_1,D'_2,D'_3)$. The last three are
$(-S_3,S_2),(0,-S_1),(S_1,0)$. After clearing the $y_3$ entry of $D'_1$, the matrix is a signed
permutation matrix. Hence the absolute Jacobian is one, and the density
on the orbit follows by invariance.
\end{proof}

\subsection{Fourier inversion on the regular chart}
We first prove the integral identity for compact smooth tests in the
chart where $d\mu$ is surjective and the three octonions are independent
modulo scalars, using $p_0\in C_c^\infty(G)$ in place of the source
coefficient. The character on the symmetric radical has frequency $m_0$.
Over $\supp p_0$, the left inverses defined by full-rank minors are bounded
on finitely many charts of the regular locus. Hence the three upper triangular variables
stay bounded on intersecting supports. Integrating the product over the fibers
in the submersion charts defines a
compactly supported smooth function $\rho$ of the six symmetric
coordinates, with uniform seminorms and common level at finite places. By Fourier inversion, $\mathcal F^{-1}\widehat\rho(m_0)=\rho(m_0)$.

By the stabilizer equations of Section~\ref{sec:albertR3}, for each
$h\in U_3$ there is a unique $v\in V'\backslash V$ satisfying the
orbit identities below. The correspondence matches the characters
and preserves the quotient measures:
\begin{equation}\label{frame:action}
 hA_0=v^{-1}A_0,\quad h^{-1}A_0=vA_0,\quad
 \psi_H(h)=\psi_G(v),\quad |dh/dv|=1 .
\end{equation}
The two amplitudes have arguments $(v^{-1}wxg,wx)$ and phase
$\bar\psi_G(v)$, with $w\in V'\backslash V$, $x\in V\backslash G$.
The substitution $(v,w)\mapsto(v^{-1}w,w)$ separates the twisted
integrals. By Lemma~\ref{frame:measure},
\begin{equation}
 \mathcal P_H\!\left(\int_G F_{\Pi(\cdot)\Phi,\Psi}(g)p_0(g)\,dg\right)
 =
 \int_{(V\backslash G)^2} R\Phi(x)R^\vee\Psi(y)\,
 \mathcal P_G[p_0(y^{-1}(\cdot)x)]\,d\dot x\,d\dot y. \label{local:F}
\end{equation}
The intermediate kernel is
$\int_{V\backslash G}R\Phi(yg)R^\vee\Psi(y)\,d\dot y$.
In the last substitution $yg=vx$, we use the equivariance
$R\Phi(vx)=\bar\psi_G(v)R\Phi(x)$.

At infinity we truncate the coefficient by $\chi(\ell(g)/R)$ with
$\chi\in C_c^\infty(\mathbb R)$ one near zero and
$\ell(g)=\log(2+\|\Ad g\|^2+\|\Ad g^{-1}\|^2)$.
All positive-order left-right derivatives of $\ell$ are bounded.
Thus the truncations converge in the weak Schwartz space with one
extra polynomial power, uniformly under compact translates. By
\eqref{local:C} and Proposition~\ref{prop:reg}, we may pass to the limit
on both sides.

At finite places \cite[Propositions~2.11--2.12]{LM} give a common
$N_H$ cutoff (since $G$ commutes with $H$) and compact support of the
intermediate kernel in $g$. For $x,y$ in compact lifts of the two
supports, the truncations with fixed left and right compact open
invariance and the full coefficient have a common level after translation. By \cite[Proposition~2.11]{LM} one $V$ cutoff
works for all of them. By including its two-sided translates and the
kernel support in the truncation, we remove the cutoff on $G$ without
temperedness.

With our normalization, for $p(g)=B_\pi(\pi(g)f,f^\vee)$,
\[
 \mathcal P_G[p(y^{-1}(\cdot)x)]=W_f(x)W_{f^\vee}^\vee(y).
\]
Substitution into \eqref{local:F} proves \eqref{eq:fwdnewI} on test functions supported in the regular locus.

\subsection{Extension to smooth vectors}
\begin{lemma}[Determination by test functions on the regular locus]\label{frame:tests}
At infinity a continuous $(N_H,\psi_H)$-equivariant functional
on $\Pi^\infty$ is determined by the compactly supported test functions on the regular locus considered above.
The same holds on the smooth dual with inverse character.
\end{lemma}
\begin{proof}
Let $L$ vanish on test functions supported in the regular locus. Each fixed compact cone test space
maps continuously into $\Pi^\infty$ by \cite{HKT} (see also \cite[Lemma~8.1]{KS15}) and the closed graph
theorem in the common Hilbert model. The restriction $T$ of $L$ is
a distribution. Differentiating the six abelian character identities, we obtain
$(\mu_i-m_{0,i})T=0$ for $1\le i\le6$. Since $L$ vanishes on
tests supported in the regular locus,
$\supp T\subseteq\mu^{-1}(m_0)\cap\{x=0\}$.
Regularity for $x\ne0$ follows from Lemma~\ref{frame:measure}.
On $\supp T$ the group $h_{23}$ fixes every point; we take a real
one-parameter subgroup with character $e^{i\lambda t}$, $\lambda\ne0$.
On a bounded interval of compact test translates $\phi_t$ we take a
common order $j$ for $T$. The linear Albert action makes their
$j$-jets on $\supp T$ polynomial in $t$ of bounded degree.
Polynomial interpolation has error with zero $j$-jet there. It is annihilated by $T$: by Taylor's formula the derivatives of order $i$ are $o(\delta^{j-i})$ on a $\delta$-tube, and mollified cutoffs cost
$O(\delta^{-i})$. Hence $T(\phi_t)=e^{i\lambda t}T(\phi)$ is polynomial,
so $T=0$.

We choose compact smooth cutoffs $\chi=1$ near $m_0$, zero near $0$,
and $\eta=1$ near $0$ on the Albert space. Then
\[
 L(\Phi)=L((\chi\circ\mu)\Phi)
 =\lim_{R\to\infty}L\bigl(\eta(A/R)(\chi\circ\mu)\Phi\bigr)=0 .
\]
The first multiplier is a Schwartz average on $N_3$ preserving $L$;
the second is an approximate identity on the abelian radical in
every smooth seminorm, by polynomial adjoint growth. The tests are
compact off the vertex. The same proof applies to the smooth dual.
\end{proof}

Both sides of \eqref{eq:fwdnewI} are continuous with characters
$\psi_H,\psi_H^{-1}$ in the two minimal vectors. Applying
Lemma~\ref{frame:tests} successively to the two variables proves the
identity at infinity. At finite places the full quotient is as in \cite{HKT},
with the character on the orbit of $A_0$ determined by \eqref{frame:action}.

\subsection{Uniqueness of the Whittaker pullback}\label{sec:pullback}
At finite places
\[
 \Pi_{N_H,\psi_H}\simeq\mathrm{c\!-\!Ind}_V^G\bar\psi_G
\]
by \cite[Proposition~11.1]{GSHowe}. The sign follows from
$R\Phi(vx)=\bar\psi_G(v)R\Phi(x)$, and the integral defining $R$ realizes
this isomorphism by \cite{HKT}.
After tensoring with $\pi$ and taking diagonal $G$-coinvariants,
Frobenius reciprocity identifies the resulting space with the Whittaker
quotient. By Whittaker uniqueness,
$\dim\bigl((\Pi_{N_H,\psi_H}\otimes\pi)_G\bigr)=1$.

At infinity Lemma~\ref{frame:tests} reduces to the regular fiber
(the six moment differences generate its local vanishing ideal).
After untwisting by \eqref{frame:action} and integrating along
$V'\backslash V$ with Haar measure, the functionals factor through $R$.
On compact $\pi^\infty$-valued tests on $G$, the substitution of
$\pi(x)f$ for $f$ at $x$ reduces the functional, by right invariance,
to Haar integration against a continuous $(V,\psi_G)$-functional
(using local Fourier expansion for vector-valued tests). Whittaker uniqueness identifies the pullback from any nonzero
$G$-invariant, $H$-equivariant map to an irreducible generic target with a multiple of
$A(\cdot,\cdot)(1)$.

\section{The reverse pairing on the Shalika quotient}\label{sec:co}
For the $V$-character pairing of the minimal representation, we use
$Q$ of \eqref{eq:rev-Q}, the Hermitian convention for $B_\Pi$
and the quotient measure $d\dot h=dh/ds$. The densities are computed
using root differentials and a cocharacter lattice basis on each
torus, including the adjoint torus of $H$.

\begin{proposition}\label{an:reverse}
For all $\Phi,\Psi\in\Pi^\infty$ at every place, including residue characteristic two,
\begin{equation}
 \int_V B_\Pi(\Pi(v)\Phi,\Psi)\psi_G(v)\,dv
   =\int_{S\backslash H}Q\Phi(h)\overline{Q\Psi(h)}\,d\dot h .
 \label{eq:rev-RM}
\end{equation}
Both integrals converge absolutely.
\end{proposition}

We first identify the map $Q$ on twisted coinvariants at finite places.
The quotient measure calculation and the two Fourier inversions apply
at every place.

\subsection{Coinvariants by the center of the Heisenberg radical at finite places}\label{sec:fil}
We use unnormalized
coinvariants, with $Z=X_\theta$, $Y=N_\theta/Z$ and $M_\theta$ the Levi.
Let $\Omega_s\subset Y^*$ be the cone of nonzero pure spinors. We use
$\psi$ to identify linear forms with characters and write
$\delta_Y(m)=|\det(\operatorname{Ad}(m)|_{Y})|_k$.

\begin{proposition}\label{prop:fil}
For every finite extension $k/\mathbb Q_p$, there is an exact sequence
of smooth $M_\theta N_\theta$-modules
\[
 0\longrightarrow C_c^\infty(\Omega_s)
 \longrightarrow \Pi_Z\longrightarrow \Pi_{N_\theta}\longrightarrow0.
\]
On $C_c^\infty(\Omega_s)$, $Y$ acts by multiplication by the characters
corresponding under $\psi$ to the points of $\Omega_s$, and the Levi
acts by inverse pullback times $\delta_Y^{6/32}$.
On the leading-frequency $-1$ chart the evaluation, with the normalization
of \eqref{eq:rev-pol}, is $f_\Phi(X)=\ell_C(\Pi(l_X^{-1})\Phi)$.
\end{proposition}
\begin{proof}
The exact sequence and actions are \cite[Theorem~6.1 and
Lemma~6.2]{MS97}, with $\bar N=N_\theta$ and $(s,d)=(6,32)$
for $E_7$ (the dyadic exclusion concerns $E_8$).
The opposite root pairing identifies their highest weight orbit with
$\Omega_s$, with graph representative $l_X\chi_0$ at leading
coefficient $-1$. To fix the scalar, we normalize the $\chi_0$ quotient
by $\ell_C$ of \eqref{an:arone}. As $\delta_Y=|\theta|_k^{16}$,
Lemma~\ref{an:stab} makes
\[
 F_\Phi(m\chi_0)=\delta_Y(m)^{6/32}\ell_C(\Pi(m^{-1})\Phi)
\]
well defined. A compact open frequency cutoff equal to one near
$m\chi_0$ and zero near the origin annihilates $\Pi_{N_\theta}$, so the
formula holds for all $\Phi$. Since the multiplier at $l_X$ is one,
it specializes to the asserted evaluation $f_\Phi(X)$.
\end{proof}

\paragraph{The remaining twisted coinvariants.}
By \cite[Proposition~11.5]{GSHowe},
$\Pi_{V,\bar\psi_G}\simeq\mathrm{c\!-\!Ind}_S^H\xi$.

We now identify the quotient map and the measure along the short-root orbits.
For $X$ in the space $\mathcal J$ of symplectically self-adjoint
endomorphisms of $W$ (Section~\ref{sec:fwdnew}), put
$p_X(T)=\operatorname{pf}(J_W(TI-X))/\operatorname{pf}(J_W)$.
We use the locus $\mathcal N=\{X\in\mathcal J:p_X(T)=T^3\}$.
By \eqref{eq:pin5}--\eqref{eq:pin6} the $U_G/Z$ character fixes the leading value and forces the three lower coefficients to vanish. By exactness of twisted coinvariants and the compact open frequency
cutoffs, we thus restrict to $C_c^\infty(\mathcal N)$.

By Lemma~\ref{an:stab} we have $X^3=0$ on $\mathcal N$.
The short root fixes $X^2=0$ pointwise by \eqref{an:artwo}, so
its nontrivial character makes the twisted coinvariants of this closed restriction vanish, leaving
compact tests on the regular orbit.

With $\langle\cdot,\cdot\rangle$ denoting the symplectic form on $W$,
we choose $v,w$ with $\langle v,X^2w\rangle=1$ and put
$q=\langle v,Xw\rangle$, $q'=\langle v,w\rangle$.
We then replace $w$ by $w-qXw+(q^2-q')X^2w$.
The descending chains give a basis with three anti-diagonal
$J_2=\left(\begin{smallmatrix}0&1\\-1&0\end{smallmatrix}\right)$
blocks, integrally if $X$ is integral and $X^2$ primitive.
Hence there is one rational orbit even under the symplectic group.

Now $X_0$ has identity blocks $12,23$. The stabilizer of
$X_0+rX_0^2$ as a line preserves the kernel flag and comparison of
$12,23$ forces equal diagonal blocks. For the unipotent factor $u$,
we have $u_{23}=-\operatorname{adj}(u_{12})$, and the action on the
parameter is $r\mapsto r+\tr u_{12}$. Thus the stabilizer is
$S=\Delta\PGL_2\ltimes U$, where $U$ is the radical for the first
two-plane. Put $S^0=\ker(\tr u_{12}:S\to k)$.

The measure after splitting the trace by the first diagonal entry is $dr$.
On $S^0\backslash H$ the final quotient is fiberwise Fourier evaluation
against $\psi(r)\,dr$, precisely \eqref{eq:rev-Q}. Indeed the short
root translates the argument by $t$, whereas $s\in S$ translates
it by $-\tr u_{12}(s)$, giving $\bar\psi(t)$ and $\xi(s)$.
On compact open trivializations this is the ordinary character
quotient, and the same integral converges on each line for arbitrary
$\Phi$ by \eqref{an:arone}.

\paragraph{Spherical support.}\label{par:spherical}
For the normalized spherical vector at a good place, $Q\Phi^\circ$ has support $SK_H$,
with value one at the identity.
For this spherical vector, $f_{\Phi^\circ}(X)=\mathbf1_{\{X\ {\rm integral}\}}$.
For integral $X$ this follows from Lemma~\ref{an:eval} and the
integrality of $l_X$.

Conversely invariance under $N_\theta(\mathcal O)$ forces an integral
dual character, hence in particular an integral degree-two coordinate.
Let $X_h=h^{-1}X_0 h$. If $X_h+rX_h^2$ is integral for some $r$,
then $X_h^2$ is integral by squaring. If $d\ge0$ is the minimum
valuation of its nonzero entries, the allowed $r$ form a coset of
$\varpi^{-d}\mathcal O$. Its Fourier integral is zero unless $d=0$.
In the latter case the integral chain argument above puts $X_h+rX_h^2$
in the $K_H$-orbit of $X_0$, hence $h\in SK_H$.
At $h=1$ the line integral is $\int_{\mathcal O}\psi(r)\,dr=1$.

\subsection{The regular nilpotent orbit in \texorpdfstring{$\mathcal J$}{J} and its measure}\label{sec:nil-orbit}
In the anti-diagonal $J_2$-block basis put $A^*=\operatorname{adj} A$
for $2$ by $2$ matrices. Write $p_X(T)=T^3+d_1(X)T^2+d_2(X)T+d_3(X)$ and
$D(X)=(d_1(X),d_2(X),d_3(X))$. The regular nilpotent orbit is
$\mathcal N^{\rm reg}=\{X\in\mathcal N:X^2\ne0\}$.

\begin{lemma}\label{nil:density}
The map $D$ is submersive on the regular nilpotent orbit in $\mathcal J$, with
\[
                         dX/dD=dh/ds^0
                    \quad\text{on }\mathcal N^{\rm reg} .
\]
\end{lemma}
\begin{proof}
With scalars $f,c,e$, the self-adjoint tangent $Z_0$ and similitude
tangent $L$ modulo scalars are
\[
 Z_0=\begin{pmatrix}A&B&cI\\D_0&eI&B^*\\fI&D_0^*&A^*\end{pmatrix},
 \qquad
 L=\begin{pmatrix}a&b&c'\\d&e'&-b^*\\f'&-d^*&\nu I-a^*\end{pmatrix}.
\]
The latter satisfies $\operatorname{tr}e'=\nu$ and
$\operatorname{tr}c'=\operatorname{tr}f'=0$.
Multiplication by the Gram matrix also identifies $(A,B,c,D_0,e,f)$ with the independent alternating
entries up to signed permutation. From $p_X(T)^2=\det(T-X)$,
\[
 dD_{X_0}(Z_0)=-\tfrac12
 (\operatorname{tr}Z_0,\operatorname{tr}X_0Z_0,
    \operatorname{tr}X_0^2Z_0)
 =-(\operatorname{tr}A+e,\operatorname{tr}D_0,f).
\]
The factors of two cancel integrally. In coordinates $(A,B,c,D_0,e,f)$,
\[
 [L,X_0]=(-d,a-e',\tr b,-f',\tr d,0).
\]
For paired upper weights $t_i$, lower weights $\nu-t_i$ and additive
multiplier $\nu$, the unimodular torus substitution is
\[
 (a_{11},a_{22},e'_{11},e'_{22})=(t_1,\nu-t_3,t_2,\nu-t_2).
\]
To compute the determinant modulo the primitive scalar $(1,1,1,1)$, we use the diagonal of $a-e'$ and the difference for $e'$. The change
in the off-diagonal entries is a shear, and $J_2$ identifies the traceless
blocks with three root entries each. Splitting $\tr b$ by $b_{11}$
leaves $e'$ modulo scalars, traceless $b$ and $c'$ for $S^0$.
Adjoining $e,(D_0)_{11},f$ to the orbit columns gives the diagonal blocks, up to signs:
\[
 \begin{array}{c|cccc|c}
 &d&a-e'&\tr b&f'&\text{transverse}\\ \hline
 &A&B&c&(D_0)_{\tr=0}&(e,\tr D_0,f)\\
 &-I_4&I_4&1&-I_3&I_3
 \end{array}
\]
The term $\tr d$ is off the diagonal, so the absolute determinant is one.
This identifies $dX/dD$ with $dh/ds^0$ at $X_0$. The equality holds on
the orbit since $H$ preserves $D$ and volume on $\mathcal J$, and $S^0$
is unimodular.
\end{proof}

\subsection{Disintegration along the short-root orbits}\label{an:revsec}
To extend \eqref{eq:rev-RM} we use \eqref{an:lone}, hence
Lemma~\ref{lem:joint} and \cite[Theorem~8]{LS06}, at every place.
For the disintegration we use $D$ in the signed root coordinates of
Lemma~\ref{nil:density}.

\subsubsection{Flag coordinates and Fourier transform along the short-root orbits}
For an isotropic two-plane $F$, Iwasawa decomposition allows us to
choose $k_F\in K_H$ carrying $\operatorname{span}_k(\mathbf e_1,\mathbf f_3)$
to $F$. We normalize the $K_H$-invariant measure $dF$ by the opposite
radical density at this standard plane.

For $A\in\mathrm{GL}_2(k)$, $d=\det A$ and $c\in k$, let $dA$ be
the additive measure in the four entries, and put
\[
 X(F,A,c)=k_F
 \begin{pmatrix}0&A&cI_2\\0&0&A^*\\0&0&0\end{pmatrix}k_F^{-1}.
\]
\begin{lemma}[Disintegration and the reverse evaluation]\label{an:qd}
\begin{enumerate}
\item On the regular orbit and the quotient by its short-root orbits,
respectively, the densities are
\begin{equation}
 dX/dD=|d|_k^2\,dF\,dA\,dc,\qquad
 d\dot h=|d|_k^3\,dF\,dA.                                   \label{eq:rev-QD}
\end{equation}
\item For $h^{-1}=k_F\operatorname{diag}(A,I_2,(A^*)^{-1})$, one has
\begin{equation}
 Q\Phi(h)=|d|_k^{-1}
 \mathcal F_c\left(f_\Phi(X(F,A,c))\right)(-1/d),
 \label{eq:rev-QF}
\end{equation}
where $\mathcal F_c(g)(u)=\int_k g(c)\psi(-uc)\,dc$ is the
Fourier transform in $c$.
\item The map $Q$ is continuous to $L^2(S\backslash H,\xi)$ and pairs
absolutely and continuously with smooth functions of opposite character
and polynomial growth. For a family with the same polynomial bound,
the continuity estimate is uniform. Its image contains every smooth
section compactly supported modulo $S$.
\end{enumerate}
\end{lemma}

\begin{proof}
The two chains force $F=\ker X=\operatorname{im}X^2$ and
$F^\perp=\ker X^2$. By self-adjointness, $X$ has the displayed block form, and the only
nonzero block of $X^2$ is $dI_2$ in position $13$.

At the standard plane the unipotent with blocks $B,-B^*$ in
positions $12,23$ has base determinant one and sends
$c\mapsto c+\tr(BA^*)$. This ranges over $k$, so the ratio to
$dF\,dA\,dc$ is independent of $c$. For a Levi representative with
blocks $g,h_2,(\det h_2)(g^*)^{-1}$ and multiplier $\det h_2$, put
$r=\det g/\det h_2$. Using the two graded pieces in symmetric coordinates,
we obtain the following actions and determinants on the fiber and radical:
\[
 \begin{array}{c|c|c}
 &\text{action}&\text{determinant}\\ \hline
 \text{fiber}&(A,c)\mapsto(gAh_2^{-1},rc)&r^2r=r^3\\
 \text{radical}& B\mapsto gBh_2^{-1},\quad
 \operatorname{Sym}^2(g)/\det h_2&r^2r^3=r^5
 \end{array}
\]
By duality the base determinant is $r^{-5}$. By triangularity and
invariance, the density ratio satisfies
\[
 \rho(gAh_2^{-1})=|r|_k^2\rho(A).
\]
The constant $\rho(I_2)=1$ follows from Lemma~\ref{nil:density}.
The contributions to the differential in these coordinates are
\[
 \begin{array}{ccc}
 \text{opposite radical}&a-e'&\tr b\\ \hline
 dF&\delta A&\delta c
 \end{array}
\]
Changing the lift adds only fiber terms to base tangents and has
$|r|_k=1$ on overlaps.
For the stated representative, $h^{-1}X_0h=X(F,A,0)$, so
$c=rd$ for the line parameter $r$ of \eqref{eq:rev-Q}.
The density and the Fourier integral then transform as
\[
 \begin{aligned}
 |d|_k^2\,dF\,dA\,dc&=|d|_k^3\,dF\,dA\,dr,\\
 \psi(r)\,dr&=|d|_k^{-1}\psi(c/d)\,dc.
 \end{aligned}
\]

By \eqref{an:arone} the restriction in $(A,c)$, even at singular $A$,
is Schwartz uniformly in compact frames, also after differentiation.
The linear embeddings have uniformly bounded inverses on their images.
Thus \eqref{eq:rev-QF} bounds $A,1/d$ on the support at fixed finite
level. At infinity put $T=1+\|A\|+|d|_k^{-1}$. For every $N$ we have
$|Q\Phi(h)|\le p_N(\Phi)T^{-N}$.
Schwartz decay absorbs the prefactor also over $\mathbb C$.
The heights of $h,h^{-1}$ and the weight $|d|_k^3$ are polynomially
bounded in $T$, so the stated estimates follow by integration in
$4[k:\mathbb R]$ real coordinates. Right derivatives amount to
differentiating $\Phi$ by Lemma~\ref{an:stab}.

By that lemma $H$ acts by right translation. Left translation of the argument
by $s\in S$ replaces $r$ in the
amplitude by $r-\operatorname{tr}(u_{12}(s))$, so contributes $\xi(s)$.
Action on the vector by $x_\alpha(t)$ replaces $r$ by $r+t$
by \eqref{an:artwo}. On $U_G$, the character determined by the four radical frequencies
on the nilpotent fiber is $\bar\psi_G$. Thus $Q$ has that character on all
of $V$.

To lift a compact section, we use a partition in local trivializations
and multiply by a compact test of $\psi(r)\,dr$-integral one.
Extending the resulting compact test on $\mathcal N^{\rm reg}$ by
transverse bumps in submersion charts of $D$ away from $X^2=0$ and using
the continuous section of \eqref{an:arone} yields a smooth preimage
under $Q$.
\end{proof}

\subsection{Equivariant distributions on the singular set}
The density computation applies where $X^2\ne0$. To use it for
arbitrary smooth vectors we must exclude distributions supported
on the complement, including normal derivatives at infinity.

\begin{lemma}\label{an:flat}
A continuous functional $L$ on smooth vectors with
$L(\Pi(v)\Phi)=\bar\psi_G(v)L(\Phi)$ is determined by its values on
vectors with $f_\Phi$ compactly supported in $\mathcal J$ off
$E=\{X\in\mathcal N:X^2=0\}$. On these vectors it only uses the
restriction of $f_\Phi$ to $\mathcal N^{\rm reg}$.
\end{lemma}

\begin{proof}
By Lemma~\ref{an:eval}, $L=\widetilde L\circ f$ continuously on
$\mathcal S(\mathcal J)$. We choose $\eta\in\mathcal S(k)$ whose Fourier transform $\widehat\eta(u)=\int_k\eta(t)\psi(-ut)\,dt$ is a compactly supported smooth function equal to one at $1$ and zero near $0$. Thus $\int_k\eta(t)\bar\psi(t)\,dt=1$. At infinity,
$\int_k t^\gamma\eta(t)\,dt=0$ for every monomial $t^\gamma$ in the
real coordinates of $t$ (including the constant monomial);
at finite places only $\int_k\eta(t)\,dt=0$ is needed.
By Lemma~\ref{an:chart} the smooth-vector integral
\[
 \Phi_\eta=\int_k \eta(t)\Pi(x_\alpha(t))\Phi\,dt
 \qquad\text{satisfies}\qquad L(\Phi_\eta)=L(\Phi).
\]
At finite places, $f_{\Phi_\eta}|_E=0$ by \eqref{an:artwo};
local constancy and compact support suffice.

At infinity let $\chi_{\lambda,0}$ denote the character with frequency
$\lambda$ on $X_\beta$ and zero on the other root subgroups.
We use the full chart on the cone of pure spinors
$(\lambda,Y)\mapsto l_Y\chi_{\lambda,0}$ with evaluation
$P_\Phi(\lambda,-\lambda Y,0)$. By Lemma~\ref{an:stab} the short shear
fixes $(-1,X)$ for $X\in E$, including its scale. We trivialize the eigenline by
\[
 m\chi_0\longmapsto |\theta(m)|_k^3\ell_C(\Pi(m^{-1})\Phi).
\]
The same lemma makes this well defined and the shear acts by inverse
pullback. The change of trivialization is smooth and nonvanishing
by uniqueness and local lifts $l_Y,\theta^\vee(u)$.

The shear is polynomial in $t$ on the half-spin space; chart
inversion divides only by the leading coordinate, nonzero and
constant at the fixed point. All finite jets there are polynomial
in the real coordinates of $t$, also after the fixed change of
trivialization. Differentiation under the average is justified by
Lemma~\ref{an:chart}; the vanishing moments of $\eta$ give
$\partial^\gamma f_{\Phi_\eta}|_E=0$ for every multi-index $\gamma$ in
the real coordinates on $\mathcal J$. After cutting off at infinity
and then near $E$, we have convergence
in the Schwartz topology by the Taylor and cutoff estimates of
Lemma~\ref{frame:tests}, now to arbitrary order. We may therefore
apply \eqref{an:arone}.

Off $E$ the remaining multipliers $\psi(z\cdot D(X))$ force support
on $D=0$. There $D$ is submersive, so the restriction kernel is
annihilated by differentiated equivariance and Taylor division in its
real coordinates at infinity, and by local constancy and a compact
partition off the fiber at finite places. Thus $L$ depends only on the
restriction to $\mathcal N^{\rm reg}$ on these tests.
\end{proof}

\subsection{Two Fourier inversions on the regular orbit}\label{sec:two-inversions}

\begin{proof}[Proof of Proposition~\ref{an:reverse}]
Continuity of the right side follows from Lemma~\ref{an:qd} and that of
the left side from \eqref{an:lone}. With the Hermitian pairing linear in
the first argument, for fixed $\Phi$ the complex conjugate of the difference is a
continuous $\bar\psi_G$-functional in $\Psi$, by left invariance
of $dv$ and the character of $Q$ verified in the proof of Lemma~\ref{an:qd}. Lemma~\ref{an:flat} permits
us to assume $f_\Psi$ compactly supported off $E$.

Writing $v=x_\beta(u)x_\theta(b)n'(z)x_\alpha(t)$ with $n'(z)$ the
product of the remaining three positive root subgroups of $V$ in height order
($z\in k^3$, Appendix~\ref{sec:pin}), the product root measures give
$dv=du\,db\,dz\,dt$. The character involves only the simple-root
coordinates, so $\psi_G(v)=\psi(u+t)$.
Let $\Phi_{z,t}=\Pi(n'(z)x_\alpha(t))\Phi$.
In $(u,b)$ the coefficient is the Fourier transform with kernel $\psi(u\lambda+bs)$ of
the finite joint spectral measure of the two commuting root subgroups.
Near $(-1,0)$ its density in $d\lambda\,ds$ is
\[
 m(\lambda)\int_{\mathcal J}P_{\Phi_{z,t}}(\lambda,X,s)
                       \overline{P_\Psi(\lambda,X,s)}\,dX ,
\]
continuous by Lemma~\ref{an:chart}. By \eqref{an:lone} the
transform is integrable for almost every $(z,t)$. Fourier inversion
against $\psi(u)$ evaluates this density at $(-1,0)$, giving
\[
 G(z,t)=\int_{\mathcal J}\psi(z\cdot D(X))
       f_{\Pi(x_\alpha(t))\Phi}(X)\overline{f_\Psi(X)}\,dX ,
\]
since $m(-1)=1$ and the three signed coefficients are the remaining
radical frequencies. From the almost-everywhere identity,
\[
 \|G\|_{L^1(dz\,dt)}
 \le\int_V|B_\Pi(\Pi(v)\Phi,\Psi)|\,dv<\infty
\]
by \eqref{an:lone}. For almost every $t$ we may therefore apply Fourier
inversion in $z$ at zero. The pushforward under $D$ has continuous
density there since the
compact support of $f_\Psi$ meets the fiber only in submersion
charts. By \eqref{an:artwo} the result is
\[
 \int_k\psi(t)\int_{\mathcal N^{\rm reg}}
     f_\Phi(X+tX^2)\overline{f_\Psi(X)}\,\frac{dX}{dD}\,dt .
\]
On the compact fiber portion $\inf\|X^2\|>0$ and $\sup\|X\|<\infty$.
The first amplitude therefore has uniform rapid decay in $t$ (compact
support at finite places), giving absolute convergence. We disintegrate
$dh/ds^0$ along $S^0\backslash H\to S\backslash H$ with measure $dr$
from Lemma~\ref{an:qd}. Since $X^3=0$,
\[
 \begin{aligned}
 (X+rX^2)+t(X+rX^2)^2&=X+(r+t)X^2,\\
 (r,t)&\mapsto(r,r+t),\qquad |\det|=1,\\
 \psi(t)&=\psi(r+t)\overline{\psi(r)} .
 \end{aligned}
\]
Performing the two line integrals, we obtain \eqref{eq:rev-RM}.
\end{proof}

\section{Local transfer and adjunction}\label{sec:adjproof}
We first establish positivity of $Z_1$ in the tempered case.
Using \eqref{eq:bridge-b2} and \eqref{eq:rev-RM}, we compute the
dual Whittaker evaluation of the linear functional on $\pi$
defined by $Z_1$. Once $Z_1$ has descended to the images of
$A$ and $A^\vee$, \eqref{eq:fwdnewI} fixes the normalization.

\subsection{Positivity for tempered representations}
\begin{lemma}\label{adj:positive}
For tempered $\pi$ the Hermitian form $Z_1$ on tensors is positive
semidefinite before passage to the generic quotient.
\end{lemma}
\begin{proof}
Let $F_{ij}(g)=\langle\Pi(g)\Phi_j,\Phi_i\rangle$. On compactly
supported vectors of $L^2(G)^n$ the matrix convolution satisfies
\[
 \sum_{i,j}\int_{G^2} F_{ij}(xy^{-1})\eta_j(y)\overline{\eta_i(x)}\,dy\,dx
 =\left\|\sum_j\int_G\eta_j(y)\Pi(y^{-1})\Phi_j\,dy\right\|^2 .
\]
For each entry the absolute Cartan tail has a bi-$K$ majorant $B$
from \eqref{local:C}. Write $\Xi_J$ for the Harish-Chandra
$\Xi$-function of a group $J$. The weighted Schur test with weight $\Xi_G$
and the spherical product formula on both sides bound the convolution
operator $T_{ij}$ for the tail of each entry by
$\|T_{ij}\|_{\rm op}\le\int_G B(g)\Xi_G(g)\,dg$.
Hence finite Cartan truncations converge
in reduced operator norm. The positive limit acts positively on tempered $\pi$, and its absolutely
convergent smooth pairings are those of $Z_1$.
\end{proof}

\subsection{The spin functional on the image of the dual lift}\label{sec:spin-image}
At finite places we use $Y=\operatorname{im}A$, $Y'=\operatorname{im}A^\vee$
as function spaces, with $\sigma^\vee(h)$ denoting right translation on
$Y'$ until descent. For $V^\vee\in Y'$, with corresponding Whittaker
function $W'$ in the paired coordinates of Section~\ref{rev-zeta}, let
\[
 j(V^\vee)=\int_{k^\times\times k^2}
 W'(d(y)\bar n(B(x,z)))\,dx\,dz\,\frac{dy}{|y|^3}.
\]
For $V^\vee=A^\vee(\Psi,f^\vee)$,
Appendix~\ref{app:mixed} permits interchanging these integrations with
$V\backslash G$. By the dual of \eqref{eq:bridge-b2},
\begin{equation}
 j(\sigma^\vee(h)V^\vee)
 =\bar b_v\int_{V\backslash G}Q^\vee(\Pi^\vee(x)\Psi)(h)W_{f^\vee}^\vee(x)\,d\dot x . \label{local:J1}
\end{equation}
The left character is $\bar\xi$, trivial on diagonal $\PGL_2$.
Hence the remaining integration with respect to $du$ in \eqref{eq:spin-z} yields
$Z^{\rm coord}(1,W',f_1)=m(f)j(V^\vee)$, where $j$ agrees with
$J_{\rm coord}$ on $\operatorname{im}A^\vee$.
The inner absolute integral is uniformly bounded on compact translates
and the outer quotient has compact picture. This proves factorization
for all smooth sections, including those with $m(f)=0$.

At infinity algebraic tensors with $K_H$-finite minimal factor
map to a $(\mathfrak h,K_H)$-submodule, nonzero by compact projection
and density. By irreducibility,
$(\sigma^\vee)_{K_H\text{-finite}}\subseteq\operatorname{im}A^\vee$.
Continuity (Appendix~\ref{app:mixed}) extends the equivariance in
\eqref{local:J1} to all smooth target vectors.

\subsection{The reverse pairing and the transpose integral}\label{sec:transpose-int}
To express the transpose integral on the Shalika quotient, write
$g^{-1}=vx$ and invert $v$. By \eqref{local:M} and the bilinear form of
\eqref{eq:rev-RM},
\[
 \begin{aligned}
 E(\Phi;\Psi,f^\vee)
 &:=\int_G F_{\Phi,\Psi}(g)W_{f^\vee}^\vee(g^{-1})\,dg\\
 &=\int_{V\backslash G} W_{f^\vee}^\vee(x)\int_V
 B_\Pi(\Pi(v)\Phi,\Pi^\vee(x)\Psi)\psi_G(v)\,dv\,d\dot x\\
 &=\int_{V\backslash G} W_{f^\vee}^\vee(x)\int_{S\backslash H}
 Q\Phi(h)Q^\vee(\Pi^\vee(x)\Psi)(h)\,d\dot h\,d\dot x .
 \end{aligned}
\]
By \eqref{eq:bridge-b2} and the triangle inequality, the absolute
$x$-integral of $Q^\vee(\Pi^\vee(x)\Psi)(h)W_{f^\vee}^\vee(x)$ is at most
$|b_v|^{-1}$ times the absolute mixed integral of Appendix~\ref{app:mixed}.
At infinity its fixed polynomial growth in the height of the representative
$h$ is absorbed by \eqref{eq:rev-QF} with \eqref{eq:rev-QD}.
At finite places $Q\Phi$ has compact quotient support.
By Fubini and \eqref{local:J1},
\begin{equation}
 E(\Phi;\Psi,f^\vee)=\bar b_v^{-1}
 \int_{S\backslash H} Q\Phi(h)j(\sigma^\vee(h)V^\vee)\,d\dot h . \label{local:J2}
\end{equation}

\subsection{Smoothness and the kernels of the two maps}\label{sec:convolution}
\begin{lemma}[Smoothness and vanishing on the kernels]\label{adj:kernel}
For fixed dual data $\Psi,f^\vee$ and $\Phi\in\Pi^\infty$, the functional
$P_\Phi(f)=Z(\Phi,f;\Psi,f^\vee)$ belongs to the smooth dual of $\pi$.
On finite sums of tensors, $Z_1$ vanishes on the kernel of either map:
\[
 Z_1(\ker A,\,\cdot\,)=0,\qquad Z_1(\,\cdot\,,\ker A^\vee)=0.
\]
\end{lemma}
\begin{proof}
By equivariance, $P_{\Pi(x)\Phi}=\pi^\vee(x)P_\Phi$. By compact
averaging or \cite[Theorem~3.3]{DM} for the smooth restricted
$G$-action, it suffices to take $\Phi=\Pi(a)\Phi_0$ with
$a\in C_c^\infty(G)$. Then $P_\Phi=\pi^\vee(a)P_{\Phi_0}$ is smooth; at infinity we use the
bound $\|d\pi(D)\pi(a^\vee)f\|\le\|D_{\rm left}a^\vee\|_1\|f\|$
obtained by differentiating the convolution kernel.
Let $\lambda_{\pi^\vee}$ be the Whittaker functional
$\lambda_{\pi^\vee}(w^\vee)=W_{w^\vee}^\vee(1)$.
The same argument defines $f_a\in\pi^\infty$ by
\[
 B_\pi(f_a,w^\vee)=\lambda_{\pi^\vee}(\pi^\vee(a)w^\vee).
\]
By duality $\lambda_{\pi^\vee}(P_\Phi)=P_{\Phi_0}(f_a)$.
At infinity this follows from $a*b_i\to a$ in a fixed compactly
supported smooth test space, where $b_i$ is an approximate identity.
At finite places it follows by admissibility at a common level. Hence
\begin{equation}
 \begin{aligned}
 \lambda_{\pi^\vee}(P_\Phi)
 &=Z(\Phi_0,f_a;\Psi,f^\vee)\\
 &=\int_G F_{\Phi_0,\Psi}(u)\int_G a(x)W_{f^\vee}^\vee(xu^{-1})\,dx\,du
 =E(\Phi;\Psi,f^\vee).
 \end{aligned} \label{local:J3}
\end{equation}
The last step uses $u=gx$ and \eqref{local:M} uniformly over $x\in\operatorname{supp}a$.
For a finite sum of dual tensors $u^\vee$, applying
\eqref{local:J2}--\eqref{local:J3} to $G$-translates, we have
\[
 A^\vee u^\vee=0\ \Longrightarrow\
 \lambda_{\pi^\vee}(\pi^\vee(x)P_\Phi)=0\quad(x\in G)
 \ \Longrightarrow\ P_\Phi=0 .
\]
Vanishing on $\ker A$ follows by conjugation.
\end{proof}

\subsection{Descent and normalization of the pairing}\label{sec:descent}
At finite places,
by inversion on $G$, unitarity and Lemma~\ref{adj:kernel},
\[
 [Au,Au']=Z_1(u,\overline{u'})
\]
defines an invariant Hermitian form on $Y=\operatorname{im}A$. Its radical is zero by \eqref{eq:fwdnewI}, since evaluating all
right translates of a Whittaker function determines the function.

By \cite[Corollary~11.2(i) and Theorem~15.1(ii)]{GSHowe}
the big lift of $\pi^\vee$ has finite length and exactly one generic
constituent, counted with multiplicity. Thus $Y$ is admissible and
the form identifies $Y$ with $\overline Y^{\,\vee}$. Every simple
submodule is generic by evaluation and translation, hence so is every
simple quotient by conjugate duality. If there were a proper simple submodule, it and a simple quotient
modulo it would both be generic, contrary to uniqueness.
Thus $Y$ is simple and by the same theorem is the unique irreducible
quotient of $(\Pi\otimes\pi)_G$.
For tempered $\pi$ we use Lemma~\ref{adj:positive}, and otherwise the
unitarizability hypothesis. By Schur's lemma the form is a scalar multiple of the normalized
invariant pairing.

At infinity, by Section~\ref{sec:spin-image} the descended invariant form restricts
to the full Harish-Chandra modules of $\sigma,\sigma^\vee$.
By admissibility and Schur's lemma, this restriction is a scalar
multiple of $B_\sigma$.
By convergence of $K_H$-finite Fourier sums in $\Pi^\infty$
and continuity of $A,Z$, the equality extends to smooth vectors.
In both cases \eqref{eq:fwdnewI} identifies the scalar as one:

\begin{equation}
 Z(\Phi,f;\Psi,f^\vee)=B_\sigma(A(\Phi,f),A^\vee(\Psi,f^\vee)).
 \label{local:F1}
\end{equation}

\subsection{The transpose on all smooth vectors}

For arbitrary smooth $V^\vee$, it follows from \eqref{local:F1}
and the smoothing argument of Lemma~\ref{adj:kernel} that
\[
 T_{\Phi,V^\vee}:=
 \bigl[f\longmapsto B_\sigma(A(\Phi,f),V^\vee)\bigr]\in(\pi^\vee)^\infty .
\]
Testing on each $f$ determines the limit. Separate continuity follows by the closed graph theorem, hence joint continuity on Fr\'echet spaces.

By \eqref{local:J2}--\eqref{local:J3}, for $V^\vee$ in the image of
$A^\vee$ we have
\[
 \lambda_{\pi^\vee}(\pi^\vee(x)T_{\Phi,V^\vee})
    =\bar b_v^{-1}\mathcal D(\Phi,jV^\vee)(x)
    \qquad(x\in G).
\]
At infinity both sides
extend to all smooth $V^\vee$ by compact-type density, the continuity of
$j$, \eqref{eq:rev-QD}, \eqref{eq:rev-QF} and moderate growth. At finite
places they already agree everywhere. This proves
\eqref{eq:adjunction-j} with the stated bilinear convention.
In Hermitian notation, writing
$\mathcal D(\Phi,J_{\rm coord}V^\vee)=\overline{D_0}$, the right side is
$\langle f,b_v^{-1}D_0\rangle$. This completes the proofs of
Theorems~\ref{thm:fwdnew} and~\ref{fulljoin}.\hfill$\square$

\section{Finite-place theta lifts and Langlands exponents}\label{exponents}

\subsection{Langlands parameters and exponents}
Let $k$ be a finite completion of $F$, with residue cardinality $q$.
We write $\phi_\rho$ for the local Langlands parameter of $\rho$
on $W_k\times\SL_2(\mathbb C)$, where $W_k$ is the Weil group of $k$.

Let $\pi$ be a generic non-tempered representation of $G(k)$,
$\sigma$ an irreducible quotient of $\Theta_7(\pi^\vee)$ on $H(k)$,
and $\sigma^\flat$ an irreducible constituent of $\sigma|_{\Sp_6(k)}$.
By \cite[Theorem~2.1(i), Main Theorem~(iii)--(iv)
and Proposition~3.1]{GSLLC},
\[
 \phi_{\sigma^\flat}=\mathrm{Std}_7\circ\phi_{\pi^\vee}
 \qquad\text{in }\mathrm{SO}_7(\mathbb C)
\]
up to conjugacy. By compatibility with normalized parabolic induction
(\cite{GSLLC,Arthur}), real Langlands exponents are read on
$W_k\times\{1\}$, not on the Deligne $\SL_2$.
The seven dual weights are
$0,\ \pm\beta^\vee,\ \pm(\alpha^\vee+\beta^\vee),\
\pm(\alpha^\vee+2\beta^\vee)$, with values unchanged by duality.
For the real Langlands exponents $b_1\geq b_2\geq b_3\geq0$ of
$\sigma^\flat$, with block multiplicities and zero padding, the comparison
\[
 \{0,\pm u,\pm(u+v),\pm(2u+v)\}
 =\{0,\pm b_1,\pm b_2,\pm b_3\}
\]
and $u,v\geq0$ imply
\[
 (b_1,b_2,b_3)=(2u+v,u+v,u).
\]

\subsection{The two global branches}
\begin{proof}[Proof of Proposition~\ref{actualfinite}]
In the upper branch we fix all other factors of a nonzero pairing as in
Section~\ref{center-matching}. The local component of $\Sigma$
is a generic unitary quotient of the big lift, and
the local restriction of Section~\ref{restriction} supplies its
generic constituent on $\Sp_6(F_v)$.
For the real exponents $b_i$ of this constituent, by
\cite[Theorem~10.1 and Corollary~10.1]{CKPSS}, applied to the
globally generic cuspidal representation of $\Sp_6(\mathbb A)$, the exponents of its
local standard modules satisfy, at every finite place,
\[
 0\leq b_i\leq\tfrac12-\tfrac1{7^2+1}=\tfrac{12}{25},
 \qquad
 \tfrac12\left|\sum_{i=1}^3\pm b_i\right|\leq\tfrac{18}{25}.
\]
The second estimate is used in Section~\ref{sec:globalbg}.
If $\pi$ is tempered, $d=e=0$. Otherwise the weight comparison above yields
\[
 d=b_1=2u+v\leq\tfrac{12}{25},\qquad
 e=3u+2v\leq2d\leq\tfrac{24}{25}.
\]

In the lower branch we fix the data away from $v$ in a nonzero
projection of the Siegel constant term onto $\tau$. By \eqref{tower-ct}
and the normalized $D$-Jacquet module of $\Pi$, the representations
$\pi_v^\vee$ and $\tau_v$ occur together in the $E_6$ theta correspondence,
since the trivial summand pairs to zero with the cuspidal source.
To pass to $\PGL_3\rtimes\mathbb Z/2\mathbb Z$, we induce $\tau_v$
and use Frobenius reciprocity. By
\cite[Section~3.2 and Lemma~2.4(i)]{GSLLC}, with $\iota':\SL_3(\mathbb C)
\hookrightarrow G_2(\mathbb C)$, we have, up to taking duals,
\[
  \phi_{\pi_v^\vee}=\iota'\circ\phi_{\tau_v}.
\]
Composing with the standard representation, we obtain
$\mathrm{Std}_7\circ\phi_{\pi_v^\vee}
 \simeq\mathbf 1\oplus\phi_{\tau_v}\oplus\phi_{\tau_v}^\vee$.
If $\tau_v$ is tempered, $\pi_v$ is tempered by
\cite[Main Theorem~(ii)]{GSLLC}, and $d=e=0$.
Otherwise, the unitary classification \cite[Section~7]{Tadic},
together with genericity and the trivial central character, gives
\[
 \tau_v=\chi|\cdot|^s\times\chi^{-2}\times\chi|\cdot|^{-s},
 \qquad \chi\text{ unitary},\quad 0<s<\tfrac12.
\]
Here $\chi$ is a character of $F_v^\times$ and $\times$ denotes normalized
parabolic induction on $\GL_3(F_v)$, viewing $\tau_v$ on this group.
Comparing the seven real weights as above, we obtain
$(2u+v,u+v,u)=(s,s,0)$. In particular $d=s<\tfrac12$ and $e=2s<1$.

Let $\mathcal I_v$ be the normalized Siegel induction of $\tau_v$ at zero.
It is unitary, admissible and of finite length, hence semisimple;
by Whittaker heredity it has a unique generic irreducible summand
$\sigma_v$. By \eqref{eq:tag-T2} and Theorem~\ref{thm:eisen}, for
suitable data the projection of $C_\tau$ to this summand in the
$v$-factor is nonzero. Contracting in the other factors as at the start of the proof of
Lemma~\ref{pointD}, we obtain a nonzero $H_v$-map
\[
 \Theta_7(\pi_v^\vee)=(\Pi_v\otimes\pi_v)_{G_v}
     \longrightarrow\sigma_v.
\]
By \cite[Theorem~2.1(i)]{GSLLC}, $\sigma_v$ is the small theta
lift. In particular it is unitarizable, as required.

\end{proof}

\appendix
\section{Root coordinates and integral structures}\label{sec:pin}
We fix the root coordinates and integral structures used in
Sections~\ref{sec:albertR3} and~\ref{ex:coordinates}.

\subsection{Root subgroups in Albert coordinates}
In the Albert coordinates of Section~\ref{sec:albertR3}, let
$D(B)$ denote the radical element with coordinate $B$; thus
$n(C)=D(C)$ for scalar entries.

Write $E_{ij}$ on octonions for the derivation acting by the matrix
units $E_{ij},-E_{ji}$ on $S,T$, respectively, and zero on $e,f$.
For a coordinate vector $u$, the short-root derivations are
\[
\begin{array}{c|cccc}
 &e&f&S(a)&T(b)\\ \hline
 D_u&S(u)&-S(u)&-T(u\times a)&(u\cdot b)(f-e)\\
 D'_u&T(u)&-T(u)&(u\cdot a)(f-e)&-S(u\times b).
\end{array}
\]
With coordinate indices as subscripts, the ordered factors of $V$
are the exponentials of the $Y_i$ listed below:
\[
\begin{array}{c|rrrrrr}
 i&1&2&3&4&5&6\\ \hline
 \text{root}&\alpha&\beta&\alpha+\beta&2\alpha+\beta&3\alpha+\beta&\theta\\
 Y_i&D'_3&E_{32}&-D'_2&D_1&E_{13}&E_{12}\\
 \theta^\vee\text{-degree}&0&1&1&1&1&2\\
 \text{parameter}&t&u&q&i_4&i_5&i_6
\end{array}
\]
The cross-product identity $a\times(b\times c)=b(a\cdot c)-c(a\cdot b)$
verifies the derivation rule. The nonzero brackets for $i<j$ are
\[
 \begin{array}{c|rrrrr}
 (i,j)&12&13&14&25&34\\ \hline
 [Y_i,Y_j]&-Y_3&-2Y_4&3Y_5&-Y_6&-3Y_6.
 \end{array}
\]
These follow from the standard and dual long-root actions and
$[D'_3,D'_2]=2D_1$, $[D_i,D'_j]=-3E_{ij}$ ($i\ne j$).
The short-root exponentials truncate at degree two, with coefficient
$-2$ in the only possible nonzero column of the square.
This uses the coordinates $(\lambda,\mu,\eta)=(t,-u,q-tu)$
of Section~\ref{sec:albertR3}.

In the three graded components of Section~\ref{sec:albertR3}, we
use off-diagonal bases $(S_1,T_2)$, $(e,f,S_3,T_3)$ and
$(T_1,S_2)$ in decreasing weight order. Let $\mathcal Q$ be the span of
$e,f,S_3,T_3$ and set $U_G=\prod_{i=2}^6\exp(FY_i)$. In these coordinates the subgroup
and its character are
\begin{equation}
 D_*=(D^+D^0)\rtimes (V\times U_3),\qquad
 \chi_*(D(B)vh)=
 \psi\big(B_{33}-[S_3]B_{23}-t-u+h_{12}-h_{23}\big),
 \label{eq:pin1}
\end{equation}
Here $[S_3]$ extracts the $S_3$ coefficient and the $D^0$ character
of $A_0$ is $\psi(p(B))$, with $p(B)=B_{33}-[S_3]B_{23}$:
$\operatorname{Tr}(T_3\overline{S_3})=-1$ and the other two
off-diagonal entries have positive weight.

The commuting actions of $V$ and $U_3$ intersect trivially, as seen
on scalar matrices. The character property in
Section~\ref{sec:albertR3} follows from positive degrees raising
weight, $Y_1$ creating no $S_3$ component, and $h$ changing
$B_{23}$ by $h_{23}B_{33}$ while fixing $B_{33}$.

The diagonal coordinates precede the entries $12,13,23$; for $h$ we use
the order $12,23,13$. The dimensions of the graded components of $D$
are $6,15,6$. The intersections of $D_*$ with $D$, the Albert Levi, $G$ and $H$
are $D^+D^0$, $V\times U_3$, $V$ and $N_3\rtimes U_3$, respectively.
In the $\theta^\vee$ grading the intersection with $N_\theta$ is
$D_*\cap N_\theta=D^+U_G$. Its quotient by $X_\theta$
and the quotient of $D_*$ by this intersection are respectively
\[
 (D^+U_G)/X_\theta=D^+\oplus(U_G/X_\theta),\qquad
 D_* /(D^+U_G)=D^0\rtimes(X_\alpha\times U_3).
\]
Indeed $[D^0,U_G]\subset D^+$ and $[D^+,U_G]=1$, and $X_\theta$
centralizes the nonnegative part. The positive part is normal both in
$D_*$ and in $N_\theta$ (it contains the latter's center).
Here $\dim(D^+U_G)=11$, $\dim((D^+U_G)/X_\theta)=10$,
$\dim(D_* /(D^+U_G))=19$ and $\dim D_*=30$.

The quotient measures are induced by the product differentials:
reordering the factors of $V$ gives a unitriangular coordinate change by
root height, and the other actions are unipotent or translations.

\subsection{Coordinates in the orthogonal Levi}
To identify the root spaces of the long-root $\mathrm{SL}_3$, we extend
its diagonal torus and the Albert grading to a split maximal torus.
The Lie algebra of the group of similitudes of the cubic norm has dimension $79$.
Besides three row dilations it has $48$ elementary directions
\begin{equation}
 B\longmapsto (1+qE_{ij}) B(1+\bar qE_{ji}), \qquad
                      i\ne j,\quad q\in\OO .
 \label{eq:pin2}
\end{equation}
The quadratic term in the $(i,i)$ entry is $N(q)B_{jj}$; pivoting
and the Schur complement identity show that the determinant is
invariant. The rank-one tangent equations show that the three
idempotents detect precisely these $48+3$ tangent directions.
Their stabilizer has dimension $28$ and preserves the octonion
spaces (pairwise intersections of the radicals of the three polar
quadrics) with the remaining quadric $-N$.

Restriction of the stabilizer Lie algebra to the $(1,2)$ octonion
coordinate identifies it with $\mathfrak{so}(\OO,N)$. For injectivity,
zero action on this coordinate forces
$(Az)y+z(By)=0$ for the other actions, by polarizing the trace
cross term. Setting either argument equal to $1$, we have $Az=za$,
$By=-ay$ with $a$ in the middle nucleus. This nucleus is scalar:
the associators with outer arguments $(e,S_i),(f,T_i)$ force the
$S,T$ components to vanish by the cross products, and $(S_1,S_2)$
equates the two idempotent coefficients. By skewness, $a=0$.
Consequently the degree-two space of the cocharacter $(1,-1,0)$
on $\mathfrak e_7$ has dimension one.

This degree-two space comes from
$\bigwedge^2\OO$ with its two weight-one lines in $\OO$.
All six spaces of translations, $D$ and the opposite radical have degrees
at most one. Thus $E_{12}$ spans a root line of $E_7$, and its
opposite bracket identifies the cocharacter with the coroot.
The assertion for $E_{32}$ follows by permuting the three indices.

We use the usual $E_7$ roots perpendicular and transverse to $\theta$.
They are the $D_6$ roots $\pm f_i\pm f_j$, the pair $\pm\theta$,
and the roots $(\pm\theta+\sum\epsilon_i f_i)/2$ of one spin parity,
with $\|\theta\|^2=2$ and orthonormal $f_i\perp\theta$.
The Albert grading $d$ perpendicular to $\theta$ takes only the
values $0,\pm1$ on the roots. In $D_6$ there are fifteen roots at
degree one. The coordinates of $d$ are therefore all $\pm1/2$:
integrality on $f_i\pm f_j$ makes them all integral or all strictly
half-integral, and in the first case at most one is nonzero, giving
at most ten positive degrees.

We choose signs giving $d=\tfrac12\sum f_i$. Integrality requires odd
spin parity; the degree-zero algebra is $\mathfrak{gl}_6$ and
the upper radical is the exterior square of its six-dimensional
standard representation.

With $J_2=\left(\begin{smallmatrix}0&1\\-1&0\end{smallmatrix}\right)$,
we identify the $\theta^\vee$-weight-zero quaternion algebra
$\mathcal Q$ with $M_2(F)$ by
$(e,f,S_3,T_3)=(E_{22},E_{11},E_{21},E_{12})$.
Under this identification conjugation is $\bar q=\operatorname{adj}(q)$.
These assignments preserve every basis product. With $E=F^2$ and
$L=F^3$ put $M=E\otimes L$. If $(u_1,u_2)$ and $(\ell_1,\ell_2,\ell_3)$
are their standard bases, write $v_i=u_1\otimes\ell_i$ and
$w_i=u_2\otimes\ell_i$. The skew matrix of the bivector associated to $B$ is
\begin{equation}
                    \mathcal B_{ij}=B_{ij}J_2
                    \quad\text{in paired two-by-two blocks.}
 \label{eq:pin3}
\end{equation}
For $q\in\mathcal Q$, the translations \eqref{eq:pin2} commute
with the root $\mathrm{SL}_2$ associated with $\theta$, which fixes
$\mathcal Q$. Their action becomes $\mathcal B\mapsto g\mathcal B g^t$
by $\bar qJ_2=J_2q^t$, with $g$ the elementary block shear on $M$.

The off-block units and grading generate $\mathfrak{gl}(M)$.
The weights $f_i+f_j$ in \eqref{eq:pin3} distinguish $M$ from $M^*$;
a hyperbolic similarity $\operatorname{diag}(aI,I)$ over $F$
fixes the remaining common scalar.

We take $W=L\oplus L^*$ with symplectic form
$\omega$ of matrix $J_W=\left(\begin{smallmatrix}0&I\\-I&0\end{smallmatrix}\right)$.
On $E\otimes W$ we use
$\omega(w,\widetilde v)-\omega(v,\widetilde w)$ on the two vectors
$(v,w),(\widetilde v,\widetilde w)$. We identify $E\otimes L^*$ with
$M^*$ by this form. A bivector $m\wedge m'$ sends $\lambda$ to
$m\lambda(m')-m'\lambda(m)$.

For scalar $B=C$, $J_2(-J_2)=I$ gives $n(C)$ on both copies of
$W$. On $\mathcal Q$, $Y_1$ and $-D_3$ act by commutators with
$E_{12}$ and $E_{21}$ respectively, so $Y_1w_i=v_i$ with sign
$+1$. The $\mathrm{SL}_2(E)$-invariants in the orthogonal algebra
are $1_E\otimes\mathfrak{sp}(W)$. Congruence on $C$ gives the
usual $g,g^{-t}$ action on the cover, and the coroot bracket fixes
the opposite symmetric root vectors.

Their bracket is the diagonal matrix with entries
$+1$ on the $v_i$ and $-1$ on the $w_i$. Its action on the $S$-triple
has weights $(1,1,-2)$. Together with $(1,-1,0)$ it spans the long
torus Lie algebra. Thus the torus diagonal in these six coordinates,
adjoined to the $\theta$ torus, is a compatible choice of the split
maximal torus above. This proves the asserted realization of $H$ on
graphs by conjugation, which descends to projective similitudes.

The correspondence between the diagonal and upper-triangular entries
of $B$ and their bivector coordinates is as follows:
\[
\begin{array}{c|ccccc}
 B\text{ entry}&B_{ii}=1&e_{ij}&f_{ij}&(S_3)_{ij}&(T_3)_{ij}\\ \hline
 \mathcal B&v_i\wedge w_i&-w_i\wedge v_j&v_i\wedge w_j&
 w_i\wedge w_j&-v_i\wedge v_j
\end{array}
\]
where an off-diagonal entry includes its conjugate below the diagonal.
The coordinate change has absolute determinant one, including at
places above $2$. With $dv_i,dw_i$ the covectors dual to $v_i,w_i$,
respectively, it follows that
\begin{equation}
  p=dv_3\wedge dw_3-dw_2\wedge dw_3. \label{eq:pin4}
\end{equation}
Its radical is $\operatorname{rad}(p)=\{w_3=0,\ v_3=w_2\}$.
For a graph $T=\{(v,Pv)\}\subset\operatorname{rad}(p)$, the third
row of $P$ is zero and the second is $(0,0,1)$ ($p_0=P_{23}=1$ in
Section~\ref{sec:sp}).

\subsection{Chevalley pinning and character computations}
The basis $(v_1,v_2,v_3,w_1,w_2,w_3)$ of $M$ has weights
$f_1,\ldots,f_6$, with $f_i=e_i,\ f_{3+i}=-e_{3+i}$ for
$1\le i\le3$ as in Section~\ref{ex:coordinates}. For the subgroups embedded diagonally in products of $E_7$ root
groups, the corresponding roots are listed below.
We use $a_i=f_i-f_{3+i}$, $\beta=(\theta-e_1-e_2-e_3-e_4-e_5-e_6)/2$
and $b_I=\beta+\sum_{i\in I}a_i$.
To see the formula for $\beta$, its vector $E_{32}$ commutes with
the $H$ torus and has weight $-3$ under the short coroot. Of the
$\theta$-degree-one spin weights the only one with this coroot weight
has all three $v$ signs negative and all three $w$ signs positive.
For $1\le i<j\le3$, let $k$ be the remaining index. The parameter signs
are specified by the preceding matrices or the brackets below.
The corresponding root lines are as follows:
\[
\begin{array}{c|l}
 \text{coordinates}&\text{roots of }E_7\\ \hline
 D^0& f_i+f_j\ (1\le i<j\le6),\ \text{in the bivector table}\\
 D^+:\ (S_1)_{ij},(T_2)_{ij}&\theta/2+d-f_{3+k},\quad\theta/2+d-f_k\\
 D^-:\ (S_2)_{ij},(T_1)_{ij}&-\theta/2+d-f_{3+k},\quad-\theta/2+d-f_k\\
 U_3:\ h_{ij}& f_i-f_j,\quad f_{3+i}-f_{3+j}\\
 X_\alpha& a_1,a_2,a_3\\
 U_G/X_\theta:\ Y_{2+l}& b_I,\quad |I|=l,\quad 0\le l\le3\\
 X_\theta&\theta
\end{array}
\]
For the $D^\pm$ rows, the six spin roots with Albert degree one
have precisely one minus sign in the $f$ coordinates. The
$\mathrm{GL}_3$ weights $t_it_j$ identify the omitted index $k$,
and the short coroot distinguishes which of the two copies is omitted.

To specify the integral structure in the table, we choose a Chevalley pinning with simple roots
\[
 f_i-f_{i+1}\ (1\le i\le5),\quad f_5+f_6,\quad
 \rho_0=(\theta-f_1-f_2-f_3-f_4-f_5+f_6)/2 .
\]
Their Gram matrix is the $E_7$ Cartan matrix (the extra node meets
$f_5-f_6$). They form a base since their lattice has determinant two,
equal to that of $E_7$, and a vector with mixed signs in this basis
has squared length at least four. We take ordinary matrix units on $M$
and the indicated bivector for the $D_6$ simple roots. We use opposite vectors with coroot bracket. For $\rho_0$ we take the bracket of the
$-(f_4+f_5)$ vector with $E_{32}$. Indeed
$\rho_0+(f_4+f_5)=\beta$ and the inverse raising operation recovers
$E_{32}$ by the length-one root string.

The orthogonal matrices in this pinning have signed paired entries:
bracketing matrix units permutes a bivector index, and the bracket
of a bivector with an opposite bivector sharing one index is a matrix
unit up to sign. Thus each basis vector in the bivector table is
primitive in the Chevalley lattice. The $D^+$ basis entries
are also primitive: applying $E_{32}$ to a $(T_3)_{ij}$ gives
$-(T_2)_{ij}$ and then $Y_1$ takes $T_2$ to $S_1$. Only one
$a_i$ can contribute to this last weight transition. The opposite
of $E_{12}$ takes these entries to the $D^-$ basis up to signs.

Write $A_i$ for the matrix unit of root $a_i$ and
$B_I=(\prod_{i\in I}\operatorname{ad} A_i)E_{32}$. These products
are independent of order because the $A_i$ commute. Each step is a root-string transition of length one. Then
\begin{equation}
 \operatorname{Ad}(x_\alpha(t))E_{32}
  =\sum_I t^{|I|}B_I=Y_2-tY_3+t^2Y_4+t^3Y_5.
 \label{eq:pin5}
\end{equation}
The second equality uses the bracket constants for the $Y_i$.
The root subgroups indexed by $I$ of fixed cardinality commute.
The only pairings between these eight root lines are
$[B_I,B_{I^c}]=(-1)^{|I|+1}Y_6$:
the initial one is $[Y_2,Y_5]=-Y_6$, and moving one $A_i$
to the other argument changes the sign by Jacobi. This also proves
primitivity of $Y_6$. On every remaining $\theta$-degree-one line
the pairing with its complementary root into $X_\theta$ is a signed
unit, by the same simply laced root-string rule.

The $32$ monomials in $\bigwedge^{\mathrm{odd}}M$ indexed by
$I'$ have Albert degree $(|I'|-3)/2$ (multiplicities $6,20,6$),
so $D^+$ pairs with degree one in the dual spin model.
Index replacements, exterior multiplication by pairs and contractions
connect these monomials with coefficients $\pm1$, identifying the
root-vector lattice up to the initial scalar.

For the four character coefficients on the chart with character
$x_\beta(b)\mapsto\psi(-b)$ on $X_\beta$, we use $E\otimes W=v(W)\oplus w(W)$ with $w(y)$ corresponding
to $\lambda_y(s)=-s^tJ_W y$ on $v(W)$. The line of weight dual
to $\beta$ in $\bigwedge^{\mathrm{odd}}M$ is
$v_1\wedge v_2\wedge v_3$ with annihilator $v(W)$, hence is the
vacuum $1$ in the Clifford model of even forms on $v(W)$.
We normalize its value on $E_{32}$ to $-1$: evaluation is minus
the constant coefficient since all other weights pair to zero.

We use Clifford operators $\iota_s$ for $v(s)$ and $\lambda_y\wedge$
for $w(y)$. Since $\iota_s(-J_WX)=-\lambda_{Xs}$ (skew matrices
are read in strictly upper entries), multiplication by
$\exp(-J_WX)$ conjugates contractions to
$\iota_s+\lambda_{Xs}\wedge$. It implements $l_X$ and gives
the normalized pure form $\exp(-J_WX)$ on the graph; the common
kernel before conjugation is the constants.
The upper $x_\alpha(t)$ acts by
\[
 \exp\left(-t\sum_{i<j}(J_W^{-1})_{ij}\iota_i\iota_j\right),
\]
because $[\iota_i\iota_j,\lambda\wedge]=
\lambda_j\iota_i-\lambda_i\iota_j$. Both lifts are unipotent,
which fixes their scalar. In particular the fifteen graph
coordinates are the independent entries of $J_WX$, each a single
root parameter up to sign.

Let $\lambda_X$ be the linear functional defining the character
$\chi_X$ before composition with $\psi$.
Acting by $x_\alpha(-t)$ on the dual form, we obtain
\begin{equation}
 \lambda_X\big(\operatorname{Ad}(x_\alpha(t))E_{32}\big)
 =-\frac{\operatorname{pf}(J_W-tJ_WX)}{\operatorname{pf}(J_W)}.
 \label{eq:pin6}
\end{equation}
With the three symplectic pairs ordered consecutively, the degree-zero
projection of the contraction exponential times $\exp(-J_WX)$ selects
subsets of complete pairs. A subset of size $j$ contributes
$(-t)^j$ times the corresponding principal Pfaffian of $J_WX$,
since the coefficient of $\iota_i\iota_{i+1}$ for $x_\alpha(-t)$
is $-t$ and this operator contracts the ordered pair to $-1$.
The additional minus for each pair comes from $-J_W X$.
These terms are the Pfaffian expansion against complementary
pairs of $J_W$; the common permutation sign cancels in the ratio.

Thus the character restriction to $U_G$ requires
$\operatorname{pf}(TJ_W-J_WX)/\operatorname{pf}(J_W)=T^3$,
including all singular cases. The sign in the exterior square component of the
graph, relative to writing $+J_W X$, is a signed basis change in the alternating
entries, with no change in $l_X$ or in the label $X$. Reversing the additive character
conjugates the character evaluations throughout \eqref{eq:pin1}--\eqref{eq:pin6}.
The linear coordinates are unchanged. The matrix and exterior
identities hold in characteristic zero, with lattice assertions using
signed units and Pfaffians.

\section{Analytic estimates and regularization}\label{sec:bound}
We use the measures of Section~\ref{sec:fwdnew} and the exponents of
Section~\ref{join}.

\subsection{Estimates for matrix coefficients}
For the Cartan projections of $g\in G$ and $h\in H$, let $m,n\ge0$
be the logarithms of the long and short simple-root absolute values on
$G$, and $b_1\ge b_2\ge b_3\ge0$ the logarithms in the standard
symplectic torus coordinates on $H$. Set $X_G=3m+5n$ and
$Y_H=3b_1+2b_2+b_3$.
\begin{lemma}[Matrix coefficient estimates]\label{lem:joint}
With normalized absolute values, there are continuous seminorms $p,q$
and a fixed $j$ such that for all $g\in G$, $h\in H$ and smooth vectors,
\[
 |B_\Pi(\Pi(gh)\Phi,\Psi)|
 \le p(\Phi)q(\Psi)(1+m+n+Y_H)^j
 \min\{e^{-X_G-Y_H},e^{-4m-8n}\}.
\]
On the scalar torus one also has
\[
 |B_\Pi(\Pi(d(t))\Phi,\Psi)|
 \le p(\Phi)q(\Psi)|t|_k^3(1+|\log |t|_k|)^j
 \quad(0<|t|_k\le1).
\]
The seminorms may change for derived vectors, with the same power $j$. At finite places one may work level by level.
\end{lemma}

\begin{proof}
\emph{Identification of the module.}
We pull back to the simply connected split $E_7(k)$. The divisor
$\lambda=0$ has measure zero on the smooth irreducible Albert orbit.
By \eqref{an:sch} each nonzero central fiber is the Schr\"odinger
model on $L^2(k^{16})$ with multiplicity one. A commuting operator is thus
scalar on almost every fiber, and a coroot pairing to one with
$\beta$ acts transitively on $k^\times$. Hence the pullback is
irreducible. Its one-dimensional Heisenberg multiplicity space
is trivial since $\operatorname{Spin}_{12}(k)$ is perfect.
By \cite[Theorem~8 and the paragraph following its proof]{LS06} this is the spherical
minimal representation with dominant parameter
$\lambda_E=\rho_E-\omega_4$, where $4$ is the trivalent node.
This uses characteristic zero without restriction on the residue
characteristic. At finite places the identification is also with
the unramified representation corresponding to the reflection
representation of the affine Hecke algebra
\cite[Proposition~3.10 and Theorem~12.3]{GSMinimal}.

For Section~\ref{inf:char}, the oscillator action on each
Lie algebra factor annihilates the quadratic operators $q_X$ of
\cite[Section~2.6, Lemma~2.7]{GSMinimal} for $X$ in the derived Levi,
by testing
fiberwise on sections of compact frequency support in $k^\times$.
The central root vector is nonnilpotent there, so each primitive
quotient is infinite dimensional.

The annihilator on each factor is therefore the Joseph ideal
by \cite[Proposition 4.3, Definition 4.6]{GSMinimal} and
\cite[Theorem 3.1]{GSJoseph}. By sphericity \cite{HKT}
and spherical uniqueness, the pullback is the corresponding module
of \cite[Section~12.1, Theorem 12.3]{GSMinimal}; over $\mathbb C$
its parameter is $(\lambda_E,\lambda_E)$ with
$|z|_{\mathbb C}=z\bar z$.

\emph{Coefficient bound.}
The module is the spherical quotient at $\lambda_E$ and the dual
is a submodule at $-\lambda_E$, with smooth lifts by exact
globalization or compact averaging. In the compact picture,
Iwasawa convexity ($w_0=-1$), the Harish-Chandra $\Xi$-function
$\Xi_E$ and its bound (\cite[proof of Lemma~11]{HC66} at infinity and \cite[Lemma~II.1.1]{Wal03} at finite places) give, with quotient seminorms,
\[
 \begin{aligned}
 |B_\Pi(\Pi(x)\Phi,\Psi)|&\le p(\Phi)q(\Psi)\Xi_E(x)e^{\lambda_E(T^+)}\\
 &\ll p(\Phi)q(\Psi)(1+\|T^+\|)^j e^{-\omega_4(T^+)}
 \qquad(\mu_E(x)=T^+).
 \end{aligned}
\]
The cocharacter lattice modulo coroots has exponent two.
Finiteness of $k^\times/k^{\times2}$ extends the estimate to the
adjoint group by finitely many representatives and bounded shifts
of logarithms. Compact factors act equicontinuously on derived vectors.

We number the simple roots of $E_7$ by
\[
 (\beta,\ e_5-e_4,\ e_4+e_5,\ e_6-e_5,\ e_3-e_6,\ e_2-e_3,\ e_1-e_2)
\]
using the lattice criterion of Appendix~\ref{sec:pin}. The $H$ parts of
the $e_i$ are $(b_1,b_2,b_3,-b_1,-b_2,-b_3)$ and the $G$ parts
are all $n/2$ (matched sums restrict to $\alpha$). Thus
\[
 T=(m,b_1-b_2,n-b_1-b_2,b_2-b_3,2b_3,b_2-b_3,b_1-b_2).
\]
The successive reflections in simple-root coordinates give
\[
 \begin{aligned}
 \omega_4=(4,6,8,12,9,6,3)&\xrightarrow{4,2,3,1,5,4,3}
       (3,5,5,9,8,6,3)=:\omega',\\
 \omega_4(T^+)=\max_w(w\omega_4)(T)
 &\ge\max\{4m+8n+b_1+b_2,X_G+Y_H\},
 \end{aligned}
\]
using $\omega_4(T),\omega'(T)$ in order.
The Albert grading has root values $0,\pm1$ and only node $7$ has
coefficient one in the highest root. Thus $d(t)$ corresponds up to
Weyl conjugacy to the minuscule coweight $\omega_7^\vee$.
The scalar bound follows from $\omega_4(\omega_7^\vee)=3$.
\end{proof}

\begin{corollary}\label{bound:V}
At archimedean places there exist continuous seminorms $p,q$ such that
for all smooth vectors $\Phi,\Psi$,
\begin{equation}\label{an:lone}
 \int_V |B_\Pi(\Pi(v)\Phi,\Psi)|\,dv\le p(\Phi)q(\Psi).
\end{equation}
At finite places the estimate holds on each fixed level.
\end{corollary}
\begin{proof}
For $0<\epsilon<1/3$, conjugation by a compact representative of
the longest Weyl element carries $V$ to $\bar V$.
Writing $\mu_G$ for the Cartan projection and $H_{KAN}$ for the Iwasawa
logarithm in the $KAN$ decomposition, we use Lemma~\ref{lem:joint}
with $\rho_G(\mu_G(g))=X_G$ and the highest-weight norm inequality:
\[
 \begin{aligned}
 |B_\Pi(\Pi(v)\Phi,\Psi)|
 &\ll_\epsilon p(\Phi)q(\Psi)e^{-(1+\epsilon)\rho_G(\mu_G(\bar v))}\\
 &\ll_\epsilon p(\Phi)q(\Psi)e^{-(1+\epsilon)\rho_G(H_{KAN}(\bar v))}.
 \end{aligned}
\]
The spherical intertwining integral converges since
$\epsilon\rho_G$ is strictly dominant.
\end{proof}

\subsection{Growth and decay on the Albert cone}
For the varying scalar $d(y)$ in \eqref{eq:spin-z}, we need a
uniform estimate near the vertex.

\begin{proposition}[Cone estimate]\label{prop:cone}
Put $r(A)=\max_i|A_i|_k$ in the fixed linear coordinates.
For every $\epsilon>0$ and $N\ge0$ there is a continuous seminorm
$p_{\epsilon,N}$ such that for all $\Phi\in\Pi^\infty$,
\[
 |\Phi(A)|\le p_{\epsilon,N}(\Phi)\, r(A)^{-3-\epsilon}
                       (1+r(A))^{-N},\qquad A\in\Omega .
\]
The estimate applies to every fixed derived vector at infinity.
At finite places the support is bounded on fixed levels.
\end{proposition}
\begin{proof}
The density in the original $(a_3,y,z)$ coordinates is
$|a_3|_k^{-5}da_3\,dy\,dz$. In fact it depends only on $a_3$ by
translations. Simultaneous dilations give a positive character for
the density ratio. Congruence by $\operatorname{diag}(s^{-1},s^{-1},s^2)$
lies in the derived Levi and acts by
$(a_3,y,z)\mapsto(s^4a_3,sy,sz)$, with additive Jacobian $|s|_k^{20}$.
Writing $\rho$ for the density factor, invariance gives
\[
 \rho(s^4a_3)|s|_k^{20}=\rho(a_3).
\]
This determines the positive character on fourth powers, hence
everywhere. The scalar degree of the measure is $17-5=12$, so
unitarity and positivity give
\[
 \Pi(d(t))\Phi(A)=|t|_k^6\Phi(tA).
\]

On a finite relatively compact chart cover of $\{A\in\Omega:r(A)=1\}$,
the infinitesimal action of the derived Levi spans the tangent spaces
by the translations and signed permutations of Section~\ref{albert:tests}
and a coroot pairing to one with the diagonal root. At infinity,
testing the scalar-cocharacter estimate with a smooth test multiplied
by a smooth compactly supported cutoff $\chi$ on the chart and divided
by the smooth density, we obtain by Lemma~\ref{an:chart}, for some $l$,
\[
 \|\chi\,\Phi(t\,\cdot)\|_{H^{-l}}
       \ll p(\Phi)|t|_k^{-3-\epsilon}\qquad (0<|t|_k\le1).
\]
For $|t|_k\ge1$ the bound is $|t|_k^{-6}$ by unitarity.
Derived-Levi derivatives commute with dilation, so the spanning
property above gives the same $l$ for all localized coordinate
derivatives.
For $L>l+\dim_{\mathbb R}\Omega/2$,
\[
 \|u\|_\infty\ll\|u\|_{H^{L-l}}\ll
 \sum_{|\gamma|\le L}\|\partial^\gamma u\|_{H^{-l}}
\]
gives the supremum bound. Powers of the coordinate multipliers
from the Albert radical give arbitrary extra decay for $|t|_k\ge1$
(the real dual is spanned also over $\mathbb C$). We write
$A=tA'$ with $r(A')=1$.

At finite places the intersection of the fixed level with the derived
Levi has open orbits by submersion; we cover the shell by finitely many
compact open orbit neighborhoods. Pairing the constant value of $\Phi(t\,\cdot)$ with
each indicator and dividing by its fixed measure proves the estimate
for $0<|t|_k\le1$. The radical lattice bounds the support; continuity
on each level gives continuity in the smooth inductive limit.
\end{proof}

\subsection{Archimedean regularization and the Lapid--Mao pairing}\label{sec:reg}

For $J=G,H$ over $k=\mathbb R,\mathbb C$, with Borel radical $N$,
nondegenerate character $\xi=\psi\circ\lambda$ and root measures
as above, let $C^w_d$ ($d\ge0$) consist of smooth functions $p$ on $J(k)$
for which the seminorms
\[
 \sup_{g\in J(k)}
 \frac{|L(D_1)R(D_2)p(g)|}{\Xi_J(g)(1+\|\mu_J(g)\|)^d}
\]
are finite, where $L(D_1),R(D_2)$ range over left and right
differential operators (including order zero) and $\mu_J$ is the
Cartan projection.

\begin{proposition}[Regularized Whittaker functional]\label{prop:reg}
On the space of tempered functions $C^w(J)=\bigcup_d C^w_d$ there is a
unique functional $\mathcal P_J$, continuous on each $C^w_d$, extending
$p\mapsto\int_N p(n)\bar\xi(n)\,dn$ from $C_c^\infty(J)$.
It agrees with the integral when the restriction of $p$ to $N$ is
absolutely integrable and is equivariant under left and right
translations by $N$. On smooth
matrix coefficients of irreducible tempered generic representations,
with the independently chosen invariant pairing, it agrees with the
Lapid--Mao pairing normalized as in \cite[Section~2.5]{LM}.
\end{proposition}

\begin{proof}
With the given $dn$ and evaluation at the identity in both arguments,
the functional of \cite[Section~2.14]{BP21} is defined on $C^w(J)$
by comparability of logarithmic norms with \cite[(2.4.4)]{BP21}. Over $\mathbb C$, restriction
of scalars applies since the character is nonzero on both complexified
simple factors. By \cite{BPold}, the cutoffs of
Section~\ref{sec:forward-pairing} converge in $C^w_{d+1}$ for
$p\in C^w_d$, proving uniqueness, equivariance and, by dominated
convergence, agreement on integrable restrictions.

It remains to compare the tempered pairing of \cite[(2.6.1)]{BP21}
with the Lapid--Mao normalization.
For a discrete inducing representation $\tau$ modulo split center,
with inducing Levi $M$ and its maximal unipotent subgroup $N_M$,
the smooth coefficients on the derived group of $M$ are
Harish-Chandra Schwartz and are absolutely integrable on $N_M$
by \cite[opening of Section~2]{LM}.
Only the derived group matters on $N_M$, and finite component
translates are absorbed into the vectors. For the corresponding character
$\xi_M$ of $N_M$, let $B_R\subset N_M$ be the root-height dilates of
a box. For a smooth vector $v_0$, positivity follows from
\[
 \lim_{R\to\infty}\frac{1}{\operatorname{vol}(B_R)}
 \left\|\int_{B_R}\tau(n)v_0\overline{\xi_M(n)}\,dn\right\|^2
 =
 \int_{N_M}\langle\tau(n)v_0,v_0\rangle\overline{\xi_M(n)}\,dn .
\]
Here the intersection ratios for fixed translates of $B_R$ tend to
one, and the discrete-case integral is absolutely convergent.

For nonvanishing, we take a nonzero Whittaker functional $\Lambda$ and $K_\infty$-finite vectors
$h\ne0,v$ with $\Lambda(v)\ne0$. The integral modulo split center
\[
 \int \overline{\langle\tau(g)h,v\rangle}\,
                        \Lambda(\tau(g)h)\,dg
\]
converges absolutely. By \cite[Corollary~4.8]{vdB} on the
compact-center factor with inverse argument, the Whittaker term
is $O(\delta^{1/2}(a(g)))$. Against a bi-compact-invariant Schwartz
majorant $\Xi(g)(1+\|\mu(g)\|)^{-D}$ for the coefficient, compact
averaging replaces this bound by $\Xi(g)$, giving integrability
for large $D$ by Cartan decomposition.
With bi-compact-invariant cutoffs the vector integrals converge
in fixed finitely many compact types by admissibility and Schur
orthogonality to a positive multiple of $v$. The nonzero integral
contradicts vanishing of all twisted pairings by disintegration along
$N_M$.

As in \cite[Section~2.5]{LM}, we use normalized induction from
$\tau$, scaling \cite[(2.5)]{LM} to induce the given pairing, with
compactly supported open-cell sections $s_i(u)=\varphi_i(w_Mu)$
on $U'$ taking values in finite-dimensional spaces of smooth vectors. For
$n=mu$, $m\in w_M^{-1}N_Mw_M$, the coefficient pairs
\[
 \tau(w_M m w_M^{-1})s_1((m^{-1}u_0m)u)
 \quad\text{with}\quad s_2(u_0).
\]
The substitution $u_1=(m^{-1}u_0m)u$ has unit Jacobian and phase
$\bar\xi(m)\bar\xi(u_1)\xi(u_0)$. The $u_i$ range over compact sets;
the $m$ integral converges absolutely by the discrete case. Since
$w_M$ permutes the Levi root coordinates up to signs, the result is
the pairing of Jacquet sections in \cite[(2.6)]{LM}. The Jacquet
isomorphism of \cite[Section~2.5]{LM} identifies the two Whittaker
lines on these tests. Equivariance and continuity then identify
$\mathcal P_J$ on smooth matrix coefficients with the Lapid--Mao pairing,
including on the generic summand.
\end{proof}

\subsection{Absolute convergence of the transfer and coefficient integrals}\label{bounds}
Write $M,N$ for the nonnegative long and short Cartan coordinates.
For $x=tk_0$ modulo $V$, define the Iwasawa coordinates $m,n$ by
$|\beta(t)|_k=e^{-m}$, $|\alpha(t)|_k=e^{-n}$. For the estimates put
$X=3m+5n$ and $L=\max(1,\exp(m+2n),\exp(m+n),\exp n)$.
For estimates, the torus part of the quotient density is proportional
to $\exp(2X)$ times multiplicative measure; the integrals use $dg/dv$.
At infinity $d=e=0$. The continuous seminorm $p$ may vary between estimates.

\paragraph{Estimates for Whittaker functions on $G$.} At finite places $W_f(tk_0)$ vanishes unless
$m,n\ge-C$ at fixed level. Indeed the right stabilizer contains a common
neighborhood in each conjugated simple root, and the left character must
be trivial on its torus translate. On that support,
\begin{equation}
 |W_f(tk_0)|\ll p(f)(1+|m|+|n|)^j\exp(-X+dm+en). \label{local:W}
\end{equation}
For $m,n\ge0$ we choose a small principal congruence subgroup
$J=J_+J_TJ_-$ fixing all $\pi(k_0)f$, with $\psi_G(J_+)=1$.
This Iwahori decomposition follows by open-cell reduction near
the identity, also at $2$. The Whittaker functional is
$\lambda_\pi(f)=W_f(1)$. Since $t^{-1}J_-t\subset J_-$,
$\lambda_\pi(\pi(jtk_0)f)=W_f(tk_0)$ for $j\in J$.
Averaging this identity over $J$, we obtain
$W_f(tk_0)=(\lambda_\pi\pi(e_J))(\pi(tk_0)f)$,
where $e_J=\mathbf1_J/\operatorname{vol}(J)$ gives a fixed smooth
dual vector. Bounded shifts require only finitely many vectors of
$\pi$ and a new $J$.

As in Lemma~\ref{lem:joint}, we lift to normalized induction from
tempered data twisted by $\nu$ and embed the dual. Using
\cite[(2.6.1)]{BP21}, induction in stages for the untwisted
compact-picture integral and Iwasawa convexity ($w_0=-1$) give
\[
 |B_\pi(\pi(g)f,f^\vee)|\le
 p(f)p'(f^\vee)(1+M+N)^j\Xi_G(g)e^{dM+eN}.
\]
The two cocharacters are
$2\beta^\vee+\alpha^\vee,3\beta^\vee+2\alpha^\vee$.
The $\Xi$ bound yields \eqref{local:W}, also for the unitary dual.

At infinity the \hyperref[par:whitfam]{bound in
Section~\ref*{app:closed}} at imaginary parameter yields, for every
tempered summand and smooth vector, \eqref{local:W} with the factor
$(1+\exp(-m)+\exp(-n))^{-D}$ for any $D$, in normalized absolute values.

\paragraph{Coefficient integrals.}
Put $Y=\rho_H(\mu(h))$. By Lemma~\ref{lem:joint},
\begin{equation}
 |F_{\Pi(h)\Phi,\Psi}(g)|\ll p(\Phi)p'(\Psi)(1+M+N+Y)^j
 \exp[-\max(4M+8N,3M+5N+Y)]. \label{local:C}
\end{equation}
The bound holds with the same $j$ for derived vectors.
At $h=1$ the majorant $B(g)$ in \eqref{local:C}, apart from seminorms,
satisfies $\int_G B(g)\Xi_G(g)\,dg<\infty$. The matrix coefficient of
$\pi$ and the Cartan volume then give convergence of $Z$ since
$1-d,3-e>0$. For $p_0\in C^w_D(G)$ at infinity with fixed $D$,
the Cartan integrands for all derivatives of
$h\mapsto\int_G F_{\Pi(h)\Phi,\Psi}(g)p_0(g)\,dg$
are bounded, up to a fixed polynomial, by
\[
 e^{-Y}\min(1,e^{Y-M-3N}).
\]
Splitting at $M+3N=Y$ and using $\Xi_H(h)\gg e^{-Y}$ proves
continuity into $C^w(H)$.

The same inequalities $1-d>0$ and $3-e>0$ give
\begin{equation}
 \int_G |F_{\Phi,\Psi}(g) W_{f^\vee}^\vee(g^{-1})|\,dg<\infty . \label{local:M}
\end{equation}
On a unit Cartan shell $\mathcal C_{M,N}$, by convexity for the Iwasawa
logarithms of $g^{-1}$,
\[
 |m|+|n|\ll1+M+N,\qquad dm+en\le dM+eN+O(1).
\]
With respect to the Iwasawa decomposition $G=VTK$, the compact
left average of $\delta_B^{1/2}(t)$ is $\Xi_G(g^{-1})$. Hence by \eqref{local:W},
\[
 \int_{\mathcal C_{M,N}}|W_{f^\vee}^\vee(g^{-1})|\,dg
 \ll p(f^\vee)(1+M+N)^j e^{3M+5N+dM+eN}.
\]
For fixed $\pi$ the bounds are uniform over compact translates.

\subsection{Absolute convergence of the mixed integral}\label{app:mixed}
To justify interchanging the integral defining $A^\vee$ over
$V\backslash G$ with the integral defining $j$ over $k^\times\times k^2$
in \eqref{local:J1}, we use the notation of Appendix~\ref{bounds}.
With $g=tk_0$ on $G$ and $h_{y,x,z}=d(y)\bar n(B(x,z))$ in paired
coordinates, Proposition~\ref{prop:cone} implies, for $0<\epsilon<1$ and arbitrary $N$,
\begin{equation}
 |R(\Pi_{\rm p}(d(y))\Phi)(g)|\ll
 p(\Phi)|y|^{3-\epsilon}\exp(-X)L^{-\epsilon}(1+|y|L)^{-N}. \label{local:T}
\end{equation}
Before scaling, the triangular change of coordinates on the orbit of $A_0$ has absolute determinant
one. After $t^{-1}$ the free entries have scales
$(e^{m+2n},e^{m+2n},e^{m+n})$, whose product is
$e^{2(m+2n)+(m+n)}=e^X$, and the other entries have maximum $L$. The scalar action and the
singularity give $|y|^6|y|^{-3-\epsilon}=|y|^{3-\epsilon}$.
By scaling or summing shells,
\[
 \int_{k^3}\max(L,\|a\|)^{-3-\epsilon}\,da\ll_\epsilon L^{-\epsilon},
\]
which proves \eqref{local:T} even when the integrand defining $R$ is replaced by its absolute value.

At $y=1$, $L$ controls $e^n,e^{m+n}$, and right differentiation
in the simple roots gives arbitrary powers of $e^{-m},e^{-n}$.
Thus $R\Phi$ decays rapidly in every Laurent monomial, also with
derivatives. At finite places fixed level and bounded cone support
give compact support modulo $V$. Every compact test occurs by lifting
along $V'\backslash G\to V\backslash G$ with a compactly supported smooth function of twisted integral one and
extending off the regular fiber in submersion charts.

The simple-root moduli $T,D_0/T^2$ of Section~\ref{rev-zeta}
bound $x,z$ on the support at finite places independently of $g$.
At infinity, for the fixed seminorm in \eqref{local:T}, we have
\[
 p(\Pi_{\rm p}(\bar n(B))\Phi)\ll D_0^c q(\Phi)
\]
for another seminorm $q$.
As in Section~\ref{sec:inverse}, right differentiation through the
compact factor gives decay of arbitrary order in
$\max(T,D_0/T^2)\ge D_0^{1/3}$. The resulting vectors
$\Pi_{\rm p}(\bar n(B))d\Pi(Z)\Phi$ have $Z$ bounded at each order,
so $c$ stays fixed and the value decays rapidly in $x,z$.

Integrating \eqref{local:T} and then inserting \eqref{local:W} and the quotient density, we obtain, up to seminorms and polynomial factors,
\[
 \begin{aligned}
 e^{-X}L^{-\epsilon}\int_{k^\times}
 |y|^{1-\epsilon}(1+|y|L)^{-N}\frac{dy}{|y|}
 &\ll e^{-X}L^{-1}\quad(N\text{ large}),\\
 e^{-X}L^{-1}e^{-X+dm+en}e^{2X}
 &=L^{-1}e^{dm+en}\le e^{-(1-d)m-(2-e)n}.
 \end{aligned}
\]
The inequality $L\ge e^{m+2n}$ gives convergence for $m,n\ge0$
since $1-d>0$ and $2-e>0$; outside this chamber we use the support restrictions
and decay of the Whittaker functions in \eqref{local:W}.
Hence \eqref{local:J1} converges absolutely in $g,y,x,z$ jointly.

For $\Pi(h)\Phi$ the final seminorm grows at most polynomially
in the heights of $h,h^{-1}$ at infinity, by adjoint growth; at
finite places we restrict $h$ to a compact set. On tempered Whittaker
models of $H$ with either sign, Section~\ref{sec:globalbg} at $s=1$
gives continuity of the unnormalized integral over $k^\times\times k^2$.

\subsection{Growth estimates and continuity of cuspidal projections}\label{app:growth}
\emph{Continuity of the automorphic realization.}
At fixed finite level we consider the realization of the minimal
representation in smooth automorphic functions with the compact-open
smooth topology. If vectors in the minimal representation converge
to zero and their images converge to $F_0$, every nonconstant
Albert Fourier coefficient of $F_0$ vanishes at every translate by
\cite{HKT}.
Hence $F_0$ is left invariant by the Albert radical and by its
rational conjugates. These contain the root subgroups by Weyl conjugacy.
At an auxiliary good finite place the images have the spherical
Hecke character of the minimal representation, and this condition
passes to the limit.

At this place the root subgroups generate the image of the simply connected
group. A spherical function invariant on the left
by that normal subgroup is constant in that variable up to the
finite abelian quotient. Its spherical Hecke characters are those of unramified
finite-order twists of the trivial representation, whose real Satake exponent
$\rho$ differs from $\rho-\omega_4$ of Appendix~\ref{sec:bound}.
Thus $F_0=0$.

The closed graph theorem gives continuity in each archimedean
Fr\'echet factor separately, hence joint continuity of the multilinear
map on the finite product. Evaluation at one is thus bounded on pure
tensors by a product of Sobolev norms. Translation and the adjoint
action on a fixed number of derivatives give polynomial growth in
height, with the same exponent for all right derivatives of the vector.

\emph{Sobolev estimates.}
For a faithful integral embedding, let $\operatorname{ht}(g)$ be the
height controlling the entries of $g,g^{-1}$ and $\|\cdot\|_b$ a
right-action Sobolev norm of order $b$. A smooth vector $u$ in a cuspidal automorphic
Hilbert space satisfies
\[
 |u(g)|\ll \operatorname{ht}(g)^A\|u\|_b.
\] At fixed level $K_f$,
overlapping compact coordinate balls under $z\mapsto[gz]$ give
rational matrices in $g(\mathcal K_\infty K_f)g^{-1}$ for fixed compact
$\mathcal K_\infty$. Their entry heights are polynomial in
$\operatorname{ht}(g)$; clearing denominators and counting lattice
points bounds the multiplicity polynomially. Local Sobolev evaluation
gives the estimate with $A$ fixed for all right derivatives of $u$.

\emph{Rapid decay of cusp forms.}
For $G,H,L_3$ we obtain rapid decay in continuous seminorms
on Siegel sets. After removing rational translates we balance the split torus at infinity. Up to a bounded unipotent factor, a norm-one torus factor and a compact factor, some simple root grows at
least as a positive power of height, the others being bounded
below. On the corresponding maximal radical $\mathfrak u_i$
every weight contains this root. Thus
$\|\Ad(g^{-1})|_{\mathfrak u_i}\|\ll\operatorname{ht}(g)^{-\delta}$
for some $\delta>0$, since the bounded upper unipotent factor preserves
the radical. This includes complex factors after decreasing $\delta$.

By compactness of the finite components, the functions
$n\mapsto u(ng)$ on $[U_i]$ are invariant under a common compact
open subgroup at the finite places. The compact nilmanifold is connected by additive approximation
in successive central coordinates. The negative sum of squares of a
left-invariant frame is invertible on mean-zero functions.
By cuspidality and Sobolev evaluation, derivatives of order $2m$
control $u(g)$ for arbitrarily large $m$, with a factor
$O(\operatorname{ht}(g)^{-\delta})$ for each derivative. Thus
\[
 |u(g)|\ll_m\operatorname{ht}(g)^{A-2m\delta}\|u\|_{b_m}.
\]

\emph{Continuity of cuspidal projections.}
For the projection of the normalized constant term onto $\tau$,
we pair with $v\in\tau^\infty$ using the Petersson pairing. Unipotent
quotient representatives are compact; Levi lifts on Siegel sets of
$L_3$ can be chosen of polynomial height by diagonal ratios and
bounded compact lifts. By the preceding estimates the pairing is
continuous, with the bound, uniform for compact flag representatives $h$,
\[
 |\langle R(D)C_\tau(h),v\rangle|
 \le p_D(\Phi)p'(f)\|v\|_b
\]
with $b$ independent of $D$ since derivatives fall on $\Phi$.
Levi differentiation uses
$\Ad(h^{-1})X$ and the modulus correction, with bounded coefficients
on compact sets. For a real Lie algebra basis $(X_i)$ put
$\mathcal L=1-\sum_i d\tau(X_i)^2$. Then
\[
 \sup_{h\ \mathrm{in\ the\ fixed\ compact\ set}}
 \|\mathcal L^mR(D)C_\tau(h)\|_{-b}
 \le p_{D,m}(\Phi)p'_{D,m}(f)\qquad(m\ge0)
\]
with the same $b$. The spectral theorem for the positive elliptic
operator on $K_\infty$-finite vectors gives uniform Sobolev bounds of
order $2m-b$ for arbitrarily large $m$. Completing in the smooth
compact picture gives continuity of the map to $C_\tau$; the completion
agrees with the original cuspidal pairing by the negative-order estimate.

For a cuspidal projection on $H$ we omit the unipotent average and the
flag variable and pair the kernel with the two cuspidal vectors. The height on $E_7$ is bounded by a polynomial in the two subgroup heights,
so one fixed Sobolev order on the dual target suffices after any
number of target derivatives on $\Phi$. The same elliptic estimates give continuity in the smooth-vector
topology.

Pairing with fixed smooth dual vectors at the other places is
continuous for these norms. The argument also applies with the
groups interchanged. Finally, by compact-type approximation and integration over a compact unipotent quotient, $W_H(T)$ is continuous at each argument.

\section*{Acknowledgments}
Selected algebraic identities in Sections~\ref{periods}--\ref{sec:co}
and Appendix~\ref{sec:pin} are formalized in Lean~4.
The accompanying source code is available at
\url{https://github.com/yuxuan-ge/G2-Whittaker-Lean}.

GPT-6.3 Astra assisted with proof exploration, drafting,
literature searches and reference checks. The author takes full responsibility for the content of this paper.

\end{document}